\documentclass[11pt]{article}
\usepackage[margin=1in]{geometry}
\usepackage[T1]{fontenc}
\usepackage{graphicx}
\usepackage{tikz}
\usepackage{amsmath}
\usepackage{amsthm}
\usepackage{thmtools}
\usepackage{amssymb}
\usepackage[most]{tcolorbox}
\usepackage{thm-restate}
\usetikzlibrary{fit,shapes.geometric,backgrounds}
\usepackage{complexity}
\usepackage{authblk}
\usepackage{enumitem}
\usepackage{comment}

\usepackage{algorithm}
\PassOptionsToPackage{noend}{algpseudocode}
\usepackage{algpseudocode}
\usepackage[pdftex,colorlinks,linkcolor=black,urlcolor=black,citecolor=black]{hyperref}
\usepackage[noabbrev,capitalise,nameinlink]{cleveref}
\usepackage{mathtools}

\makeatletter
\@addtoreset{ALG@line}{algorithm}
\makeatother

\makeatother
\ifpdf
\fi

\newtheorem{theorem}{Theorem}
\newtheorem{conjecture}[theorem]{Conjecture}

\newtheorem{lemma}[theorem]{Lemma}

\newtheorem{corollary}[theorem]{Corollary}

\newtheorem{question}[theorem]{Open Question}
\newtheorem{claim}[theorem]{Claim}
\newtheorem*{claim*}{Claim}
\newtheorem{definition}[theorem]{Definition}
\theoremstyle{remark}

\newcommand {\sm} {\setminus}

\newcommand{\var}{\text{Var}}
\newcommand{\cov}{\text{Cov}}
\newcommand{\expect}[1]{\mathbb{E}[{#1}]}

\newcommand{\erdos}{Erd\H{o}s}

\date{}
\begin{document}

\title{Clique Aggregation in Hereditary Graph Classes}

\author[1]{Romain Bourneuf}
\author[2]{Alex Crane}
\author[2]{Dylan McKellips}
\author[2,3]{\protect\\ Blair D. Sullivan}
\author[4]{Stéphan~Thomassé}

\affil[1]{Univ. Bordeaux, CNRS, Bordeaux INP, LaBRI, UMR 5800, F-33400 Talence, France.}
\affil[2]{University of Utah, Salt Lake City, Utah, USA.}
\affil[3]{Collegium de Lyon, ENS de Lyon, LIP UMR 5668, Lyon, France.}
\affil[4]{ENS de Lyon, Université Claude Bernard Lyon 1, CNRS, Inria, LIP UMR 5668, Lyon, France.}

\maketitle
\thispagestyle{empty}

\begin{abstract}
The enumeration of all maximal cliques in a graph is a classic and well-studied algorithmic primitive, but any approach is inherently limited by the existence of graphs for which the number of maximal cliques is exponential. Recently, Alon \emph{et al.} [VLDB 2026] proposed a relaxation called clique aggregation. For $\varepsilon>0$, an $\varepsilon$-aggregator for a graph $G$ is a collection of induced subgraphs, each of density at least $(1 - \varepsilon)$, such that every clique of $G$ is contained in one of them. Alon \emph{et al.} showed that every $n$-vertex graph admits an $\varepsilon$-aggregator of size $n^{O_\varepsilon(\log n)}$, while quasi-polynomial size is necessary in general.

We ask which graph classes are \emph{polynomially aggregating}, meaning that for every $\varepsilon>0$, their $n$-vertex graphs admit $\varepsilon$-aggregators of size $n^{O_{\varepsilon}(1)}$.
We conjecture that every strict hereditary graph class has this property.
Our main result establishes the analogous statement for biclique aggregation, where we cover all bicliques of a bipartite graph by dense induced bipartite subgraphs.
We then build upon this result to show that every hereditary graph class of bounded VC-dimension is polynomially aggregating. We also show that hereditary graph classes with the strong \erdos-Hajnal property are polynomially aggregating, as are comparability graphs, their complements (co-comparability graphs), and $F$-free graphs for every forest $F$. 
Finally, the $n$-vertex graphs in any strict hereditary graph class admit $\varepsilon$-aggregators of size $n^{O_{\varepsilon}(\log\log n)}$.
Most of our proofs yield polynomial-time constructions, and we also discuss some open algorithmic questions.
Several results, including those for biclique aggregation and bounded VC-dimension, also extend to stronger notions of aggregation.

\end{abstract}

\newpage
\pagenumbering{arabic}
\section{Introduction}

Enumerating all maximal cliques in a graph is a classic algorithmic problem with applications in many areas; see the recent survey~\cite{d2025maximal} for an introduction. The recursive backtracking approach introduced by Bron and Kerbosch~\cite{bron1973algorithm} has led to algorithms with essentially optimal worst-case running time~\cite{akkoyunlu1973enumeration,eppstein2013listing,tomita2006worst}, and algorithms with polynomial delay between consecutive outputs are also known~\cite{chiba1985arboricity,johnson1988generating,tsukiyama1977new}.
See~\cite{conte2022overall} for a recent discussion of the techniques in this area.
Unfortunately, every enumeration algorithm faces the same fundamental limitation: the output itself may be exponentially large, since an $n$-vertex graph can have as many as $3^{n/3}$ maximal cliques~\cite{moon1965cliques}.

In this paper, we study a relaxation recently proposed by Alon, Basu, Jain, Kaplan, \L\k{a}cki, and Sullivan~\cite{alon2025aggregating}, which seeks to summarize all cliques via a small collection of dense subgraphs.
Throughout, for any $\varepsilon>0$, we say an $n$-vertex graph is $\varepsilon$-\emph{dense} if it has at least $(1-\varepsilon)\binom{n}{2}$ edges.

\begin{definition}[Clique Aggregator~\cite{alon2025aggregating}]\label{def:aggregator}
    Let $G$ be a graph and $\varepsilon>0$.
    An $\varepsilon$-\emph{aggregator} $\mathcal A$ for~$G$ is a collection of induced subgraphs of $G$ with both of the following properties:
    \begin{itemize}
        \item Every member of $\mathcal A$ is $\varepsilon$-dense.
        \item For every clique $K$ in $G$, there is a member $G[X]\in\mathcal A$ such that $K\subseteq X$.
    \end{itemize}
    The \emph{size} of an $\varepsilon$-aggregator is its number of members.
\end{definition}

Alon \emph{et al.} proved that, for every fixed $\varepsilon\in(0,1)$, every $n$-vertex graph admits an $\varepsilon$-aggregator of quasi-polynomial size, namely $n^{O_\varepsilon(\log n)}$, and gave an algorithm that computes such an aggregator in $n^{O_\varepsilon(\log n)}$ time~\cite{alon2025aggregating}.
The quasi-polynomial bound comes from a recursive branching argument, which we present here in a modified form.
Starting with $V(G)$, output the current induced subgraph if it is $\varepsilon$-dense.
Otherwise, branch over all choices of a vertex $v$, keeping $v$ together with its neighbors whose degree in the current graph is at least that of $v$.
Every clique survives in the branch corresponding to one of its minimum-degree vertices.
If the chosen vertex $v$ is non-adjacent to at least an $\varepsilon/2$-fraction of the other vertices, we discard all these non-neighbors.
Otherwise, since the current graph is not $\varepsilon$-dense, at least an $\varepsilon/2$-fraction of its vertices have smaller degree than~$v$, and we discard them.
Thus the recursion has depth $O_\varepsilon(\log n)$ and at most $n$ children per node, giving the quasi-polynomial bound.

This bound is essentially best possible in general: using a random graph construction, Alon~\emph{et~al.} show that some graphs require aggregators of quasi-polynomial size~\cite{alon2025aggregating}.

The construction behind the upper bound is reminiscent of the graph container method, going back to the work of Kleitman and Winston~\cite{kleitman1982number,samotij2015counting}.
Indeed, after passing to complements, clique aggregation likewise seeks to cover all independent sets by a small family of sparse supersets.
Classical container theorems typically give subexponential-size families of containers and control either container sizes or edge counts relative to the ambient graph~\cite{balogh2018method}.
Our requirement concerns the density of edges within each container: every container $C$ must span at most $\varepsilon\binom{|C|}{2}$ edges, regardless of its size.

\medskip
In this paper, our goal is to understand for which classes of graphs the quasi-polynomial upper bound can be improved to polynomial.
Recall that a graph class is \emph{hereditary} if it is closed under taking induced subgraphs, and \emph{strict} if it is not the class of all graphs.
For hereditary classes, being strict is equivalent to excluding some fixed graph as an induced subgraph.
Although the lower bound of~\cite{alon2025aggregating} rules out aggregators of polynomial size for arbitrary graphs, related results and conjectures suggest that a polynomial bound might hold for every strict hereditary class.

For example, the \erdos-Hajnal conjecture predicts cliques or independent sets of polynomial size in every strict hereditary class, whereas these can have only logarithmic size in arbitrary graphs~\cite{erdos1989ramsey,chudnovsky2014erdos,loglogEH}.
Similarly, R\"odl's theorem~\cite{R86} guarantees that, for every fixed $\varepsilon\in(0,1/2)$, every graph in a strict hereditary class contains an induced subgraph of linear size whose edge density is at most $\varepsilon$ or at least $1-\varepsilon$, whereas random graphs show that only logarithmic size can be guaranteed in general.
A closer quantitative parallel comes from clique-stable set separation.
Every graph admits a quasi-polynomial size family of cuts separating every clique from every disjoint independent set~\cite{yannakakis1991expressing}, and this bound is tight in general~\cite{Goos15,BBGJK21,Pabbaraju26}.
Nevertheless, polynomial size is conjectured to suffice for every strict hereditary class~\cite{BLT14}.

These parallels motivate us to conjecture the same behavior for clique aggregation.
We call a graph class \emph{polynomially aggregating} if, for every fixed $\varepsilon>0$, its $n$-vertex graphs admit $\varepsilon$-aggregators of size polynomial in $n$, with the polynomial allowed to depend on the class and on $\varepsilon$.

\begin{conjecture}\label{conj:strict-classes-are-aggregating}
    Every strict hereditary graph class is polynomially aggregating.
\end{conjecture}

Viewing graphs through their adjacency matrices suggests a natural analogue of \cref{conj:strict-classes-are-aggregating}.
A clique corresponds to a principal\footnote{Recall that a submatrix is \emph{principal} if its row and column index sets are identical.} submatrix whose off-diagonal entries are all $1$, and clique aggregation covers these by a small family of principal submatrices whose off-diagonal entries are almost all~$1$.
Instead of considering principal submatrices, we can allow the row and column sets to be chosen independently: the naturally corresponding problem asks us to cover every all-$1$ submatrix by a submatrix with at least a $(1-\varepsilon)$-fraction of $1$ entries.

Our first result resolves this analogue in full: for every strict hereditary class $\mathcal M$ of binary matrices\footnote{For matrix classes, heredity means closure under taking submatrices and permuting rows and columns.} and every fixed $\varepsilon>0$, we prove that each matrix in $\mathcal M$ admits a polynomial-size family of submatrices, each with at least a $(1-\varepsilon)$-fraction of $1$ entries, such that every all-$1$ submatrix is contained in one of them.
Interpreting rows and columns as the two vertex classes of a bipartite graph, our result says that every strict hereditary class of bipartite graphs is polynomially biclique-aggregating, with the definition extended naturally to covering bicliques by almost complete bipartite subgraphs.

Our proof uses the fact that strict hereditary classes of binary matrices have bounded Vapnik-Chervonenkis (VC) dimension.
Building on this approach, we then establish the corresponding result for clique aggregation: every hereditary graph class of bounded VC-dimension is polynomially aggregating.
Both results yield polynomial-time constructions for fixed parameters.

Our results also extend beyond bounded VC-dimension.
Polynomial aggregation follows readily for hereditary classes with the so-called strong \erdos-Hajnal property.
We generalize this observation by introducing the \emph{dense \erdos-Hajnal property}, which relaxes complete pairs to arbitrarily dense pairs of linear size, and proving that it suffices for polynomial aggregation.
This more flexible condition applies to a broad range of graph classes, including co-comparability graphs and hereditary classes excluding any fixed forest.
Using a separate argument, we also establish polynomial aggregation for comparability graphs.

\smallskip
Finally, after the rest of the paper had been drafted, we used AI to identify further results and generate their proofs.
In particular, this yielded an improved bound of $n^{O_{\mathcal C,\varepsilon}(\log\log n)}$ for $\varepsilon$-aggregators in every strict hereditary class $\mathcal C$.
This improvement over the general $n^{O_\varepsilon(\log n)}$-bound provides further support for \cref{conj:strict-classes-are-aggregating}.

We now give a more detailed overview of our results and the main ideas behind their proofs.

\subsection{Bounded VC-dimension I: biclique aggregation}\label{intro:bicliques}
We first present our main result: every matrix in a strict hereditary class $\mathcal M$ of binary matrices admits a polynomial-size family of dense submatrices covering every all-$1$ submatrix.
Viewing the rows and columns as the partite sets of a bipartite graph, we will present our result with respect to the following analogue of~\Cref{def:aggregator}. 
We say a bipartite graph on parts $L, R$ is $\varepsilon$-\emph{dense} if it contains at least $(1-\varepsilon)|L||R|$ edges.
\begin{definition}[Biclique Aggregator]\label{def:biclique-agg}
Let $G$ be a bipartite graph on parts $L, R$, and $\varepsilon > 0$. An $\varepsilon$-biclique-aggregator $\mathcal A$ for $G$ is a collection of induced subgraphs of $G$ with both of the following properties:
\begin{itemize}
    \item Every member of $\mathcal A$ is $\varepsilon$-dense.
    \item For every biclique $(K_L, K_R)$ in $G$, there is a member $G[X_L \uplus X_R] \in \mathcal A$ such that $K_L \subseteq X_L$ and $K_R \subseteq X_R$. 
\end{itemize}
The \emph{size} of an $\varepsilon$-biclique-aggregator is its number of members.
\end{definition}

Note that at first glance, biclique aggregation appears to have roughly the same difficulty as clique aggregation: quasi-polynomial biclique aggregators exist for all bipartite graphs, while random bipartite graphs provide a matching lower bound; see~\Cref{sec:general-graphs} for the details, which are straightforward adaptations of the techniques used in the clique setting. However, in the bipartite setting, we are able to completely resolve the analogue of~\Cref{conj:strict-classes-are-aggregating}.

\begin{restatable}{theorem}{mainbicliqueresult}\label{thm:strict-bipartite-classes-agg-bicliques}
Every strict hereditary class of bipartite graphs is polynomially biclique-aggregating.
\end{restatable}

We make use of the fact that every strict hereditary class of bipartite graphs has bounded VC-dimension~\cite{bousquet2015identifying}. Thus motivated, we use an array of tools from the related theory, starting with the classical $\varepsilon$-approximation theorem of Vapnik and Chervonenkis~\cite{VC71} and the Sauer-Shelah Lemma~\cite{Sauer72,Shelah72}. We then derive more tools based on ideas from discrepancy theory and von Neumann's Minimax Theorem~\cite{vN28}.
Some of the tools we derive are non-standard, and we believe they may be of further interest in the context of VC-dimension theory. See~\Cref{sec:basic-tools} for a presentation of our technical lemmas; we will also point out where these lemmas are used in the informal arguments presented in this section. 
We now give an overview of our proof of~\Cref{thm:strict-bipartite-classes-agg-bicliques}; the formal version is in~\Cref{sec:bicliques}.

Let~$G$ be a bipartite graph on parts $L$ and $R$ with VC-dimension at most $d$, and consider a biclique $(K_L, K_R)$ of $G$.
We describe the construction of the member of the aggregator that will contain this biclique. 
In order to guarantee that the aggregator has polynomial size, we make sure that this member of the aggregator can be specified using a bounded amount of information from~$G$.
Since we need to preserve both sides of the biclique, a natural way to achieve this is to consider intersections of the neighborhoods of a bounded number of vertices from one side of the biclique. That is, we consider subsets $S \subseteq L$ defined as $\bigcap_{v \in C} N(v)$, where $C$ is any subset of $K_R$ of size bounded by a constant depending only on $\varepsilon$ and the VC-dimension~$d$.
Let $\mathcal{D}$ be the collection of all such definable sets $S$.
Note that since every vertex in~$K_R$ contains $K_L$ in its neighborhood, every set $S \in \mathcal{D}$ contains $K_L$.

We then form an auxiliary bipartite graph $\Gamma$ with parts $\mathcal{D}$ and $K_R$, where we join $S \in \mathcal{D}$ to $r \in K_R$ whenever $r$ is $\eta$-dense to $S$, i.e., is adjacent to at least a $(1 - \eta)$-fraction of $S$, for some parameter $\eta$ depending only on~$\varepsilon$.
Since $(K_L, K_R)$ is a biclique, we can use von Neumann's Minimax Theorem, together with a standard $\eta$-approximation result for bounded VC-dimension, to obtain a probability distribution $\mu$ on $\mathcal D$ such that for every $r \in K_R$ the neighborhood of $r$ in $\Gamma$ has weight at least $1-\eta$. In other words, for each $r \in K_R$, sampling from $\mathcal D$ according to the distribution $\mu$ produces a set $S$ to which $r$ is $\eta$-dense with probability at least $1 - \eta$. 

The next goal is to obtain a bounded-size subcollection of $\mathcal D$ with the same property (concerning probability distributions), up to a small loss.
If $\Gamma$ had bounded VC-dimension, this would follow immediately from the existence of $\eta$-approximations of constant size, i.e., the classic approximation result of Vapnik and Chervonenkis~\cite{VC71}. 
However, $\Gamma$ need not have bounded VC-dimension in general.
To overcome this, we construct a bipartite graph $\Gamma'$ on parts $\mathcal{D}$ and $K_R$ which contains $\Gamma$ as a subgraph, has bounded VC-dimension, and such that every edge of $\Gamma'$ corresponds to a $2\eta$-dense pair.
Using the existence of $\eta$-approximations in $\Gamma'$, we obtain a bounded collection $X_1, \ldots, X_k \in \mathcal{D}$ such that every $r \in K_R$ is $2\eta$-dense to all but a $2\eta$-fraction of the sets $X_i$.
Importantly, the collection of all $X_i$ can be described using only a constant number of vertices from $K_R$.

It now remains to convert this bounded collection $X_1, \ldots, X_k$ into a single subset $H_L \subseteq L$. 
We find a set $X$ containing $X_1\cap\ldots\cap X_k$ such that every vertex of $R$ that is $2\eta$-dense to all but a $2\eta$-fraction of the sets $X_i$ is $\varepsilon$-dense to $X$.
Importantly, this set $X$ only depends on $G$ and on the tuple $(X_1, \ldots, X_k)$ but is independent of $K_R$.
Notice that this differs somewhat from the standard notion of approximation in VC-dimension theory, as instead of minimizing the size of the approximation $X$, we wish to ensure that it contains the ``core'' $X_1 \cap \ldots \cap X_k$ while preserving these density guarantees. The necessary technical lemma is formalized as~\Cref{prop:approx-core}, and follows by combining existing VC-dimension results with tools from discrepancy theory. We also show that the assumption of bounded VC-dimension is necessary for~\Cref{prop:approx-core} to be true; see~\Cref{lemma:large-core-VC-necessary}.

Because every $X_i$ contains $K_L$ and $X$ contains $X_1 \cap \ldots \cap X_k$, it also contains $K_L$.
Then taking $H_L = X$ and $H_R$ as the subset of $R$ consisting of all vertices which are $\varepsilon$-dense to $X$ yields the desired element $G[H_L \uplus H_R]$ of the biclique-aggregator~$\mathcal A$. 

Regarding the size of~$\mathcal A$, recall that each set $S \in \mathcal D$ is definable by a constant number of vertices from $R$, and thus $\mathcal D$ has polynomial size. We can then construct the aggregator by considering every subcollection $X_1, \ldots, X_k \in \mathcal D$ of size $k$, where $k$ depends only on the VC-dimension $d$ and the parameter $\varepsilon$. This idea of considering sets that are definable using a bounded number of vertices and then constructing larger sets by applying some majority-based rules is inspired by the work of Moran and Yehudayoff~\cite{MY16}.

Furthermore, observe that by our choice of $H_R$, every vertex of $H_R$ has at least $(1-\varepsilon)|H_L|$ neighbors in $H_L$.
We call an $\varepsilon$-biclique-aggregator satisfying this latter property, or its symmetric counterpart with the two sides exchanged, \emph{one-sided uniformly strong}.
Thus, we have in fact proved that every strict hereditary class of bipartite graphs is polynomially one-sided uniformly strongly biclique-aggregating.

\subsection{Bounded VC-dimension II: from bicliques to cliques}\label{intro:VC-dim-cliques}

It turns out that studying biclique aggregation is also a useful stepping stone toward studying clique aggregation. To understand why, we need another definition. Note that this definition also addresses a natural critique of~\Cref{def:aggregator}, namely that the density requirement does not ensure that a clique is ``well-represented'' by the member of the aggregator containing it. 
As an extreme example, observe that if $K_1$ and $K_2$ are cliques with $K_2$ sufficiently large compared with $K_1$, then $G[K_1 \cup K_2]$ is $\varepsilon$-dense even if they are disjoint and there are no edges between them.

\begin{definition}[Clique Snare]\label{def:snare}
    Let $G$ be a graph and $\varepsilon > 0$. An $\varepsilon$-\emph{snare} $\mathcal A$ for $G$ is a collection of induced subgraphs of $G$ such that for each clique $K$ in $G$, there is a member $G[X] \in \mathcal A$ with both of the following properties.
    \begin{itemize}
        \item $K \subseteq X$, and
        \item For every $v \in K$, $|N[v] \cap X| \geq (1 - \varepsilon)\cdot|X|$.
    \end{itemize}
    The \emph{size} of an $\varepsilon$-snare is its number of members.
\end{definition}

Now, consider the \emph{bipartite cover} $\widehat G$ of a graph $G$. Formally, given $G = (V, E)$, the bipartite cover $\widehat G$ is formed by taking two copies $V_L, V_R$ of $V$, and adding edges $v_Lv_R$ for every $v \in V$ and $u_Lv_R, v_Lu_R$ for every $uv \in E$. Notably, if $G$ has bounded VC-dimension then so does~$\widehat G$, and it is straightforward (see~\Cref{sec:strong-aggregation-in-VC-dim}) to use a one-sided uniformly strong biclique aggregator for $\widehat G$ to construct a snare for $G$. Thus,~\Cref{thm:strict-bipartite-classes-agg-bicliques} implies that the class of graphs with bounded VC-dimension is polynomially snaring.

To resolve~\Cref{conj:strict-classes-are-aggregating} in classes of bounded VC-dimension, the remaining work is therefore to show that we can use a polynomial snare to construct a polynomial aggregator. We now sketch how to achieve this step using bounded VC-dimension, though we will see later how to remove this assumption.
The formal version of the following overview is in~\Cref{sec:amalgamation-implies-aggregation-in-vc-dim}.

Let $G$ be a graph with VC-dimension at most $d$. We construct a sequence $\mathcal S_0,~\mathcal S_1, \ldots, \mathcal S_c$ of polynomial-size collections of induced subgraphs of $G$, where $c$ is a constant depending only on $\varepsilon$. Let $\mathcal S_0$ be a polynomial-size $\eta$-snare for $G$, where $\eta$ is sufficiently small compared to $\varepsilon$. We now describe the construction of $\mathcal S_{1}$ from $\mathcal S_0$. 
For each induced subgraph $G[X] \in \mathcal S_0$, if $G[X]$ is $\varepsilon$-dense then we add it to $\mathcal S_1$. 
Otherwise, if $G[X]$ is not $\varepsilon$-dense, then we compute a polynomial-size $\eta$-snare $\mathcal S_{X}$ for $G[X]$. For each element $G[X'] \in \mathcal S_X$, we again consider two cases. If $G[X']$ is $\varepsilon$-dense, then we add $G[X']$ to $\mathcal S_1$. Otherwise, we extract the subset $Y$ consisting of all the vertices of $X'$ with very high degree in $G[X']$, and add $G[Y]$ to $\mathcal S_1$. This completes the construction of $\mathcal S_1$.
For each $i>1$, we construct $\mathcal S_i$ from $\mathcal S_{i-1}$ in the same way.
It follows by induction that, for every $i\in[c]$ and every clique $K$, some $G[X]\in\mathcal S_i$ satisfies $K\subseteq X$.
All of the $\varepsilon$-dense elements of our final collection $\mathcal S_c$ can be added directly to an $\varepsilon$-aggregator for $G$.

It remains to handle the cliques covered by elements $G[X] \in \mathcal S_c$ which are not $\varepsilon$-dense. In this case, $G[X]$ must have been constructed via a sequence of extractions of high-degree vertices. Let $G[X_0] \in \mathcal S_0, G[X_1] \in \mathcal S_1, \ldots $ be the relevant sequence of induced subgraphs, and let $W_i$ consist of the vertices discarded by the high-degree test within the snare member used in round $i$. By our construction and choice of parameters, we can show that each $W_i$ has size at least $|X|$, and furthermore whenever $j > i$, every vertex in $W_j \cup X$ is dense to $W_i$. The natural idea is then to use these~$W_i$'s to form the disjoint parts of a dense multipartite graph containing $X$.

Unfortunately, to obtain density via this argument we need the $W_i$'s to have roughly equal size, and our construction does not ensure this. To overcome this final challenge, we use the bounded VC-dimension of $G$ to replace each $W_i$ by a subset $Z_i$ such that each $Z_i$ has size equal to~$|X|$, and the density of vertices in $Z_j \cup X$ to $Z_i$ (for all $j > i$) is approximately preserved. We can then use these $Z_i$'s, together with $X$, to form the desired dense multipartite graph.

Notice that this last approximation step once again differs from the classic $\varepsilon$-approximation result of Vapnik and Chervonenkis~\cite{VC71}. First, we want each approximation $Z_i$ to be a set, rather than a multiset. Second and more importantly, instead of asking for each $Z_i$ to have constant size, we are asking for each $Z_i$ to have size precisely $|X|$, which may be large. The necessary technical lemma (\Cref{lem:large-eps-approx}) follows from standard ideas in discrepancy theory.

Putting everything together, we establish~\Cref{conj:strict-classes-are-aggregating} in classes of bounded VC-dimension.

\begin{restatable}{theorem}{aggVC}\label{thm:agg-in-bounded-vc-dim}
Every hereditary graph class with bounded VC-dimension is polynomially aggregating. 
\end{restatable}

Moreover, for every clique $K$, our construction in fact gives a member $G[X]\in\mathcal A$ with $K \subseteq X$ such that $|N[v]\cap X| \geq (1-\varepsilon)|X|$ for every $v\in K$.
We call an $\varepsilon$-aggregator satisfying this property \emph{strong}.
Thus, we have actually proved that every hereditary graph class with bounded VC-dimension is polynomially strongly aggregating.

\medskip
\noindent\textbf{Perspectives: aggregation vs. snaring.}
Polynomial \emph{strong} aggregation does not hold for all strict hereditary graph classes.
Indeed, even the analogue of~\Cref{conj:strict-classes-are-aggregating} where ``aggregating'' is replaced by ``snaring'' is false: co-bipartite graphs are not polynomially snaring.

To see this, we make use of our quasi-polynomial lower bound for biclique aggregation in bipartite graphs (\Cref{sec:biclique-lower-bounds}).
Let $G$ be a bipartite graph with parts $L$ and $R$, and form $G'$ by making both parts cliques.
Every biclique $(K_L,K_R)$ of $G$ becomes a clique $K_L\cup K_R$ of $G'$.
If a snare element $G'[X_L\cup X_R]$ witnesses this clique and $|X_L|\ge |X_R|$, then every vertex of $K_R$ has at most $\varepsilon(|X_L|+|X_R|)\le 2\varepsilon|X_L|$ non-neighbors in $X_L$.

Thus, an $\varepsilon$-clique-snare for $G'$ yields a $2\varepsilon$-biclique-aggregator for $G$ of the same size.
Indeed, for each snare element $X_L\cup X_R$, retain the larger side and, on the other side, keep only vertices adjacent to at least a $(1-2\varepsilon)$-fraction of it.
The resulting bipartite subgraph is $2\varepsilon$-dense and still contains every biclique witnessed by that snare element.
The quasi-polynomial lower bound therefore carries over to snares for co-bipartite graphs.

Interestingly, while we cannot hope for polynomial strong aggregation in every strict hereditary class, a quasi-polynomial bound holds in general. In fact, we can say a bit more. We call an aggregator $\mathcal A$ \emph{uniformly strong} if for every member $G[X] \in \mathcal A$, the following condition holds: for every $v \in X$, $|N[v] \cap X| \geq (1 - \varepsilon)|X|$. Notice that, intuitively, our notion of uniformly strong aggregation extends our notion of strong aggregation by enforcing the minimum degree condition on every vertex of $G[X]$, rather than just those in a clique $K \subseteq X$.

\begin{restatable}{theorem}{quasipolyuniformlystrongagg}
\label{thm:quasi-poly-uniformly-strong-aggregation}
The class of all graphs is quasi-polynomially uniformly strongly aggregating.
\end{restatable}

The proof is essentially via the recursive algorithm described on the first page. The analogous result also holds for uniformly strong biclique aggregation. See~\Cref{sec:general-graphs}.

\subsection{Dense \erdos-Hajnal graphs}\label{intro:DEH-graphs}

We next turn our attention to another very broad class of graphs: those with the \emph{strong \erdos-Hajnal} (SEH) property. A class $\mathcal C$ has the SEH property if there exists a positive constant $c$ such that every $n$-vertex graph $G \in \mathcal C$ with $n \geq 2$ has two disjoint vertex subsets $A, B$, each of size at least $c\cdot n$, which are either \emph{complete} (every edge between $A$ and $B$ exists) or \emph{anticomplete} (no edge between $A$ and $B$ exists). 

The SEH property is very broad. For classes defined by finitely many forbidden induced subgraphs, Chudnovsky, Scott, Seymour, and Spirkl~\cite{CSSS20} obtained a complete characterization: such a class has the SEH property if and only if the forbidden family contains a forest and the complement of a forest.
Another general result in this area is due to Bonamy and Geniet \cite{BG25}, who proved that classes of bounded \emph{merge-width} have the SEH property.
Merge-width is a graph parameter that was recently introduced by Dreier and Toru\'{n}czyk \cite{DT25}. 
Classes of bounded merge-width encompass classes of bounded degree (or even bounded expansion) and classes of bounded clique-width (or even twin-width).
Finally, Chudnovsky and Oum proved that for every fixed graph~$H$, the class of $H$-vertex-minor-free graphs has the SEH property~\cite{chudnovsky2018vertex}. 
It was later conjectured by Kim and Oum that the SEH property holds as well for $H$-pivot-minor-free graphs~\cite{kim2021erdHos}, and Davies has recently confirmed this conjecture~\cite{davies2025pivot}.

We generalize the SEH property to consider anticomplete or \emph{dense} pairs. Formally, we say that~$\mathcal C$ has the \emph{dense \erdos-Hajnal} (DEH) property if for every $\varepsilon > 0$, there exists a positive constant $c_\varepsilon$ such that every $n$-vertex graph $G \in \mathcal C$ with $n \geq 2$ has two disjoint vertex subsets $A, B$, each of size at least $c_\varepsilon\cdot n$, which are either anticomplete or $\varepsilon$-\emph{dense} (at least $(1 - \varepsilon)|A||B|$ edges between $A$ and $B$ exist).

Clearly, the SEH property implies the DEH property. To ensure that we are not introducing extra technical work for no reason, we begin by showing that the converse is not true. In particular, we show that while co-comparability graphs do not have the SEH property~\cite{F06}, they do have the DEH property (\Cref{lemma:co-comparability-has-DEH}). Our proof is based on a case analysis concerning vertex degrees.
Also, a standard random graph construction shows that, for every forest $F$ that is not an induced subgraph of $P_4$, the class of $F$-free graphs does not have the SEH property.
Nevertheless, we show in~\Cref{lemma:forest-free-DEH} that $F$-free graphs have the DEH property for every forest $F$. This follows readily by combining a theorem of Chudnovsky, Scott, Seymour, and Spirkl~\cite{CSSS20} on induced forests in sparse graphs with a structural theorem of R\"odl~\cite{R86}.

Our main result in this section is that the DEH property suffices for polynomial aggregation.

\begin{restatable}{theorem}{DEHaggregating}\label{thm:DEH-implies-aggregating}
 Every hereditary graph class with the DEH property is polynomially aggregating. 
\end{restatable}

Our proof is based on a win/win strategy. In the first case, there exists an anticomplete pair $(A, B)$, each of linear size. Then every clique is contained in $V \setminus A$ or $V \setminus B$, so we may conclude quickly by induction. 
In the other case, we may assume that we only find dense pairs, even if we recurse into an induced subgraph a constant number of times. We leverage this assumption to bootstrap a vertex subset~$D$ of linear size which induces an $\varepsilon'$-dense subgraph, for $\varepsilon' \ll \varepsilon$.

We now describe how to build an aggregator; the details are in~\Cref{sec:deh-implies-aggregation}.
Since $G[D]$ is dense, we include it in our aggregator. Next we aggregate all cliques in $V \setminus D$ via a recursive algorithm similar in spirit to the one of~\cite{alon2025aggregating} described on the first page. Beginning with $V_0 \coloneqq V \setminus D$, we consider the subset $V_0' \subseteq V_0$ consisting of all vertices with very high degree in $G[V_0]$. If $V_0'$ is much smaller than $D$, then we can use the $\varepsilon'$-density of $D$ to prove that $G[V_0' \cup D]$ is $\varepsilon$-dense, so we add this subgraph to our aggregator. Otherwise, if $V_0'$ is large relative to $D$, then it is also large relative to $V_0$, and we can use the minimum degree condition to show that $G[V_0']$ is $\varepsilon$-dense; we then add $G[V_0']$ to our aggregator. We have now aggregated all cliques with very high minimum degree in $V_0$.

To aggregate the cliques containing at least one low-degree vertex, we branch on all choices of $v \in V_0 \setminus V_0'$, i.e., all vertices with low degree. We discard the non-neighbors of $v$ and recurse on the closed neighborhood of $v$ in the current set. Notice that in the branch corresponding to~$v$, all of the cliques containing $v$ survive. Furthermore, by our definition of low-degree, each recursion discards a constant fraction of the vertices, hence if we reach a certain constant recursion depth, the number of remaining vertices will be much less than $|D|$. Then we can simply add $D$ to these remaining vertices to obtain an $\varepsilon$-dense subgraph. Since the recursion depth is constant and at each node we consider at most $n$ vertices, the total size of the recursion is polynomial.

We have now aggregated all cliques in $D$ and all cliques in $V \setminus D$, but there may be cliques touching both sets which are only covered by the union of some pair of induced subgraphs in our aggregator. 
That is, we have constructed a \emph{$2$-fold $\eta$-aggregator}, for some $\eta \ll \varepsilon$, and we need to transform it into an $\varepsilon$-aggregator.
We overcome this last challenge via yet another recursive algorithm.
Let $G[A]$ and $G[B]$ be two members of this family.
We construct a polynomial-size $\varepsilon$-aggregator for $G[A\cup B]$.
Assume $|A|\ge |B|$. We keep $A$ fixed and repeatedly restrict $B$.
At the start of each recursive call, if the current set $B$ is much smaller than $A$, then $G[A\cup B]$ is $\varepsilon$-dense, so we add it to the aggregator and stop.
Otherwise, $|B|$ is comparable to $|A|$, so $B$ still contains a constant fraction of its original vertices and $G[B]$ remains dense.

Let $A'$ be the subset of $A$ consisting of all vertices with at least $(1-\varepsilon)|B|$ neighbors in $B$.
We add $G[A'\cup B]$ to our aggregator.
If $A'$ is large relative to $B$, then it is also large relative to $A$, so $G[A']$ inherits density from $G[A]$.
Together with the density of $G[B]$ and of the edges between $A'$ and $B$, this ensures that $G[A'\cup B]$ is $\varepsilon$-dense.
If $A'$ is small relative to $B$, adding $A'$ to the dense subgraph $G[B]$ preserves $\varepsilon$-density.
We have now aggregated all cliques $K\subseteq A\cup B$ such that every vertex of $K\cap A$ has high degree in $B$.

For the remaining cliques, we branch on every choice of $v\in A\setminus A'$, recursing on $A$ and $B\cap N(v)$.
Each such clique survives in a branch corresponding to one of its vertices in $A\setminus A'$.
Each branch discards at least an $\varepsilon$-fraction of $B$, so the stopping rule applies after a constant number of rounds.
The recursion therefore has polynomial size.
This argument is formalized in~\Cref{lemma:2-fold-agg-implies-agg}.

Notice that to prove~\Cref{thm:DEH-implies-aggregating}, we have used the following basic observation twice: if $X_1, X_2 \subseteq~V$, $|X_1| \ll |X_2|$, and $G[X_2]$ is very dense, then $G[X_1 \cup X_2]$ must also be (slightly less) dense. This style of argument is sufficient for aggregation, where the goal is to obtain dense subgraphs, but it is entirely inadequate for snaring, where we wish to ensure that each vertex in a clique $K$ has large degree in its containing subgraph. Indeed, we cannot hope to show that the DEH property implies polynomial strong aggregation, or even polynomial snaring. This is because we have already seen that co-bipartite graphs are not polynomially snaring, but it is easy to check that they have the SEH property.

\subsection{Comparability graphs}\label{intro:comparability}

Recall that co-comparability graphs have the DEH property (\Cref{lemma:co-comparability-has-DEH}). 
Interestingly, their complements, the comparability graphs, do not share this property, as can be seen from Fox's proof that neither class has the SEH property~\cite{F06}.
Thus, while~\Cref{thm:DEH-implies-aggregating} shows polynomial aggregation for co-comparability graphs, it leaves the question open for comparability graphs. We resolve this situation in~\Cref{sec:comparability-graphs}.

\begin{restatable}{theorem}{poset} \label{thm:comparability-aggregagate}
    The class of comparability graphs is polynomially aggregating.
\end{restatable}

Here is a first naive strategy to prove \cref{thm:comparability-aggregagate}.
Recall that every comparability graph ${G = (V, E)}$ corresponds to a partial order $\prec$ on $V$, such that $uv \in E$ if and only if $u \prec v$ or $v \prec u$.
Given two elements $u, v \in V$, let $]u, v[$ denote the open interval $\{w \in V : u \prec w \prec v\}$, and define the half-open $[u, v[,\; ]u, v]$ and the closed $[u, v]$ analogously.
Consider now a clique~$K$ in $G$, which corresponds to a chain $x_1 \prec x_2 \prec \ldots \prec x_c$ for $\prec$.
A natural attempt to build an $\varepsilon$-dense subgraph of $G$ that contains $K$ is to find an adequate set of elements $y_1 \prec \ldots \prec y_k \in V$ with $k = f(\varepsilon)$, such that every $x_j$ is contained in an interval $[y_i, y_{i+1}]$, and consider the union of the pairwise complete intervals $[y_1, y_2[, [y_2, y_3[ \ldots, [y_{k-1}, y_k]$.
For this strategy to work, we would need all the sets $[y_i, y_{i+1}[$ to have roughly the same size, which we are not able to obtain directly.

To overcome this, we employ a slight modification of the strategy described above, together with an application of the 
Poincaré-Miranda Theorem~\cite{P83,P84,M40}, or equivalently the Brouwer fixed point theorem~\cite{B11}. For the chain $x_1 \prec x_2 \prec \ldots \prec x_c$ corresponding to a clique $K$, we consider the bivariate interval function defined by $\mu(i, j) \coloneqq |] x_i, x_j [|$, which tracks the number of vertices greater than $x_i$ and smaller than $x_j$ according to $\prec$. After defining a continuous real-valued extension~$f$ of $\mu$, we apply the Poincaré-Miranda Theorem to assert the existence of a \emph{$k$-division}, i.e., an increasing sequence of points $p_0, p_1, \ldots, p_k$ such that $f(p_0, p_1) = \dots = f(p_{k-1}, p_k)$.
After rounding back to the discrete setting, this $k$-division yields a vertex set partitioned into $k=O(1/\varepsilon)$ parts of roughly equal size, with all edges between distinct parts present, as desired.
The details are in~\Cref{sec:comparability-graphs}.

\subsection{Efficient algorithms}\label{intro:efficient-algs}

The VC-dimension tools we develop in~\Cref{sec:basic-tools} have algorithmic interpretations, and thus our clique and biclique aggregation results imply polynomial-time algorithms when the VC-dimension is bounded.
Meanwhile, our arguments for classes with the dense \erdos-Hajnal property are also algorithmic, with running times depending on how efficiently dense or anticomplete pairs can be found. Since both properties are very broad, an interesting direction is to obtain faster aggregation algorithms in more restrictive classes.

We initiate this direction by studying cographs, i.e., $P_4$-free graphs, which lie in the intersection of the two classes discussed above. Another reason why cographs are a compelling target is that they are exactly the graphs with twin-width~$0$~\cite{bonnet2021twin}, and are exactly the graphs with clique-width at most~$2$~\cite{courcelle2000upper}.

A cograph $G$ admits a binary decomposition tree $T$ whose leaves are the vertices of $G$ and whose internal vertices indicate either joins (+) or disjoint unions (-). Two leaves share an edge in $G$ if and only if their least common ancestor in this tree is a $+$ node. This interpretation also allows for efficient aggregator construction. Essentially, by iterating over all suitable subsets of $O(1/\varepsilon)$ nodes in $T$, we construct a family of $n^{O(1/\varepsilon)}$ induced subgraphs divided into mutually complete parts, each small compared with the whole subgraph, ensuring the required density. The details are in~\Cref{sec:cographs}. Importantly, the construction also runs in $n^{O(1/\varepsilon)}$ time.

With this algorithm for cographs as a starting point, we suggest that it would be very interesting to explore efficient aggregation algorithms for graphs of bounded twin-width. Despite some effort, we do not know the answer to the following question.

\begin{question}
 Is there an algorithm which takes as input an $n$-vertex graph $G$ and a contraction sequence witnessing that $G$ has twin-width at most $k$, and produces an $\varepsilon$-aggregator for~$G$ in $f(k)\cdot n^{g(1/\varepsilon)}$ time?
\end{question}

Another interesting direction is to consider efficient summarization of given cliques: Given~$G$ and a clique~$K$, can we efficiently produce~$X \supseteq K$ such that~$G[X]$ lies in some fixed polynomial-size aggregator for~$G$? More formally, we desire an efficiently computable function $f$ assigning to each clique $K$ of $G$ a vertex set $f(K) \supseteq K$ inducing an $\varepsilon$-dense subgraph, such that the image of $f$ has polynomial size.

An obvious but uninteresting brute-force approach is to simply construct an aggregator for~$G$ and then search for~$K$ in its elements. The more interesting regime is when we insist that the construction of~$f(K)$ occurs more quickly than the fastest known aggregation algorithm.

Here again, cographs are instructive. Our proof in~\Cref{sec:cographs} implies not only an $n^{O(1/\varepsilon)}$-time aggregation algorithm, but also an $O(n^2)$-time algorithm which, given a clique $K$, produces a member of the resulting aggregator containing $K$. The aggregator itself is not required as input.

Does there always exist an algorithm which beats the brute-force approach? We do not know the answer. For example, in our proof of polynomial aggregation for comparability graphs, we rely upon the Poincaré-Miranda theorem in a non-constructive way to assert that some dense member of our aggregator contains a given clique $K$. Thus, to actually produce the dense subgraph containing~$K$, we do not know of a method faster than brute force. 

\subsection{Further results: interaction with AI}\label{intro:AI}

The main mathematical ideas described thus far are due to us, the human authors. After drafting our results, in December 2026, we gave a PDF of our manuscript to several publicly available frontier AI models, along with a simple directive: improve our results. 
The models developed several interesting ideas, which we now summarize. The details are in~\Cref{sec:AI-section}. Though the proofs in that section are LLM-generated, we have made some effort to improve the exposition, and we take full responsibility for the correctness of the results.

\medskip
\noindent\textbf{Improved bounds in strict hereditary classes.}
None of the models were able to prove or refute~\Cref{conj:strict-classes-are-aggregating}. However, they did discover that by excluding any fixed induced subgraph, we can improve upon the best-possible $n^{O_\varepsilon(\log n)}$ bound in general graphs.

\begin{restatable}{theorem}{loglogaggregation}\label{thm:loglog-aggregation}
    Let $\mathcal C$ be a strict hereditary class of graphs and let $\varepsilon\in(0,1)$.
    Every $n$-vertex graph in $\mathcal C$ admits an $\varepsilon$-aggregator of size $n^{O_{\mathcal C,\varepsilon}(\log\log n)}$.
    Moreover, such an aggregator can be constructed in $n^{O_{\mathcal C,\varepsilon}(\log\log n)}$ time.
\end{restatable}

We view~\Cref{thm:loglog-aggregation} as very encouraging evidence toward \cref{conj:strict-classes-are-aggregating}.
The proof follows a win/win strategy.
If a graph contains many cliques of a fixed order, we find a large dense subset and can conclude as in the dense-subgraph case of the proof of~\cref{thm:DEH-implies-aggregating}.
Otherwise, we cover all its cliques by not too many smaller vertex sets and recurse inside each of them.
The quantitative bounds in these two cases ensure that $O(\log\log n)$ rounds suffice to complete the construction. See~\Cref{sec:AI:loglog-section} for the details.

\medskip
\noindent\textbf{Snaring, strong, and uniformly strong aggregation.}
Recall that our proof of~\Cref{thm:agg-in-bounded-vc-dim} actually showed that classes of bounded VC-dimension are polynomially strongly aggregating. It turns out that, after rescaling $\varepsilon$, a simple pruning algorithm can convert a strong aggregator into a uniformly strong aggregator (recall the definition given above \Cref{thm:quasi-poly-uniformly-strong-aggregation}). 

\begin{restatable}{lemma}{fromstrongtouniformlystrong}\label{lem:spa-iff-uspa}
    A class of graphs is polynomially strongly aggregating if and only if it is polynomially uniformly strongly aggregating.
\end{restatable}

Combining~\Cref{lem:spa-iff-uspa} with~\Cref{thm:agg-in-bounded-vc-dim} immediately yields the following improvement.

\begin{corollary}
    Every hereditary graph class with bounded VC-dimension is polynomially uniformly strongly aggregating.
\end{corollary}

In the proof of~\Cref{thm:agg-in-bounded-vc-dim}, we used bounded VC-dimension to trim the layers $W_i$ to equal size while preserving the relevant neighborhood densities.
This step can actually be done without a VC-dimension bound; see~\Cref{lem:sampled-layers} in~\Cref{sec:AI:snaringtoaggregation}.
Together with~\Cref{lem:spa-iff-uspa}, this gives the following equivalence.
Note that the heredity condition remains, since the algorithm applies the polynomial snaring property inside successive induced subgraphs.

\begin{restatable}{lemma}{polysnaringiffuspa}\label{lem:poly-snaring-iff-uspa}
    A hereditary class of graphs is polynomially snaring if and only if it is polynomially uniformly strongly aggregating.
\end{restatable}

\medskip
\noindent\textbf{Balanced separators.} In an $n$-vertex graph $G$, a set $S \subseteq V(G)$ is a \emph{balanced separator} if $V(G) \setminus S$ can be partitioned into two anticomplete sets of size at most $2n/3$ each.
AI observed the following implication, which can be proved using a theorem of Rödl~\cite{R86} (also stated as~\cref{lem:Rodl}).

\begin{restatable}{lemma}{dehfrombalancedseparators}\label{lem:deh-balanced-separators}
Let $\mathcal C$ be a strict hereditary graph class. Suppose that, for some $\rho>0$, every sufficiently large $n$-vertex graph in $\mathcal C$ with at most $\rho n^2$ edges has a balanced separator of size at most $n/6$. Then $\mathcal C$ has the DEH property.
\end{restatable}

Davies, Rzążewski, Spalding-Jamieson, and Walczak~\cite{DaviesEtAl2026Separators} proved that for every fixed graph $H$, every $m$-edge graph excluding $H$ as an induced minor has a balanced separator of size $O_H(\sqrt m)$.
For sufficiently small $\rho>0$ depending on $H$, this gives a separator of size at most $n/6$ whenever $m\le \rho n^2$.
Thus, by~\Cref{lem:deh-balanced-separators,thm:DEH-implies-aggregating}, the class of graphs excluding $H$ as an induced minor has the DEH property and is polynomially aggregating.

This applies to string graphs, which exclude the one-subdivision of $K_5$ as an induced minor.
Since co-comparability graphs are string graphs~\cite{GolumbicRotemUrrutia1983}, this also gives a second proof of~\Cref{lemma:co-comparability-has-DEH}.

\subsection{Organization of the paper}\label{intro:organization}

We begin in~\Cref{sec:basic-tools} by formalizing the tools we will need to analyze graphs of bounded VC-dimension. See in particular~\Cref{sec:discrepancy} for our tools based on discrepancy theory, and~\Cref{sec:minimax} for our use of von Neumann's Minimax Theorem. In~\Cref{sec:bicliques}, we prove that all strict hereditary classes of bipartite graphs are polynomially biclique-aggregating (\Cref{thm:strict-bipartite-classes-agg-bicliques}), formalizing the sketch given in~\Cref{intro:bicliques}. We then turn our attention back to cliques, showing in~\Cref{sec:amalgamation-implies-aggregation-in-vc-dim} that as long as VC-dimension is bounded, we can construct a strong aggregator given a snare. In~\Cref{sec:strong-aggregation-in-VC-dim}, we combine these results to prove that hereditary classes of bounded VC-dimension are polynomially aggregating (\Cref{thm:agg-in-bounded-vc-dim}).

In~\Cref{sec:c-fold-aggregation}, we warm up for our analysis of graphs with the DEH property by completing the last step of the argument sketched in~\Cref{intro:DEH-graphs}: we show that polynomial $2$-fold aggregation implies polynomial aggregation. In fact, this result holds even when~$2$ is replaced by any constant~$c$.
We then attack DEH graphs directly, showing the distinction from SEH graphs in~\Cref{sec:deh-vs-seh}, and proving that the DEH property suffices for polynomial aggregation (\Cref{thm:DEH-implies-aggregating}) in~\Cref{sec:deh-implies-aggregation}. 

Our last proof of polynomial aggregation, for comparability graphs, is given in~\Cref{sec:comparability-graphs}, while our efficient aggregation algorithm  for cographs is given in~\Cref{sec:cographs}. In~\Cref{sec:quasi-poly-all-graphs} we prove that all graphs are quasi-polynomially uniformly strongly aggregating (\Cref{thm:quasi-poly-uniformly-strong-aggregation}), as well as an analogous result for biclique aggregation. 
In~\Cref{sec:biclique-lower-bounds} we give lower bounds for biclique aggregation; the proofs are similar to~\cite{alon2025aggregating}, and proceed by analyzing random bipartite graphs. Finally, in~\Cref{sec:AI-section} we include the AI-generated improvements described in~\Cref{intro:AI}.

\section{Tools for bounded VC-dimension}\label{sec:basic-tools}

In this section, we gather some results that we will later combine to prove \cref{thm:strict-bipartite-classes-agg-bicliques,thm:agg-in-bounded-vc-dim}.
We start by recalling Hoeffding's inequality.

\begin{lemma}[\cite{H63}]\label{lem:Hoeffding}
    Let $X_1, \ldots, X_n$ be independent $0/1$ random variables and let $S_n \coloneqq \sum_{i = 1}^n X_i$. For all $t > 0$, we have \[\mathbb{P}\left[|S_n - \mathbb{E}[S_n]| \geq t\right] \leq 2\exp\left(\frac{-2t^2}{n}\right).\]
\end{lemma}

\subsection{VC-dimension and approximations}

Most of the theory surrounding VC-dimension is expressed in terms of hypergraphs (also known as set systems). A \emph{hypergraph} is a pair $H = (V, E)$ where $V$ is the set of \emph{vertices} and $E \subseteq 2^V$ is the set of \emph{hyperedges} of $H$.

Let $H = (V, E)$ be a hypergraph.
Given a set $X \subseteq V$, the set of all \emph{traces} of $H$ on $X$ is the set $\{e \cap X : e \in E\} \subseteq 2^X$.
A set $X \subseteq V$ is \emph{shattered} by $H$ if the set of all traces of $H$ on $X$ is the set $2^X$, i.e. for every $Y \subseteq X$, there exists $e \in E$ such that $e \cap X = Y$. 
The \emph{VC-dimension} of $H$ is the size of a largest set that is shattered by $H$.
The VC-dimension of a graph $G = (V, E)$ is defined as the VC-dimension of the hypergraph formed by the closed neighborhoods of vertices in $G$, i.e., the hypergraph $(V, \{N[v] : v \in V\})$.

The cornerstone of the theory of VC-dimension is the Sauer-Shelah Lemma \cite{Sauer72,Shelah72}, which states that in hypergraphs of bounded VC-dimension, the number of traces on a set is polynomial in the size of the set and not exponential.

\begin{lemma}[Sauer-Shelah Lemma]\label{lem:SauerShelah}
    Let $H = (V, E)$ be a hypergraph of VC-dimension at most $d$.
    For every $X \subseteq V$, the set $\{e \cap X : e \in E\}$ has size at most $\sum_{i = 0}^d\binom{|X|}{i} \leq \left(\frac{e|X|}{d}\right)^d$.
\end{lemma}

The property of having bounded VC-dimension is very robust: many natural ways of producing a new hypergraph from a given hypergraph preserve bounded VC-dimension.
The next lemma shows that bounded VC-dimension is preserved when edges are lifted to bounded-size multisets by a majority-type rule.

\begin{lemma}\label{lem:VCdim-threshold}
    Let $H = (V, E)$ be a hypergraph of VC-dimension at most $d \geq 1$, let $\rho \in [0, 1]$ and let $t \geq 1$.
    Consider the hypergraph $H' = (V', E')$ defined as follows: \begin{itemize}
        \item $V'$ is the set of all multisets of at most $t$ elements of $V$,
        \item For every $e \in E$, let $\phi(e) = \{X \in V' : |e \cap X| \geq \rho \cdot |X|\}$ (where the sizes are counted with multiplicity). Let $E' = \{\phi(e) : e \in E\}$.
    \end{itemize} 
    Then, $H'$ has VC-dimension at most $2d\log_2(4t)$.
\end{lemma}

\begin{proof}
    Observe that for every $k \geq 2d\log_2(4t)$, we have $2^k > \left(\frac{etk}{d}\right)^d$.

    Let $\{X_1, \ldots, X_k\} \subseteq V'$ be a shattered set in $H'$, and let $W \coloneqq X_1 \cup \ldots \cup X_k \subseteq V$.
    Note that $|W| \leq tk$.
    Let $E_{W} = \{e \cap W : e \in E\}$ be the set of traces of $H$ on $W$.
    We bound $|E_W|$ in two different ways.
    On the one hand, by \cref{lem:SauerShelah}, we have $|E_{W}| \leq \left(\frac{e|W|}{d}\right)^d \leq \left(\frac{etk}{d}\right)^d$.
    On the other hand, for every $S \subseteq [k]$, there exists $e'_S \in E'$ such that for every $i \in [k]$, we have $X_i \in e'_S$ if and only if $i \in S$.
    For each such hyperedge $e'_S \in E'$, there exists a hyperedge $e_S \in E$ such that $e'_S = \phi(e_S)$.
    For every $S \neq T \subseteq [k]$, we have $e'_S \cap \{X_1, \ldots, X_k\} \neq e'_T \cap \{X_1, \ldots, X_k\}$ so $e_S \cap W \neq e_T \cap W$.
    Thus, $|E_{W}| \geq 2^k$.
    Putting together the two bounds on $|E_W|$, we obtain $2^{k} \leq \left(\frac{etk}{d}\right)^d$ so $k \leq 2d\log_2(4t)$.
\end{proof}

Given a hypergraph $H = (V, E)$ and $\varepsilon \in [0, 1]$, an \emph{$\varepsilon$-approximation} of $H$ is a multiset $X \subseteq V$ such that for every $e \in E$, we have $\left|\frac{|e|}{|V|} - \frac{|e \cap X|}{|X|}\right| \leq \varepsilon$ (where the sizes are counted with multiplicity).
A key feature of hypergraphs of bounded VC-dimension is that they admit $\varepsilon$-approximations of \emph{constant} size, even in the weighted setting. This result follows from the seminal work of Vapnik and Chervonenkis on uniform convergence \cite{VC71}.

Given a weight function $w : V \to [0, 1]$ and a set $X \subseteq V$, we set $w(X) \coloneqq \sum_{v \in X}w(v)$.

\begin{lemma}[$\varepsilon$-approximation Theorem, \cite{VC71}]\label{lem:small-eps-approx}
    Let $\varepsilon > 0$, let $H = (V, E)$ be a hypergraph of VC-dimension at most $d \geq 1$, and let $\mu : V \to [0, 1]$ be a probability distribution on $V$.
    Then, there exists a multiset $X \subseteq V$ of size $\big\lceil\frac{32d}{\varepsilon^2} \ln\left(\frac{8}{\varepsilon}\right)\big\rceil$ such that for every $e \in E$, we have $\left|\mu(e) - \frac{|e \cap X|}{|X|}\right| \leq \varepsilon$ (where the sizes are counted with multiplicity).
\end{lemma}

\subsection{Discrepancy and approximations}\label{sec:discrepancy}

We will also need another result related to approximations for hypergraphs of bounded VC-dimension. 
Here, the goal is not to minimize the size of the approximation, but rather to find an approximation that contains a large prescribed core.

\begin{restatable}{proposition}{approxcore}\label{prop:approx-core}
    Let $\varepsilon > 0$, and let $H = (V, E)$ be a hypergraph of VC-dimension at most $d \geq 1$.
    Let $X_1, \ldots, X_k \subseteq V$ such that \begin{itemize}
        \item $|X_1 \cap \ldots \cap X_k| \geq \Big\lceil \frac{1000d}{\varepsilon^2} \ln\left(\frac{16000d}{\varepsilon^2}\right) \Big\rceil$, 
        \item for every $e \in E$, we have $|\{i \in [k] : |e \cap X_i| \geq (1-\varepsilon)|X_i|\}| \geq (1 - \varepsilon)k$.
    \end{itemize}
    Then, there exists $X \subseteq V$ such that $X_1 \cap \ldots \cap X_k \subseteq X$ and $|e \cap X| \geq (1-3\varepsilon)|X|$ for every $e \in E$.
    Moreover, such a set $X$ can be computed in polynomial time given $H$ and $X_1, \ldots, X_k$.
\end{restatable}

This result follows readily from standard tools in discrepancy theory. The algorithmic part requires some additional work, but likewise relies on standard techniques, which we now discuss.

Discrepancy theory can be interpreted as a theory of rounding. 
More precisely, combinatorial discrepancy studies how well the constant weight function $1/2$ on the vertices of a hypergraph can be approximated by a $0/1$-valued function.
Linear discrepancy studies the analogous question for arbitrary fractional weight functions.
This viewpoint suggests a connection between discrepancy and the existence of small $\varepsilon$-approximations. 
Such a connection was explored by Matou\v{s}ek, Welzl and Wernisch \cite{MWW93}, who used discrepancy-theoretic methods to obtain improved bounds on the size of $\varepsilon$-approximations for hypergraphs of bounded VC-dimension.
We refer the reader to \cite{M99,C00} for more background on discrepancy.

A random coloring, or more generally randomized rounding, shows that the (linear) discrepancy of a hypergraph with $n$ vertices and $m$ hyperedges is $O\left(\sqrt{n\log(m)}\right)$.
Since a hypergraph of VC-dimension $d$ has at most $O\left(n^d\right)$ hyperedges by the Sauer-Shelah Lemma (\cref{lem:SauerShelah}), the previous bound gives discrepancy $O\left(\sqrt{dn\log(n)}\right)$.
The following lemma can be viewed as a localized variant of this bound.

\begin{lemma}\label{lem:rounding-lemma}
    Let $H = (V, E)$ be a hypergraph of VC-dimension at most $d \geq 1$. 
    For every nonempty set $A \subseteq V$, there exists a subset $A' \subseteq A$ such that for every $e \in E$, we have \begin{equation} \label{eq:discrepancy}
        \bigl||e \cap A'| - |e \cap (A \setminus A')|\bigr| \leq 2\sqrt{d|A|\ln(3|A|)}. \tag{$\ast$}
    \end{equation}
    Moreover, such a set $A'$ can be computed in polynomial time given $H$ and $A$.
\end{lemma}

\begin{proof}
    Let $A'$ be obtained by adding every $a \in A$ independently with probability $1/2$.
    For every $e \in E$, by Hoeffding's inequality (\cref{lem:Hoeffding}), we have \begin{align*}
        \mathbb{P}\left[\bigl||e \cap A'| - |e \cap (A \setminus A')|\bigr| \geq 2\sqrt{d|A|\ln(3|A|)}\right] &= \mathbb{P}\left[\bigl||e \cap A'| - |e \cap A|/2\bigr| \geq \sqrt{d|A|\ln(3|A|)}\right]\\
        &\leq 2\exp\left(\frac{-2d|A|\ln(3|A|)}{|A|}\right) \\
        &= 2\exp\left(-2d\ln(3|A|)\right) \\
        &= \frac{2}{(3|A|)^{2d}}.
    \end{align*}

    Observe that whether an edge $e \in E$ satisfies (\ref{eq:discrepancy}) only depends on the trace $e \cap A$.
    By the Sauer-Shelah Lemma (\cref{lem:SauerShelah}), the number of such traces is at most $\left(\frac{e|A|}{d}\right)^d$.
    Thus, the expected number of traces for which this bound is violated is at most 
    \[\left(\frac{e|A|}{d}\right)^d \cdot \frac{2}{(3|A|)^{2d}} \leq \frac{2}{\left(3d|A|\right)^d} < 1.\]
    Thus, there exists a set $A' \subseteq A$ for which no trace violates this bound, in which case every hyperedge $e \in E$ satisfies (\ref{eq:discrepancy}).
    
    We can deterministically obtain such a set $A'$ by the method of conditional expectations~\cite[Section~16.1]{alon2016probabilistic}.
    At each step, we decide whether to include a vertex in $A'$ so as not to increase the conditional expected number of violating traces, which can be computed in polynomial time using binomial tails.
\end{proof}

We can now generalize \cref{lem:rounding-lemma} to the weighted setting. 
Indeed, for a set $A \subseteq V$, setting $w(v) = 1/2$ if $v \in A$ and $w(v) = 0$ otherwise, one recovers \cref{lem:rounding-lemma}, with slightly worse bounds.

\begin{lemma}\label{lem:find-X}
    Let $H = (V, E)$ be a hypergraph of VC-dimension at most $d \geq 1$.
    Let $w : V \to [0, 1]$ be a weight function, let $W \coloneqq w(V)$ and suppose that $W \geq 1$.
    Then, there exists a set $X \subseteq V$ of size at most $W$ that contains all the vertices $v \in V$ with $w(v) = 1$ and no vertex $v \in V$ with $w(v) = 0$, such that for every $e \in E$, we have \[\left||e \cap X| - w(e)\right| \leq 1 + 20\sqrt{2dW\ln(4W)}.\]
    Moreover, such a set $X$ can be computed in polynomial time given $H$ and $w$.
\end{lemma}

\begin{proof}
    For every $v \in V$, consider the binary expansion of $w(v)$, and let $w'(v)$ be obtained by truncating it to $\lceil\log|V|\rceil$ binary digits.
    Then, for every $V' \subseteq V$, we have $w(V') - 1 \leq w'(V') \leq w(V')$.
    
    We perform iterative rounding to $w'$ starting from the least significant digit.
    Suppose that we are now at scale $2^{-j}$, and let $A_j \subseteq V$ be the set of vertices whose current weight is an odd multiple of $2^{-j}$.
    If $A_j = \emptyset$ there is nothing to do, so suppose $A_j \neq \emptyset$.
    By \cref{lem:rounding-lemma}, there is a set $A'_j \subseteq A_j$ such that for every $e \in E$, we have \[\left||e \cap A_j'| - |e \cap (A_j \setminus A'_j)|\right| \leq 2\sqrt{d|A_j|\ln(3|A_j|)}.\]
    Up to exchanging $A'_j$ with $A_j \setminus A'_j$, we can assume that $|A'_j| \leq |A_j \setminus A'_j|$.
    Update the weights as follows: increase the weight of the vertices in $A'_j$ by $2^{-j}$ and decrease the weight of the vertices in $A_j \setminus A'_j$ by $2^{-j}$.
    Note that all weights remain in $[0, 1]$, that the total weight does not increase, and that the vertices with weight $0$ or $1$ keep their weight.

    After the last step, all weights are $0$ or $1$. Define $X \subseteq V$ as the set of vertices of weight $1$. By the previous observation, $X$ contains all the vertices $v \in V$ with $w(v) = 1$, no vertex $v \in V$ with $w(v) = 0$, and has size at most $W$.

    Since the total weight never exceeds $W$, for every $j$ we have $|A_j| \leq 2^jW$.
    Thus, for every edge $e \in E$, the accumulated error is at most (where the $1$ accounts for going from $w$ to $w'$) \begin{align*}
        1 + \sum_{j \geq 1}2^{-j} \cdot 2\sqrt{d2^jW\ln(3 \cdot 2^jW)} &\leq 1 + 2\sqrt{dW}\sum_{j \geq 1}2^{-j/2} \cdot \sqrt{\ln(2^{j+2}W)} \\
        &\leq 1 + 2\sqrt{dW}\sum_{j \geq 1}2^{-j/2}(j+1)\sqrt{\ln(4W)} \\
        &\leq 1 + 2\sqrt{2dW\ln(4W)}\sum_{j \geq 1}2^{-(j+1)/2}(j+1) \\
        &\leq 1 + 2\sqrt{2dW\ln(4W)}\sum_{j \geq 1}j(1/\sqrt{2})^j \\
        &\leq 1 + 2\sqrt{2dW\ln(4W)} \cdot \frac{1/\sqrt{2}}{(1-1/\sqrt{2})^2} \\
        &\leq 1 + 20\sqrt{2dW\ln(4W)}.
    \end{align*}

    By \cref{lem:rounding-lemma}, each set $A'_j$ can be computed in polynomial time, so $X$ can also be computed in polynomial time.
\end{proof}

Finally, we can derive \cref{prop:approx-core} by recasting it in the setting of \cref{lem:find-X} and ensuring that the bound given by \cref{lem:find-X} is at most $\varepsilon W$. We restate \cref{prop:approx-core} for convenience.

\approxcore*

\begin{proof}
    Observe that for every $s \geq \Big\lceil \frac{1000d}{\varepsilon^2} \ln\left(\frac{16000d}{\varepsilon^2}\right) \Big\rceil$, we have $1 + 20\sqrt{2ds\ln(4s)} \leq \varepsilon s$.

    Consider the probability distribution $\mu : V \to [0, 1]$ defined for every $v \in V$ by $\mu(v) \coloneqq \frac{1}{k}\sum_{i \in [k] : v \in X_i}\frac{1}{|X_i|}$.
    This distribution is the distribution on $V$ arising from the following experiment: pick a set $X_i$ uniformly at random and then pick an element of $X_i$ uniformly at random.
    It follows immediately from our assumptions that every $e \in E$ satisfies $\mu(e) \geq 1-2\varepsilon$.
    Let $I \coloneqq X_1 \cap \ldots \cap X_k$ be the intersection of all sets $X_i$.
    Note that the elements with maximum probability for $\mu$ are the elements of $I$.
    Let $W > 0$ such that each $v \in I$ satisfies $\mu(v) = 1/W$.
    Note that $W \geq |I| \geq \Big\lceil \frac{1000d}{\varepsilon^2} \ln\left(\frac{16000d}{\varepsilon^2}\right) \Big\rceil$ by assumption.
    Consider the function $w : V \to [0, 1]$ defined for every $v \in V$ by $w(v) \coloneqq W \cdot \mu(v)$.
    Then, $W = w(V)$ and every $e \in E$ satisfies $w(e) \geq (1-2\varepsilon) \cdot W$.

    By \cref{lem:find-X}, there exists a set $X \subseteq V$ of size at most $W$ that contains all the vertices $v \in V$ with $w(v) = 1$, such that for every $e \in E$, we have \[\left||e \cap X| - w(e)\right| \leq 1 + 20\sqrt{2dW\ln(4W)} \leq \varepsilon W.\]
    Thus, we have $I \subseteq X$, and for every $e \in E$, we have \begin{align*}
        \frac{|e \cap X|}{|X|} &\geq \frac{w(e) - \varepsilon W}{W} \\
            &\geq \frac{(1-2\varepsilon)W - \varepsilon W}{W} \\
            &= 1-3\varepsilon. 
    \end{align*}
    Observe that $w$ can be computed in polynomial time, so $X$ can be computed in polynomial time by \cref{lem:find-X}.
\end{proof}

We note that \cref{prop:approx-core} no longer holds without the assumption of bounded VC-dimension.
This can be witnessed by a slight modification of a standard example showing that arbitrary hypergraphs need not admit small $\varepsilon$-approximations.

\begin{lemma}\label{lemma:large-core-VC-necessary}
    For all $\varepsilon \in (0, 1)$, $s \in \mathbb{N}$, there exists a hypergraph $H = (V, E)$ and sets $X_1, \ldots, X_k \subseteq V$ with the following properties: \begin{itemize}
        \item $|X_1 \cap \ldots \cap X_k| \geq s$, 
        \item for every $e \in E$, we have $|\{i \in [k] : |e \cap X_i| \geq (1-\varepsilon)|X_i|\}| \geq (1 - \varepsilon)k$, 
        \item there is no nonempty set $V' \subseteq V$ such that $|e \cap V'| \geq \varepsilon|V'|$ for every $e \in E$.
    \end{itemize}
\end{lemma}

\begin{proof}
    Let $Z$ be a set of size $s$ and let $k \geq 1/\varepsilon$.
    Let $Y_1, \ldots, Y_k$ be pairwise disjoint sets that are also disjoint from $Z$, such that $|Z \cup Y_1 \cup \ldots \cup Y_{i-1}| \leq \varepsilon^2/2 \cdot |Y_{i}|$ for every $i \in [k]$, and $|Z| \leq \varepsilon/2 \cdot (|Z| + |Y_1|)$.
    For every $i \in [k]$, let $X_i \coloneqq Z \cup Y_i$, so $|X_1 \cap \ldots \cap X_k| = |Z| = s$.
    
    Let $V \coloneqq Z \cup Y_1 \cup \ldots \cup Y_k$ and let $H$ be the hypergraph on ground set $V$ such that for every $i \in [k]$ and every family $(Y'_1, \ldots, Y'_{i-1}, Y'_{i+1}, \ldots, Y'_k)$ where $Y'_j \subseteq Y_j$ has size $(1-\varepsilon)|X_j|$ for each $j \neq i$, there is a hyperedge $\bigcup_{j \neq i}Y'_j$ in $H$.

    Then, every $e \in E(H)$ satisfies $|\{i \in [k] : |e \cap X_i| \geq (1-\varepsilon)|X_i|\}| = k-1 \geq (1-\varepsilon)k$ since $k \geq 1/\varepsilon$.
    Note that by construction we have $|Z| \leq \varepsilon/2 \cdot |X_1| \leq \varepsilon/2 \cdot |X_j|$ for every $j \in [k]$.
    
    Now, consider any nonempty set $V' \subseteq V$.
    Suppose first that $|V' \cap X_j| \leq \varepsilon/2 \cdot |X_j|$ for every $j \in [k]$. 
    Then, by construction of $H$, there exists $e \in E(H)$ such that $e \cap V' = \emptyset$ so $|e \cap V'| < \varepsilon|V'|$.
    Otherwise, let $i \in [k]$ be maximal such that $|V' \cap X_i| \geq \varepsilon/2 \cdot |X_i|$.
    By construction, there exists $e \in E(H)$ such that $e \cap X_j \cap V' = \emptyset$ for every $j \geq i$.
    However, $|Z \cup Y_1 \cup \ldots \cup Y_{i-1}| \leq \varepsilon^2/2 \cdot |Y_i| < \varepsilon^2/2 \cdot |X_i| \leq \varepsilon|V'|$ so $|e \cap V'| < \varepsilon|V'|$.
\end{proof}

We will also need a variant of \cref{lem:small-eps-approx} in which the $\varepsilon$-approximation is a \emph{set} rather than a multiset and has a prescribed size, which need not be small.

\begin{lemma}\label{lem:large-eps-approx}
    Let $\varepsilon > 0$, and let $H = (V, E)$ be a hypergraph of VC-dimension at most $d \geq 1$ with $|V| \geq \Big\lceil \frac{4000(d+1)}{\varepsilon^2} \ln\left(\frac{64000(d+1)}{\varepsilon^2}\right) \Big\rceil$.
    For every $\Big\lceil \frac{4000(d+1)}{\varepsilon^2} \ln\left(\frac{64000(d+1)}{\varepsilon^2}\right) \Big\rceil \leq s \leq |V|$, there exists a set $X \subseteq V$ of size $s$ such that for every $e \in E$, we have \[\left|\frac{|e|}{|V|} - \frac{|e \cap X|}{|X|}\right| \leq \varepsilon.\]
    Moreover, such a set $X$ can be computed in polynomial time.
\end{lemma}

\begin{proof}
    Observe that for every $s \geq \Big\lceil \frac{4000(d+1)}{\varepsilon^2} \ln\left(\frac{64000(d+1)}{\varepsilon^2}\right) \Big\rceil$, we have $2 + 40\sqrt{2(d+1)s\ln(4s)} \leq \varepsilon s$.

    Consider the hypergraph $H^+ \coloneqq (V, E \cup \{V\})$.
    Observe that $H^+$ has VC-dimension at most $d+1$.
    Let $w : V \to [0, 1]$ be defined for every $v \in V$ by $w(v) \coloneqq s/|V|$.
    Then, $W \coloneqq w(V) = s$.
    By \cref{lem:find-X}, there exists a set $X^+ \subseteq V$ of size at most $s$, such that for every $e \in E \cup \{V\}$, we have
    \begin{equation} \label{eq:large-eps-apx}
        \left||e \cap X^+| - w(e)\right| \leq 1 + 20\sqrt{2(d+1)s\ln(4s)}.
        \tag{$\ast\ast$}
    \end{equation}
    
    Let $X \subseteq V$ be an arbitrary set of size $s$ that contains $X^+$.
    By (\ref{eq:large-eps-apx}) for $e = V$, we have $|X^+| \geq s - 1 - 20\sqrt{2(d+1)s\ln(4s)}$, so $|X \setminus X^+| \leq 1 + 20\sqrt{2(d+1)s\ln(4s)}$.
    Thus, $X \subseteq V$ has size $s$, and for every $e \in E$, we have $\left||e \cap X| - w(e)\right| \leq 2 + 40\sqrt{2(d+1)s\ln(4s)} \leq \varepsilon s$, so \[\left|\frac{|e|}{|V|} - \frac{|e \cap X|}{|X|}\right| \leq \varepsilon.\]
    
    Since we can compute $X^+$ in polynomial time by \cref{lem:find-X}, we can also compute $X$ in polynomial time.
\end{proof}

\subsection{Minimax Theorem}\label{sec:minimax}

The Minimax Theorem of von Neumann \cite{vN28} is often referred to as the starting point of game theory. 
In recent years, there have also been several applications of this theorem in the context of VC-dimension theory, see for instance \cite{MY16,HLM21,QuadraticSCS}.

For every $m > 0$, let $\Delta_m$ be the set of vectors in $\mathbb{R}^m$ with nonnegative coordinates that sum to~$1$.

\begin{lemma}[von Neumann's Minimax Theorem, \cite{vN28}]\label{lem:minimax}
    Let $M \in \mathbb{R}^{m \times n}$. Then, \[\max_{X \in \Delta_m}\min_{Y \in \Delta_n} X^TMY = \min_{Y \in \Delta_n}\max_{X \in \Delta_m} X^TMY.\]
\end{lemma}

We will need the following standard consequence of the Minimax Theorem.

\begin{lemma}\label{lem:bip-dom-or-antidom}
    Let $G$ be a bipartite graph with parts $A, B$, and let $\rho \in [0, 1]$.
    Then, one of the following holds: \begin{itemize}
        \item There exists a probability distribution $\mu_{A}$ on $A$ such that $\mu_{A}(N(b)) < \rho$ for every $b \in B$.
        \item There exists a probability distribution $\mu_B$ on $B$ such that $\mu_{B}(N(a)) \geq \rho$ for every $a \in A$.
    \end{itemize}
\end{lemma}

\begin{proof}
    Write $A \eqqcolon \{a_1, \ldots, a_n\}$ and $B \eqqcolon \{b_1, \ldots, b_m\}$.
    Let $M$ be the $m \times n$ adjacency matrix between $B$ and $A$, so that $M[i, j] = 1$ if $b_ia_j \in E(G)$ and $M[i, j] = 0$ otherwise.
    By \cref{lem:minimax}, we have $\max_{X \in \Delta_{m}}\min_{Y \in \Delta_{n}} X^TMY = \min_{Y \in \Delta_n}\max_{X \in \Delta_m} X^TMY$.
    Let $\alpha$ denote this value.

    Suppose first that $\alpha < \rho$.
    Let $Y \in \Delta_{n}$ such that $X^TMY \leq \alpha$ for every $X \in \Delta_{m}$.
    Let $\mu_{A}$ be the distribution on $A$ obtained by setting $\mu_{A}(a_j) \coloneqq Y[j]$ for every $j \in [n]$.
    Now, let $b_i \in B$. Let $X \in \Delta_{m}$ be the vector whose coordinates are all $0$, except the $i$-th coordinate which is $1$.
    Then, $\mu_{A}(N(b_i)) = X^TMY \leq \alpha < \rho$.

    Suppose now that $\alpha \geq \rho$.
    Let $X \in \Delta_{m}$ such that $X^TMY \geq \alpha$ for every $Y \in \Delta_{n}$.
    Let $\mu_{B}$ be the distribution on $B$ obtained by setting $\mu_{B}(b_i) \coloneqq X[i]$ for every $i \in [m]$.
    Now, let $a_j \in A$. Let $Y \in \Delta_{n}$ be the vector whose coordinates are all $0$, except the $j$-th coordinate which is $1$.
    Then, $\mu_{B}(N(a_j)) = X^TMY \geq \alpha \geq \rho$.
\end{proof}

\section{Strong aggregation in bounded VC-dimension}\label{sec:VC-dimension}

This section will be devoted to studying aggregation in classes of bounded VC-dimension, culminating in a significant step toward \cref{conj:strict-classes-are-aggregating}. In particular, we resolve the bipartite analogue of~\Cref{conj:strict-classes-are-aggregating} fully in \Cref{sec:bicliques}. We then show in \Cref{sec:amalgamation-implies-aggregation-in-vc-dim} that in hereditary classes of bounded VC-dimension, polynomial snaring implies polynomial strong aggregation. Using these tools together, we can prove the following strengthening of \cref{thm:agg-in-bounded-vc-dim}:

\begin{restatable}{theorem}{strongaggVC}\label{thm:strong-agg-in-bounded-vc-dim}
Every hereditary graph class with bounded VC-dimension is strongly polynomially aggregating. 
\end{restatable}

\subsection{Strict classes of bipartite graphs aggregate bicliques}\label{sec:bicliques}

In this section, we prove the bipartite analogue of~\Cref{conj:strict-classes-are-aggregating}: every strict hereditary class of bipartite graphs is polynomially biclique-aggregating.
In fact, we obtain one-sided uniformly strong aggregators, strengthening~\cref{thm:strict-bipartite-classes-agg-bicliques}.
Furthermore, our proof yields a polynomial-time construction.

\begin{theorem}\label{thm:strict-bipartite-classes-uniformly-strong}
Every strict hereditary class of bipartite graphs is polynomially one-sided uniformly strongly biclique-aggregating.
\end{theorem}

Since strict hereditary classes of bipartite graphs have bounded VC-dimension, it suffices to prove this result for bipartite graphs of bounded VC-dimension.

\begin{proof}[Proof of~\Cref{thm:strict-bipartite-classes-uniformly-strong}]
        Let $d \geq 1$, let $G \coloneqq (L \uplus R, E)$ be a bipartite graph with VC-dimension at most $d$, and let $\varepsilon > 0$. 
        Before describing the construction, we need to define some constants. 
        Let $\eta \coloneqq \varepsilon/3$, and let $s \coloneqq \Big\lceil \frac{1000d}{\eta^2} \ln\left(\frac{16000d}{\eta^2}\right) \Big\rceil$ be the size required by~\Cref{prop:approx-core} for $\eta$ and $d$.
        Let $t \coloneqq \big\lceil\frac{512d}{\eta^2} \ln\left(\frac{32}{\eta}\right)\big\rceil$ be the guaranteed size of an $(\eta/4)$-approximation in VC-dimension $d$.
        Let $d' \coloneqq 2d\log_2(4t)$ be the bound on the VC-dimension given by~\Cref{lem:VCdim-threshold} for $d$ and $t$.
        Let $k \coloneqq \big\lceil\frac{128d'}{\eta^2} \ln\left(\frac{16}{\eta}\right)\big\rceil$ be the guaranteed size of an $(\eta/2)$-approximation in VC-dimension $d'$.
        Let $\zeta \coloneqq \eta^2/4$, and let $c \coloneqq \big\lceil\frac{32d}{\zeta^2} \ln\left(\frac{8}{\zeta}\right)\big\rceil$ be the guaranteed size of a $\zeta$-approximation in VC-dimension $d$.

        We now describe the construction of a strong one-sided $\varepsilon$-biclique-aggregator $\mathcal A$ for $G$. 
        Interpreted as a snare, $\mathcal A$ will be right-sided. 
        First, by exhaustive search, we add to $\mathcal A$ every maximal biclique $(K_L, K_R)$ with either side smaller than $s$. 
        Note that this procedure adds $O(n^s)$ elements to $\mathcal A$. 
        
        It remains only to handle large bicliques.
        We say that a set $S \subseteq L$ is \emph{definable} if there exists a subset $C \subseteq R$ of size at most $c$ such that $S = \{ v \in L \colon C \subseteq N_G(v)\}$. 
        Let $\mathcal D$ be the set of all definable sets. Note that $\mathcal D$ has size $O(n^c)$, and is computable in polynomial-time by brute force enumeration of the subsets $C \subseteq R$ of size at most $c$.
        Consider all $O(n^{ck})$ multisets $\mathcal X \subseteq \mathcal D$ of size $k$, writing $X_1, \ldots X_k$ for the elements of $\mathcal X$. 
        We say that $\mathcal X$ is \emph{good} if $|X_1 \cap \ldots \cap X_k| \geq s$, and \emph{bad} otherwise. 
        For each bad $\mathcal X$, we do nothing.
        For each good $\mathcal X$, we compute the subset of $R$ consisting of the vertices which are sufficiently densely connected to a very large fraction of the elements of $\mathcal X$:
        
        \[R_{\mathcal X} \vcentcolon = \{ r \in R \colon \big|\{i \in [k] \colon |X_i \cap N_G(r)| \geq (1 - \eta)\cdot|X_i|\}\big| \geq (1 - \eta)\cdot k \}.\]

        Using the hypergraph $H \coloneqq (L, \{N_G(r) \colon r \in R_{\mathcal X}\})$, which has VC-dimension at most $d$ because $G$ does, we apply~\Cref{prop:approx-core} to construct a set $L_{\mathcal X} \subseteq L$ such that $X_1 \cap \ldots \cap X_k \subseteq L_{\mathcal X}$ and $|N_G(r) \cap L_{\mathcal X}| \geq (1 - \varepsilon)\cdot|L_{\mathcal X}|$ for every $r \in R_{\mathcal X}$. For each good $\mathcal X$, we add the induced subgraph $G[L_{\mathcal X} \uplus R_{\mathcal X}]$ to $\mathcal A$. This completes the construction of~$\mathcal A$.

        Now we argue that every maximal biclique with parts $K_L \subseteq L, K_R \subseteq R$ is contained in some element of $\mathcal A$.
        We may assume that both $K_L$ and $K_R$ have size at least $s$, as otherwise $G[K_L\uplus~K_R]~\in~\mathcal A$ by construction. 
        We now show that there exists a good $\mathcal X \subseteq \mathcal{D}$ such that $K_L \subseteq X_1 \cap \ldots \cap X_k$ and $K_R \subseteq R_{\mathcal X}$. 
        
Consider a biclique $(K_L,K_R)$, and say that $S \in \mathcal D$ is \emph{relevant} if $S = \{v \in L : C \subseteq N_G(v)\}$ for some $C \subseteq K_R$ of size at most $c$. Let $\hat{\mathcal D} \subseteq \mathcal D$ denote the set of relevant definable sets; note that $K_L \subseteq S$ for every $S \in \hat{\mathcal D}$.

Define the bipartite graph $\Gamma$ on $\hat{\mathcal D}$ and $K_R$ by
\[ N_\Gamma(r) \coloneqq \{ S \in \hat{\mathcal D} : |N_G(r) \cap S| \ge (1-\eta/2)\cdot |S| \} \quad \text{for } r \in K_R, \]

Next, we would like a probability distribution on $\mathcal{\hat{D}}$ that every $r \in K_R$ is dense to.

\begin{claim}\label{claim:primitive-dist}
There exists a probability distribution $p$ on $\hat{\mathcal D}$ such that $p(N_\Gamma(r)) \ge 1 - \eta/2$ for every $r \in K_R$.
\end{claim}

\begin{proof}
Apply \Cref{lem:bip-dom-or-antidom} to $\Gamma$ with $A = K_R$ and $B = \hat{\mathcal D}$. Either the desired distribution $p$ exists, or there is a probability distribution $p_R$ on $K_R$ such that $p_R(N_\Gamma(S)) < 1 - \eta/2$ for every $S \in \hat{\mathcal D}$. In the first case we are done, so assume  the latter holds.

Consider the hypergraph $H \coloneqq (K_R, \{N_G(v) \cap K_R : v \in L\})$. Since $G$ has VC-dimension at most $d$, so does $H$. Recall that $\zeta = \eta^2/4$ and that $c$ is the guaranteed size of a $\zeta$-approximation in VC-dimension $d$. 
Applying \Cref{lem:small-eps-approx} to $H$ with the distribution $p_R$, there is a multiset $Y \subseteq K_R$ of size $c$ such that for every $v \in L$,
\[ \left| \frac{|N_G(v) \cap Y|}{|Y|} - p_R(N_G(v)) \right| \le \zeta. \]
In particular, if $Y \subseteq N_G(v)$ then $p_R(N_G(v)) \ge 1 - \zeta$.

Let $S \coloneqq \{v \in L : Y \subseteq N_G(v)\}$. Since $|Y| \le c$, we have $S \in \hat{\mathcal D}$, and $S$ is nonempty because every set in $\hat{\mathcal D}$ contains $K_L$. We show $p_R(N_\Gamma(S)) \ge 1 - \eta/2$, contradicting the choice of $p_R$.

Since every $s \in S$ satisfies $Y \subseteq N_G(s)$, we have $p_R(N_G(s)) \geq 1-\zeta$, so averaging over $s \in S$ yields \[\zeta \geq \mathbb{P}_{\begin{smallmatrix}
r & \sim & p_R\\
s & \sim & \mathcal{U}(S)
\end{smallmatrix}}[sr \notin E(G)] = \mathbb E_{r\sim p_R}\!\left[
\frac{|S\setminus N_G(r)|}{|S|}\right].\]
By the definition of $\Gamma$ and Markov's inequality, we get
\[ 1 - p_R(N_\Gamma(S)) = \mathbb{P}_{r\sim p_R} \left[\frac{|S \setminus N_G(r)|}{|S|} > \frac{\eta}{2}\right] \leq \frac{2\zeta}{\eta}, \]
so $p_R(N_\Gamma(S)) \geq 1 - 2\zeta/ \eta \geq 1 - \eta/2$, which is a contradiction.
\end{proof}

To complete the proof we want to invoke \cref{lem:small-eps-approx} on the neighborhood hypergraph of $\Gamma$ with the distribution in \cref{claim:primitive-dist}, however $\Gamma$ may not have bounded VC-dimension, so we approximate $\Gamma$ with a bounded VC-dimension graph $\Gamma'$.

Recall $t$ is the guaranteed size of an $(\eta/4)$-approximation in VC-dimension $d$. 
For every $S \in \hat{\mathcal D}$, apply \Cref{lem:small-eps-approx} to the hypergraph $(S, \{N_G(r) \cap S : r \in K_R\})$ (of VC-dimension at most $d$) with the uniform distribution on $S$, to fix a multiset $\phi(S) \subseteq S$ of size $t$ such that for every $r \in K_R$,
\[ \left| \frac{|N_G(r) \cap \phi(S)|}{|\phi(S)|} - \frac{|N_G(r) \cap S|}{|S|} \right| \le \eta/4. \]

Let $\Gamma'$ be the bipartite graph on $\hat{\mathcal{D}}$ and $K_R$ with 
\[ N_{\Gamma'}(r) \coloneqq \{ S \in \hat{\mathcal D} : |N_G(r) \cap \phi(S)| \ge (1-3\eta/4)\cdot|\phi(S)| \}. \]
By the approximation guarantee above, $S \in N_\Gamma(r) $ implies $S \in N_{\Gamma'}(r)$, since if $|N_G(r)\cap S|/|S| \ge 1-\eta/2$ then $|N_G(r)\cap\phi(S)|/|\phi(S)| \ge 1-\eta/2-\eta/4 = 1-3\eta/4$.
Therefore, for every $r \in K_R$, we have \[p(N_{\Gamma'}(r)) \geq p(N_{\Gamma}(r)) \geq 1 - \eta/2.\]

Let $H \coloneqq (L, \{N_G(r) : r \in K_R\})$, which has VC-dimension at most $d$ because $G$ does, and let
\[ H' \coloneqq (\hat{\mathcal D}, \{N_{\Gamma'}(r) : r \in K_R\}). \]
Applying \Cref{lem:VCdim-threshold} to $H$ with $\rho=1-3\eta/4$ and the multisets $\phi(S)$ shows that $H'$ has VC-dimension at most $d'$.

Now we complete the proof.
Recall that $k$ is the guaranteed size of an $(\eta/2)$-approximation in VC-dimension $d'$.
Applying \Cref{lem:small-eps-approx} to $H'$ with the distribution $p$, there is a multiset $\mathcal X = \{X_1, \ldots, X_k\} \subseteq \hat{\mathcal D}$ of size $k$ such that for every $r \in K_R$,
\[ \left| \frac{|N_{\Gamma'}(r) \cap \mathcal X|}{k} - p(N_{\Gamma'}(r)) \right| \le \eta/2 \implies |N_{\Gamma'}(r) \cap \mathcal X| \ge (1-\eta)\cdot k.\]

Because $K_L \subseteq S$ for every $S \in \hat{\mathcal D}$, we have $K_L \subseteq X_1 \cap \ldots \cap X_k$, and $\mathcal X$ is good because $|K_L| \ge s$. It follows that $K_L \subseteq L_{\mathcal X}$.

Finally, for every $r \in K_R$,
\begin{align*}
(1-\eta) \cdot k &\le |N_{\Gamma'}(r) \cap \mathcal X| \\
&= \big| \{i \in [k] : X_i \in N_{\Gamma'}(r)\} \big| \\
&= \big| \{i \in [k] : |N_G(r) \cap \phi(X_i)| \ge (1-3\eta/4)\cdot|\phi(X_i)|\} \big| \\
&\le \big| \{i \in [k] : |N_G(r) \cap X_i| \ge (1-\eta)\cdot|X_i|\} \big|.
\end{align*}
This shows $r \in R_{\mathcal X}$, so $K_R \subseteq R_{\mathcal X}$.

We conclude that $(K_L, K_R) \subseteq (L_{\mathcal X} \uplus R_{\mathcal X})$, and $G[L_{\mathcal X} \uplus R_{\mathcal X}] \in \mathcal A$, completing the proof.
    \end{proof}

\subsection{From snaring to strong aggregation}\label{sec:amalgamation-implies-aggregation-in-vc-dim}

In this section, we prove \cref{thm:amalgamation-implies-agg-in-VC-dim}, which states that polynomially snaring implies polynomially strongly aggregating for classes of bounded VC-dimension. The ideas in our proof can be extended to remove the assumption of bounded VC-dimension; see~\cref{lem:poly-snaring-iff-uspa}.

The following lemma will be our main engine in the proof of \cref{thm:amalgamation-implies-agg-in-VC-dim}.

\begin{lemma}\label{lem:extraction-step}
    For every $\varepsilon \in (0, 1)$, there exists $\eta \in (0, 1)$ such that the following holds for every $n$. 
    Let $G$ be an $n$-vertex graph that is not $\varepsilon$-dense, let $Y_1 \coloneqq \{v \in V(G) : |N[v]| \geq (1-\eta) \cdot n\}$ and $Y_2 \coloneqq V(G) \sm Y_1$. Then, we have: \begin{itemize}
        \item $|Y_2| \geq \varepsilon/2 \cdot n$, and
        \item every $y \in Y_1$ satisfies $|N(y) \cap Y_2| \geq (1-\varepsilon/4) \cdot |Y_2|$.
    \end{itemize}
\end{lemma}

\begin{proof}
    Given $\varepsilon \in (0, 1)$, let $\eta \coloneqq \frac{\varepsilon^2}{8} \leq \frac{\varepsilon}{4}$, let $G$ be an $n$-vertex graph that is not $\varepsilon$-dense and let $Y_1, Y_2$ be defined as above.
    If $n\le 3$, every vertex of $Y_1$ is universal, since $\eta n<1$.
    Moreover, $G$ is not complete, so $|Y_2|\ge 2\ge \varepsilon n/2$.
    Thus, both conclusions hold.
    Henceforth, assume $n\ge 4$.

    We first prove the lower bound on the size of $Y_2$.
    Since $G$ is not $\varepsilon$-dense, we have $e(G) \leq (1-\varepsilon)\binom{n}{2}$, so $\sum_{v \in V(G)}|N[v]| = 2e(G) + n \leq (1-\varepsilon) \cdot n(n-1) + n \leq (1-3\varepsilon/4) \cdot n^2$.
    However, we have \[\sum_{v \in V(G)}|N[v]| \geq \sum_{v \in Y_1}|N[v]| \geq |Y_1| \cdot (1-\eta) \cdot n.\]
    Thus, $|Y_1| \cdot (1-\eta) \cdot n \leq (1-3\varepsilon/4) \cdot n^2$ so $|Y_1| \leq \frac{1-3\varepsilon/4}{1-\eta} \cdot n$ so \[|Y_2| = n-|Y_1| \geq \frac{3\varepsilon/4 - \eta}{1-\eta} \cdot n \geq (3\varepsilon/4 - \eta) \cdot n \geq \varepsilon/2 \cdot n.\]

    Finally, if $y \in Y_1$ then $y$ has at most $\eta \cdot n = \frac{\varepsilon^2}{8} \cdot n$ non-neighbors in $G$, so at most $\frac{\varepsilon}{4} \cdot \frac{\varepsilon}{2} \cdot n \leq \frac{\varepsilon}{4} \cdot |Y_2|$ non-neighbors in $Y_2$.
\end{proof}

\begin{theorem}\label{thm:amalgamation-implies-agg-in-VC-dim}
    Let $\mathcal{C}$ be a hereditary class of graphs of bounded VC-dimension.
    If $\mathcal{C}$ is polynomially snaring then $\mathcal{C}$ is polynomially strongly aggregating.
\end{theorem}

The proof formalizes the argument outlined in~\Cref{intro:VC-dim-cliques}.

\begin{proof}[Proof of~\Cref{thm:amalgamation-implies-agg-in-VC-dim}]
    Suppose that $\mathcal{C}$ is polynomially snaring, and let $f : [0, 1] \to \mathbb{R}^+$ be the corresponding function, meaning that for every $n$-vertex graph $G \in \mathcal{C}$ and every $\varepsilon > 0$, $G$ admits an $\varepsilon$-snare of size at most $n^{f(\varepsilon)}$. 
    Fix $d$ such that every graph in $\mathcal{C}$ has VC-dimension at most $d$.
    Let $\varepsilon > 0$ and let $G \in \mathcal{C}$ be an $n$-vertex graph.

    Before describing the construction, we need to define some constants.
    Let $\ell_1 \coloneqq \lfloor 2/\varepsilon\rfloor$ and $\ell_2 \in \mathbb{N}$ be large enough so that $(1-\varepsilon/2)^{\ell_2+1} \cdot \frac{2}{\varepsilon} < 1$.
    Let $\eta \in (0, 1)$ be given by \cref{lem:extraction-step} for $\varepsilon$.
    Let $s \coloneqq \Big\lceil \frac{64000(d+1)}{\varepsilon^2} \ln\left(\frac{1024000(d+1)}{\varepsilon^2}\right) \Big\rceil$ be the size required by \cref{lem:large-eps-approx} for $\varepsilon/4$ and $d$.

    We now describe the construction of a strong $\varepsilon$-aggregator $\mathcal{A}$ for $G$. 
    First, by exhaustive search, we add to $\mathcal{A}$ every maximal clique of size less than $s$.
    Note that this procedure adds at most $n^{s-1}$ elements to $\mathcal{A}$. 

    We then build a sequence $\mathcal{S}_0, \ldots, \mathcal{S}_{\ell_1 + \ell_2}$ of collections of induced subgraphs of $G$.
    We hope to find an $\varepsilon$-dense subgraph in $\ell_1$ steps, but if we do not, we continue shrinking subgraphs in our collection for $\ell_2$ additional steps until we can extend them with samples from the first $\ell_1$ steps to form an $\varepsilon$-dense subgraph.
    
    Each element of some $\mathcal{S}_i$ will have a type, either $0$ or $1$. 
    We will ensure during the construction that all type-$1$ elements are $\varepsilon$-dense.
    The construction is the following.
    Let $\mathcal{S}_0$ be the collection of subgraphs of $G$ given to us by the snaring property for $\eta$, and we declare that they all have type $0$. 
    For each $i \in [\ell_1+\ell_2]$, we construct $\mathcal{S}_i$ from $\mathcal{S}_{i-1}$ as follows.
    Let $H_{i-1} \in \mathcal{S}_{i-1}$ be arbitrary.
    Since $\mathcal{C}$ is hereditary, we have $H_{i-1} \in \mathcal{C}$.
    If $H_{i-1}$ has type $1$, we add $H_{i-1}$ to $\mathcal{S}_i$ as a type-$1$ element.
    Otherwise, let $\mathcal{S}_{H_{i-1}}$ be the collection of subgraphs of $H_{i-1}$ given to us by the snaring property for $\eta$.
    Let $H'_{i-1} \in \mathcal{S}_{H_{i-1}}$ be arbitrary.
    If $H'_{i-1}$ is $\varepsilon$-dense, we add it to $\mathcal{S}_{i}$ as a type-$1$ element.
    Otherwise, we set $Y_1 \coloneqq \{v \in V(H'_{i-1}) : |N_{H'_{i-1}}[v]| \geq (1 - \eta) \cdot |V(H'_{i-1})|\}$ and add $H'_{i-1}[Y_1] = G[Y_1]$ to $\mathcal{S}_i$ as a type-$0$ element.
    Since $|\mathcal{S}_0| \leq n^{f(\eta)}$ and $|\mathcal{S}_i| \leq |\mathcal{S}_{i-1}|n^{f(\eta)}$, we have $|\mathcal{S}_i| \leq n^{(i+1)f(\eta)}$ for every $i \in \{0, \ldots, \ell_1+\ell_2\}$.
    
    Let $H \in \mathcal{S}_{\ell_1 + \ell_2}$ such that $|V(H)| \eqqcolon s' \geq s$.
    If $H$ is type $1$, we add $H$ to $\mathcal{A}$.
    Note that in that case, $H$ is $\varepsilon$-dense by construction.
    Otherwise, $H$ was obtained by successive extractions from $H_0 \in \mathcal{S}_0, H'_0 \in \mathcal{S}_{H_0}, H_1 \in \mathcal{S}_1, \ldots, H'_{\ell_1+\ell_2-1} \in \mathcal{S}_{H_{\ell_1+\ell_2-1}}$. 
    If there exists $i \in [\ell_1]$ such that $|V(H'_{i-1}) \sm V(H_{i})| < s'$, we do nothing.
    Otherwise, for every $i \in [\ell_1]$, by \cref{lem:large-eps-approx} applied to the hypergraph with vertex set $W_{H_i} \coloneqq V(H'_{i-1}) \sm V(H_i)$ and edge set $\{N_G[v] \cap W_{H_i} : v \in V(G)\}$, which has VC-dimension at most $d$ since $G$ does, there exists a set $X_{i-1} \subseteq W_{H_i}$ of size $s'$ such that for every $v \in V(G)$, we have $\left|\frac{|N[v] \cap W_{H_i}|}{|W_{H_i}|} - \frac{|N[v] \cap X_{i-1}|}{|X_{i-1}|}\right| \leq \varepsilon/4$.
    If the graph $G[X_0 \cup \ldots \cup X_{\ell_1-1} \cup V(H)]$ is $\varepsilon$-dense, we add it to $\mathcal{A}$, otherwise we do nothing.

    Thus, $\mathcal{A}$ is a collection of at most $n^{(\ell_1+\ell_2+1)f(\eta) + s-1}$ induced subgraphs of $G$, each of which is $\varepsilon$-dense.
    We now argue that for every maximal clique $K \subseteq G$, there exists $A \in \mathcal{A}$ such that $K \subseteq A$ and every $v \in V(K)$ satisfies $|N[v] \cap V(A)| \geq (1-\varepsilon) \cdot |V(A)|$.
    We may assume that $K$ has size at least $s$, otherwise $K \in \mathcal{A}$ and we are done.

    \begin{claim}\label{cl:exists-Hi}
        For every $i \in \{0, \ldots, \ell_1+\ell_2\}$, there exists $H_i \in \mathcal{S}_i$ which satisfies the following: \begin{itemize}
            \item $K \subseteq H_i$, and
            \item if $H_i$ has type $1$ then every $v \in V(K)$ satisfies $|N_{H_i}[v]| \geq (1 - \eta) \cdot |V(H_i)|$.
        \end{itemize}
    \end{claim}

    \begin{proof}[Proof of \cref{cl:exists-Hi}.]
        We prove it by induction on $i$.
        Since $\mathcal{S}_0$ is an $\eta$-snare for $G$, there exists $H_0 \in \mathcal{S}_0$ such that $K \subseteq H_0$. Note that all elements of $\mathcal{S}_0$ have type $0$ so there is nothing more to prove.

        Let $i \in [\ell_1+\ell_2]$ and suppose that the property holds for $i-1$ with some graph $H_{i-1} \in \mathcal{S}_{i-1}$.
        If $H_{i-1}$ has type $1$ then $H_{i-1} \in \mathcal{S}_i$ and we are done by the induction hypothesis.
        Suppose now that $H_{i-1}$ has type $0$ and let $\mathcal{S}_{H_{i-1}}$ be the collection of subgraphs of $H_{i-1}$ given to us by the snaring property for $\eta$.
        By definition, there exists $H'_{i-1} \in \mathcal{S}_{H_{i-1}}$ such that $K \subseteq H'_{i-1}$ and every $v \in V(K)$ satisfies $|N[v] \cap V(H'_{i-1})| \geq (1-\eta) \cdot |V(H'_{i-1})|$.
        If $H'_{i-1}$ is $\varepsilon$-dense then $H'_{i-1}$ was added to $\mathcal{S}_i$ as a type-$1$ element and we are done.
        Otherwise, we set $Y_1 \coloneqq \{v \in V(H'_{i-1}) : |N_{H'_{i-1}}[v]| \geq (1 - \eta) \cdot |V(H'_{i-1})|\}$ and add $H'_{i-1}[Y_1] = G[Y_1]$ to $\mathcal{S}_i$.
       We have $V(K) \subseteq Y_1$ so $K \subseteq G[Y_1] \in \mathcal{S}_i$.
    \end{proof}

    Thus, by \cref{cl:exists-Hi}, there exists $H \in \mathcal{S}_{\ell_1 + \ell_2}$ such that $K \subseteq H$. 
    Let $s' \coloneqq |V(H)|$. 
    Then, $s' \geq |V(K)| \geq s$.
    If $H$ has type $1$ then $H \in \mathcal{A}$ by construction, and we are done by the second item of \cref{cl:exists-Hi}.
    Otherwise, $H$ was obtained by successive extractions from $H_0 \in \mathcal{S}_0, H'_0 \in \mathcal{S}_{H_0}, H_1 \in \mathcal{S}_1, \ldots, H'_{\ell_1+\ell_2-1} \in \mathcal{S}_{H_{\ell_1+\ell_2-1}}$.
    
    \begin{claim}
        For every $i \in [\ell_1]$, we have $|V(H'_{i-1}) \sm V(H_{i})| \geq s'$.
    \end{claim}
    
    \begin{proof}
        By contradiction, suppose that there exists $i \in [\ell_1]$ such that $|V(H'_{i-1}) \sm V(H_{i})| < s'$.
        Since $H$ has type $0$, $H'_{i-1}$ is not $\varepsilon$-dense (otherwise it would have been added to $\mathcal{S}_i$ as a type-$1$ element, which would imply that $H$ has type $1$).
        By construction, we have $V(H_i) = \{v \in V(H'_{i-1}) : |N_{H'_{i-1}}[v]| \geq (1 - \eta) \cdot |V(H'_{i-1})|\}$.
        Then, \cref{lem:extraction-step} implies that $|V(H_i)|\le (1-\varepsilon/2)|V(H'_{i-1})|$, so $|V(H'_{i-1})\sm V(H_i)| \geq \varepsilon/2 \cdot |V(H'_{i-1})|$.
        Therefore, $|V(H'_{i-1})| \leq \frac{2s'}{\varepsilon}$.

        By what we saw above, we have $|V(H_i)| \leq (1-\varepsilon/2) \cdot |V(H'_{i-1})|$.
        Using the same reasoning, a simple induction then shows that $|V(H_{\ell_1+\ell_2})| \leq (1 - \varepsilon/2)^{\ell_1+\ell_2 - (i-1)} \cdot |V(H'_{i-1})|$.
        Since $i-1 \leq \ell_1-1$, and using the definition of $\ell_2$, we have \begin{align*}
            |V(H_{\ell_1+\ell_2})| &\leq (1 - \varepsilon/2)^{\ell_2 + 1} \cdot |V(H'_{i-1})| \\
                &\leq (1 - \varepsilon/2)^{\ell_2 + 1} \cdot \frac{2s'}{\varepsilon} \\
                &< s',
        \end{align*}
        a contradiction.
    \end{proof}

    Thus, for every $i \in [\ell_1]$, by \cref{lem:large-eps-approx} applied to the hypergraph with vertex set $W_{H_i} \coloneqq V(H'_{i-1}) \sm V(H_i)$ and edge set $\{N_G[v] \cap W_{H_i} : v \in V(G)\}$, which has VC-dimension at most $d$ since $G$ does, there exists a set $X_{i-1} \subseteq W_{H_i}$ of size $s'$ such that for every $v \in V(G)$, we have $\left|\frac{|N[v] \cap W_{H_i}|}{|W_{H_i}|} - \frac{|N[v] \cap X_{i-1}|}{|X_{i-1}|}\right| \leq \varepsilon/4$.
    Write $V(H) \eqqcolon X_{\ell_1}$ for convenience.

    \begin{claim}\label{cl:dense-before}
        For all $i < j \in \{0, \ldots, \ell_1\}$, every vertex in $X_j$ is $\varepsilon/2$-dense to $X_i$.
    \end{claim}

    \begin{proof}
        Let $i < j \in \{0, \ldots, \ell_1\}$ and let $u \in X_j$ be arbitrary.
        By definition of $X_i$, it suffices to prove that $u$ is $\varepsilon/4$-dense to $W_{H_{i+1}}$.
        Since $u \in X_j$ then $u \in V(H_{i+1})$ so by definition we have $|N_{H'_{i}}[u]| \geq (1 - \eta) \cdot |V(H'_{i})|$.
        It then follows from \cref{lem:extraction-step} that $u$ is $\varepsilon/4$-dense to $W_{H_{i+1}}$.
    \end{proof}

    Since $\ell_1 + 1 \geq 2/\varepsilon$ and all sets $X_i$ have size $s'$, it follows immediately from \cref{cl:dense-before} that $G[X_0 \cup \ldots \cup X_{\ell_1-1} \cup V(H)]$ is $\varepsilon$-dense.
    Therefore, $A \coloneqq G[X_0 \cup \ldots \cup X_{\ell_1-1} \cup V(H)]$ was added to $\mathcal{A}$, $V(A)$ contains $K$, and \cref{cl:dense-before} again implies that every $v \in V(K)$ satisfies $|N[v] \cap V(A)| \geq (1 - \varepsilon) \cdot |V(A)|$.
\end{proof}

\subsection{Strong aggregation in bounded VC-dimension}\label{sec:strong-aggregation-in-VC-dim}

We are now ready to prove~\Cref{thm:strong-agg-in-bounded-vc-dim}, which we restate for convenience.

\strongaggVC*

\begin{proof}[Proof of~\Cref{thm:strong-agg-in-bounded-vc-dim}]
    Let $\mathcal{C}$ be a hereditary graph class with bounded VC-dimension.
    By~\Cref{thm:amalgamation-implies-agg-in-VC-dim}, it suffices to show that $\mathcal C$ is polynomially snaring. 

    Let $G = (V, E)$ be a graph in $\mathcal C$, and let $\varepsilon > 0$. We consider the bipartite cover $\widehat{G}$ of $G$, which is the bipartite graph on two copies $V_L, V_R$ of $V$, with edges $v_Lv_R$ for every $v \in V$ and $u_Lv_R, v_Lu_R$ for every $uv \in E$. Notice that by construction, $\widehat{G}$ has bounded VC-dimension because $G$ does.

    We apply~\Cref{thm:strict-bipartite-classes-uniformly-strong} to obtain a polynomial-size right-sided strong $\varepsilon$-aggregator $\widehat{\mathcal A}$ of $\widehat{G}$.
    We now construct an $\varepsilon$-snare $\mathcal{A}$ for $G$ as follows. For each element $\widehat{G}[\widehat{H}_L \uplus \widehat{H}_R]$ of $\widehat{\mathcal A}$, define $H \vcentcolon = \{v \in V \colon v_L \in \widehat{H}_L\}$, and add $G[H]$ to $\mathcal A$. This completes the construction.

    Let $K$ be any clique in $G$, and let $K_L \vcentcolon = \{ v_L \colon v \in K\}$ and $K_R \vcentcolon = \{v_R \colon v \in K\}$. By construction of $\widehat{G}$, $K_L, K_R$ are the parts of a biclique in $\widehat{G}$. Then there exists some $\widehat{G}[\widehat{H}_L \uplus \widehat{H}_R] \in \widehat{\mathcal{A}}$ such that $K_L \subseteq \widehat{H}_L$ and $K_R \subseteq \widehat{H}_R$. With $H \vcentcolon = \{v \in V \colon v_L \in \widehat{H}_L\}$, it follows that $K \subseteq H$. Furthermore, for every $v \in K$ we have
    \[ |N_G[v] \cap H| = |N_{\widehat{G}}(v_R) \cap \widehat{H}_L| \geq (1 - \varepsilon)\cdot|\widehat{H}_L| = (1 - \varepsilon)\cdot|H| ,\]
    so $\mathcal A$ is a polynomial-size $\varepsilon$-snare of $G$, as desired. 
\end{proof}

\section{A useful relaxation: \texorpdfstring{$c$}{c}-fold aggregation}\label{sec:c-fold-aggregation}

In this section we will develop some tools which we will use to show the existence of polynomial aggregators for graph classes beyond those with bounded VC-dimension. 
Our idea is to study a natural relaxation where we ask that each clique is contained in the union of constantly-many dense subgraphs.

\begin{definition}[$c-$fold Aggregator]
For $c \in \mathbb N$ and $\varepsilon > 0$, a \emph{$c$-fold $\varepsilon$-aggregator} of a graph $G$ is a collection $\mathcal{A}$ of $\varepsilon$-dense induced subgraphs of $G$ such that for each clique~$K$ in $G$, there exist~$c$ elements $H_{i_1}, \ldots, H_{i_c} \in \mathcal{A}$ such that $K \subseteq H_{i_1} \cup \ldots \cup H_{i_c}$. \end{definition}

As with other notions of aggregation, we say that for a fixed $c$, a class~$\mathcal C$ of graphs is \emph{polynomially $c$-fold aggregating} if there exists a function $f$ such that for every $\varepsilon > 0$ and $G \in \mathcal C$, $G$ admits a $c$-fold $\varepsilon$-aggregator of size at most $n^{f(1/\varepsilon)}$, where $n$ is the number of vertices of $G$.

The main result of this section is to show that polynomial $c$-fold aggregation implies polynomial aggregation. 
In fact, for every fixed $c$ and $\varepsilon>0$, we give a polynomial-time algorithm that transforms a polynomial-size $c$-fold $\eta$-aggregator into a polynomial-size $\varepsilon$-aggregator, provided $\eta>0$ is sufficiently small in terms of $c$ and $\varepsilon$.
The main difficulty is captured in the following lemma. We will see an application of this result in~\Cref{sec:DEH-section}, to show that the Dense \erdos-Hajnal property is a sufficient condition for hereditary graph classes to be polynomially aggregating.

\begin{lemma}\label{lemma:2-fold-agg-implies-agg}
Let $\mathcal C$ be a hereditary graph class. If $\mathcal C$ is polynomially $2$-fold aggregating, then $\mathcal{C}$ is polynomially aggregating.
\end{lemma}

The proof formalizes the argument presented in~\Cref{intro:DEH-graphs}.

\begin{proof}
    Suppose that $\mathcal{C}$ is polynomially $2$-fold aggregating with function $f$.
    Let $G \in \mathcal C$ be an $n$-vertex graph and $\varepsilon > 0$. 
    Let $\varepsilon' \coloneqq \varepsilon^5/2^{14}$.
    By assumption, there exists a $2$-fold $\varepsilon'$-aggregator $\mathcal{A}'$ for $G$ of size at most $n^{f(1/\varepsilon')}$. We construct an $\varepsilon$-aggregator $\mathcal A$ for $G$.
    Informally, for every pair $A, B$ of elements of $\mathcal{A}'$, we will add to $\mathcal{A}$ a polynomial number of $\varepsilon$-dense subgraphs of $G$, and show that every clique of $G$ which is covered by $A \cup B$ is covered by one of them.

    Let $A, B \in \mathcal{A}'$, assume without loss of generality that $|A| \geq |B|$.
    We build subsets of $A, B$ recursively as follows.
    First, set $B_0 \coloneqq B$, and let $A_0$ be the subset of $A$ consisting of all vertices of $A$ with more than $(1-\varepsilon) \cdot |B_0|$ neighbors in $B_0$. 
    We add $G[A_0 \cup B_0]$ to $\mathcal A$.
    Next, we iterate over every choice of $x_1 \in A \setminus A_0$. 
    For each such $x_1$, we restrict $B_0$ to the neighborhood of $x_1$ to form $B_1 \coloneqq B_0 \cap N(x_1)$. 
    We then define $A_1$ as the subset of $A$ consisting of all vertices of $A$ with more than $(1-\varepsilon) \cdot |B_1|$ neighbors in $B_1$.
    We add $G[A_1 \cup B_1]$ to $\mathcal A$.
    Next, we iterate over every choice of $x_2 \in A \setminus A_1$.
    We repeat the process, adding $G[A_i \cup B_i]$ to $\mathcal A$ at each step, until either $|B_i| \leq \varepsilon\cdot|A|/8$ or $A \setminus A_i$ is empty.
    On this last step, instead of adding $G[A_i \cup B_i]$ to $\mathcal A$, we add $G[A \cup B_i]$ to $\mathcal A$.

    We now argue that $\mathcal{A}$ has polynomial size.
    At  level $i$ of the recursion tree described above, we consider at most $n^{i+1}$ choices of $x_{i+1}$, noting that some nodes may overlap with their decisions. 
    Thus, to argue that $\mathcal A$ has polynomial size, it suffices to argue that the recursion depth is bounded.
    The key observation is that for every $i$, since $x_i \in A \setminus A_{i-1}$, we have $|B_i| = |B_{i-1} \cap N(x_i)| \leq (1-\varepsilon) \cdot |B_{i-1}|$.
    Let $k \coloneqq \ln(8/\varepsilon)/\varepsilon$. Then we have
    \begin{align*}
        |B_k| &\leq (1 - \varepsilon)^k\cdot|B| \leq (1 - \varepsilon)^k\cdot|A| \\
        &\leq e^{-\varepsilon\cdot k}\cdot|A| \\
        &= e^{-\ln(8/\varepsilon)}\cdot|A| = \varepsilon\cdot|A|/8,
    \end{align*}
    so the process stops after at most $\ln(8/\varepsilon)/\varepsilon$ steps, which establishes the polynomial-size bound.

    Now we argue that every clique is contained in some element of $\mathcal A$.
    Let $K \subseteq G$ be a clique.
    Since $\mathcal{A}'$ is a $2$-fold aggregator for $G$, there exist $A, B \in \mathcal{A}'$ such that $K \subseteq A \cup B$.
    Notice that if $x_1 \in K$, then $K \subseteq A \cup B_1$.
    As we iterate, if $\{x_1, \ldots, x_{i}\} \subseteq K$, then $K \subseteq A \cup B_i$. 
    We follow branches corresponding to vertices of $K$ until either $K\cap(A\setminus A_i)=\emptyset$ at a non-terminal step, or a terminal step is reached.
    In the first case, $G[A_i\cup B_i]\in\mathcal A$ contains $K$; in the second, $G[A\cup B_i]\in\mathcal A$ contains $K$.
 
    It remains to establish the densities of the elements of $\mathcal A$. First, we consider the subgraph $G[A \cup B_i]$ added on the last step. 
    Recall that we terminate either because $|B_i| \leq \varepsilon\cdot|A|/8$ or because there is no valid choice of $x_{i+1}$.
    First, assume that $|B_i| \leq \varepsilon\cdot|A|/8$. 
    Then since $G[A]$ is $\varepsilon'$-dense, the number of non-edges in $G[A \cup B_i]$ is upper-bounded by
    \begin{align*}
        &\varepsilon'\cdot|A|^2 + 1\cdot |B_i|^2 + 1 \cdot |A|\cdot|B_i| \\
        &\leq \varepsilon'\cdot|A|^2 + \frac{\varepsilon^2}{64}\cdot|A|^2 + \frac{\varepsilon}{8}\cdot|A|^2 \\
        &< \frac{\varepsilon}{4}\cdot|A|^2 \leq \frac{\varepsilon}{4}\cdot|A \cup B_i|^2 \leq \varepsilon\cdot\binom{|A \cup B_i|}{2}.
    \end{align*}
    Thus, $G[A \cup B_i]$ is $\varepsilon$-dense if $|B_i| \leq \varepsilon\cdot|A|/8$.
    
    Otherwise, $|B_i|>\varepsilon|A|/8$, and we terminated because there was no valid choice of $x_{i+1}$, so $A_i=A$.
    The missing-edge estimate below, applied with $A_i=A$, will establish the density of $G[A\cup B_i]$.
    We first verify that $G[B_i]$ is $\varepsilon$-dense.
    Recall that $|A| \geq |B|$, so we have $|B_i| \geq \varepsilon\cdot|B|/8$.
    Also, $G[B]$ is $\varepsilon'$-dense by hypothesis, and $G[B_i]$ is an induced subgraph of $G[B]$. Then the number of non-edges in $G[B_i]$ is upper-bounded by
    \[ \varepsilon'\cdot|B|^2 \leq \frac{64\varepsilon'}{\varepsilon^2}\cdot|B_i|^2 < \frac{\varepsilon}{4}\cdot|B_i|^2 \leq \varepsilon\cdot\binom{|B_i|}{2},\] so $G[B_i]$ is $\varepsilon$-dense, as desired. 

    Now we need only argue about the subgraphs $G[A_i \cup B_i]$ added at intermediate steps. By definition of $A_i$, a $(1 - \varepsilon)$-fraction of the edges from $A_i \times B_i$ exist. Furthermore, since these subgraphs are added at intermediate steps, we may assume that $|B_i| \geq \varepsilon\cdot|A|/8$, and thus $G[B_i]$ is $\varepsilon$-dense, as argued above. We complete the proof by considering the size of $A_i$.

    If $|A_i| \geq \varepsilon\cdot|B_i|/8$, then we have $|A_i| \geq \varepsilon^2\cdot|A|/64$. 
    Then the number of non-edges in $G[A_i]$ is upper-bounded by
    \[
        \varepsilon'\cdot|A|^2 \leq \frac{64^2\varepsilon'}{\varepsilon^4}\cdot|A_i|^2 = \frac{\varepsilon}{4}\cdot|A_i|^2 \leq \varepsilon\cdot\binom{|A_i|}{2},
    \]
    so $G[A_i]$ is $\varepsilon$-dense.
    To establish density of the union despite possible overlap, put $U=A_i\setminus B_i$.
    Since $U\subseteq A$ and $B_i\subseteq B$, for $|B_i|\ge2$ the number of non-edges in $G[A_i\cup B_i]$ is at most
    \[
    2\varepsilon'|A|^2+\varepsilon|U||B_i|
    \le \frac{\varepsilon}{4}|B_i|^2+\varepsilon|U||B_i|
    \le \varepsilon\binom{|A_i\cup B_i|}{2},
    \]
    using $|B_i|\ge\varepsilon|A|/8$ and $|A_i\cup B_i|=|U|+|B_i|$.
    If $|B_i|\le1$, the same internal bound and the definition of $A_i$ show that the union is complete.
    Thus $G[A_i\cup B_i]$ is $\varepsilon$-dense.

    Finally, if $|A_i| < \varepsilon\cdot |B_i|/8$, then the number of non-edges in $G[A_i \cup B_i]$ is upper-bounded by
    \begin{align*}
        &1\cdot |A_i|^2 + \frac{64\varepsilon'}{\varepsilon^2}\cdot|B_i|^2 + \varepsilon\cdot|A_i|\cdot|B_i| \\
        &\leq \frac{\varepsilon^2}{64}\cdot|B_i|^2 + \frac{64\varepsilon'}{\varepsilon^2}\cdot|B_i|^2 + \frac{\varepsilon^2}{8}\cdot|B_i|^2 \\
        &< \frac{\varepsilon}{4}\cdot|B_i|^2 \leq \frac{\varepsilon}{4}\cdot|A_i \cup B_i|^2 \leq \varepsilon\cdot\binom{|A_i \cup B_i|}{2},
    \end{align*}
    so $G[A_i \cup B_i]$ is $\varepsilon$-dense, as desired.
\end{proof}

It is easy to generalize the argument of~\Cref{lemma:2-fold-agg-implies-agg} to the case where $c > 2$. By considering every pair of elements in a $c$-fold aggregator, we produce a $\lceil c/2 \rceil$-fold aggregator, with some controlled blowup in size and some small loss of density. Repeating $O(\log c)$ times yields the desired result.
\begin{corollary}
    Let $\mathcal C$ be a hereditary graph class, and $c \in \mathbb N$. If $\mathcal C$ is polynomially $c$-fold aggregating, then $\mathcal{C}$ is polynomially aggregating.
\end{corollary}

\section{Linear dense or anticomplete pairs, a win/win strategy.}\label{sec:DEH-section}

A classic approach for the Erd\H{o}s-Hajnal conjecture is the so-called \emph{Strong Erd\H{o}s-Hajnal property} (SEH for short): A class $\cal C$ of graphs has the SEH property if there exists a constant $c>0$ such that every $n$-vertex graph $G \in \cal C$ with $n \geq 2$ contains two disjoint vertex sets $A,B$ each of size at least $c \cdot n$ that are \emph{complete} (all edges between $A$ and $B$) or \emph{anticomplete} (no edge between $A$ and $B$). 
Understanding which graph classes have the SEH property has been a very active area of research; see the discussion in~\Cref{intro:DEH-graphs}. 

We introduce a relaxation of the SEH property and show that it already implies aggregation.
Say that a class $\cal C$ of graphs has the \emph{Dense Erd\H{o}s-Hajnal property} (DEH for short) if for any $\varepsilon>0$, there exists a constant $c_\varepsilon>0$ such that every $n$-vertex graph $G$ in $\cal C$ with at least two vertices has two disjoint vertex sets $A,B$ each of size at least $c_\varepsilon \cdot n$ that are anticomplete or form an \emph{$\varepsilon$-dense pair} (the number of edges between $A$ and $B$ is at least $(1-\varepsilon) \cdot |A| \cdot |B|$). In~\Cref{sec:deh-implies-aggregation} we will show that hereditary graph classes with the DEH property are polynomially aggregating. First, in~\Cref{sec:deh-vs-seh}, we show that the DEH property is a strict generalization of the SEH property.

\subsection{The DEH property strictly generalizes the SEH property}\label{sec:deh-vs-seh}

We present some examples of classes having the DEH property but not the SEH property.

Recall that a graph $G = (V, E)$ is a \emph{comparability graph} if there exists a partial order $\prec$ on $V$ such that for all $u, v \in V(G)$, we have $uv \in E$ if and only if $u$ and $v$ are comparable in $\prec$.
$G$ is a \emph{co-comparability graph} if its complement $\overline{G}$ is a comparability graph, or equivalently if there exists a partial order $\prec$ on $V$ such that for all $u, v \in V(G)$, we have $uv \in E$ if and only if $u$ and $v$ are \emph{not} comparable in $\prec$.

Fox \cite{F06} showed that the class of comparability graphs does not have the SEH property. Since this property is preserved by complementation, the same holds for co-comparability graphs.

\begin{lemma}[\cite{F06}]
    The class of comparability graphs and the class of co-comparability graphs do not have the SEH property.
\end{lemma}

Fox's construction actually gives a stronger conclusion.

\begin{lemma}[{\cite[Theorem~2]{F06}}]
    The class of comparability graphs does not have the DEH property.
\end{lemma}

Somewhat surprisingly, we show that this result does not extend to co-comparability graphs. A second proof of the following can be derived from~\Cref{lem:deh-balanced-separators}; see~\Cref{sec:AI-section}.

\begin{lemma}\label{lemma:co-comparability-has-DEH}
The class of co-comparability graphs has the DEH property.
\end{lemma}

\begin{proof}
Let $G = (V, E)$ be a co-comparability graph and let $\prec$ be a partial order on $V$ that witnesses that $G$ is a co-comparability graph.
Let $D$ be the directed graph on vertex set $V$, with an arc $u \to v$ if and only if $u \prec v$.
Observe that $D$ is a directed acyclic graph.
Note also that $uv \in E(G)$ if and only if there is no arc between $u$ and $v$ in $D$.

For simplicity, we ignore rounding issues, as they would only result in a minor change in the constants.
Let $\varepsilon > 0$ be given and set $c_{\varepsilon} \coloneqq \varepsilon/4$.

First, suppose that some vertex $v \in V$ has in-degree and out-degree at least $\frac{\varepsilon}{4} \cdot n$ in $D$.
By transitivity of $\prec$, every in-neighbor of $v$ in $D$ sends an arc to every out-neighbor of $v$ in $D$.
Therefore, $N^-_D(v), N^+_D(v)$ is an anticomplete pair in $G$, and both sets have size at least $c_{\varepsilon} \cdot n$.

Otherwise, every $v \in V$ has in-degree or out-degree at most $\frac{\varepsilon}{4} \cdot n$ in $D$.
By symmetry, we may assume that at least $n/2$ vertices have in-degree at most $\frac{\varepsilon}{4} \cdot n$ in $D$, let $X$ be a set of $n/2$ such vertices.
By restriction, $D[X]$ is acyclic, so by taking an initial segment in a topological ordering, we can obtain a partition of $X$ into two sets $X_1, X_2$ of size $n/4$, such that every arc between them in $D$ goes from $X_1$ to $X_2$.
Since every vertex in $X$ has in-degree at most $\frac{\varepsilon}{4} \cdot n$ in $D$, there are at most $\frac{\varepsilon}{16} \cdot n^2$ arcs between $X_1$ and $X_2$.
Therefore, the number of edges between $X_1$ and $X_2$ in $G$ is at least $\frac{n^2}{16} - \frac{\varepsilon \cdot n^2}{16} = (1-\varepsilon) \cdot \frac{n^2}{16} = (1 - \varepsilon) \cdot |X_1| \cdot |X_2|$.
Thus, the sets $X_1$ and $X_2$ form an $\varepsilon$-dense pair in $G$, and both have size at least $c_{\varepsilon} \cdot n$.
\end{proof}

The SEH property is completely characterized for classes defined by finitely many forbidden induced subgraphs.
By considering sparse random graphs and their complement, it is easy to see that the forbidden family must contain a forest and the complement of a forest (see \cite{CFLPP18} for a proof).
Chudnovsky, Scott, Seymour, and Spirkl~\cite{CSSS20} proved that this necessary condition is also sufficient.
The necessary condition already yields the following.

\begin{lemma}[\cite{CSSS20}]
    For every forest $F$ that is not an induced subgraph of $P_4$, the class of $F$-free graphs does not have the SEH property.
\end{lemma}

Conversely, if $F$ is an induced subgraph of $P_4$, then every $F$-free graph is a cograph, and cographs have the SEH property.

The failure of the SEH property does not rule out the Erd\H{o}s-Hajnal property.
Nguyen, Scott, and Seymour~\cite{NSS26} proved that $P_5$-free graphs have the Erd\H{o}s-Hajnal property, and Nguyen~\cite{N26} strengthened this by proving that they are polynomially $\chi$-bounded.
More recently, Nguyen~\cite{N26paths} proved that $P_t$-free graphs have the Erd\H{o}s-Hajnal property for every fixed $t$.

We now show that for every forest $F$, the class of $F$-free graphs has the DEH property. 
We will rely on the central result from the proof of Chudnovsky, Scott, Seymour, and Spirkl that graphs forbidding a forest and the complement of a forest have the SEH property.

\begin{lemma}[{\cite{CSSS20}}] \label{lem:F-CSSS}
    For every forest $F$ there exists $\varepsilon > 0$ such that every $n$-vertex $F$-free graph $G$ with $n \geq 2$ satisfies one of the following: \begin{itemize}
        \item There exists a vertex of degree more than $\varepsilon \cdot n$.
        \item $G$ contains two disjoint sets of size at least $\varepsilon \cdot n$ which are anticomplete.
    \end{itemize}
\end{lemma}

We will also use another result, first proved by Rödl \cite{R86}, with bounds later improved by Fox and Sudakov \cite{FS08}. In the following, we say that a graph $G$ on $n$ vertices is $\varepsilon$-\emph{sparse} if it has at most $\varepsilon\cdot\binom{n}{2}$ edges.

\begin{lemma}[\cite{R86}] \label{lem:Rodl}
    For every $t > 0$ and every $\varepsilon \in (0, 1/2)$, there exists $\delta > 0$ such that every $n$-vertex graph $G$ satisfies one of the following: \begin{itemize}
        \item $G$ contains all $t$-vertex graphs as induced subgraphs.
        \item $G$ contains a set of at least $\delta \cdot n$ vertices which induces a $\varepsilon$-sparse subgraph.
        \item $G$ contains a set of at least $\delta \cdot n$ vertices which induces a $\varepsilon$-dense subgraph.
    \end{itemize}
\end{lemma}

We are now ready to prove the following.

\begin{lemma}\label{lemma:forest-free-DEH}
For every forest $F$, the class of $F$-free graphs has the DEH property.
\end{lemma}

\begin{proof}
    Let $F$ be a forest, let $G$ be an $F$-free graph with $n \geq 2$ vertices and let $\varepsilon > 0$ be given.
    Let $\varepsilon_F > 0$ be given by \cref{lem:F-CSSS}.
    Let $\varepsilon' = \min\{\varepsilon/2, \varepsilon_F/8\}$, and
    let $\delta > 0$ be given by \cref{lem:Rodl} for $|V(F)|$ and $\varepsilon'$.
    Set $c_{\varepsilon} \coloneqq \min\left\{\frac{\delta}{3}, \frac{\varepsilon_F \cdot \delta}{2}\right\}$.

    If $n<2/\delta$, consider any two vertices. 
    If they are adjacent, they form an $\varepsilon$-dense pair with both sides of size at least $\frac{\delta}{2} \cdot n \geq c_{\varepsilon} \cdot n$. 
    Otherwise, they form an anticomplete pair with both sides of size at least $c_{\varepsilon} \cdot n$. 
    Hence, we may assume that $n \geq 2/\delta$.

    By \cref{lem:Rodl}, $G$ contains a set $X$ of at least $\delta \cdot n \geq 2$ vertices which induces a subgraph with edge density either at least $1-\varepsilon'$ or at most $\varepsilon'$.

    In the first case, consider a uniformly random bisection $(A,B)$ of $X$, that is, a partition of $X$ into two sets whose sizes differ by at most one.
    Every bisection separates exactly $|A||B|$ pairs of vertices.
    By symmetry, each pair of vertices is therefore separated with probability $|A||B|/\binom{|X|}{2}$.
    By linearity of expectation,
    \[
        \mathbb{E}[e(A,B)]
        = \frac{|A||B|}{\binom{|X|}{2}}\,e(G[X])
        \ge (1-\varepsilon')|A||B|.
    \]
    Thus there is a bisection $(A,B)$ forming an $\varepsilon'$-dense pair, and hence an $\varepsilon$-dense pair.
    Such a bisection can be found in polynomial time by conditional expectations.
    Moreover, since $|X|\ge2$, we have $\min\{|A|,|B|\} = \left\lfloor\frac{|X|}{2}\right\rfloor \ge \frac{|X|}{3} \ge \frac{\delta n}{3} \ge c_\varepsilon n.$

    In the second case, let $Y \subseteq X$ be obtained from $X$ by removing all vertices with degree greater than $4\varepsilon' \cdot |X|$, formally $Y \coloneqq \{v \in X : |N_X(v)| \leq 4\varepsilon' \cdot |X|\}$.
    Since the average degree in $G[X]$ is at most $2\varepsilon' \cdot |X|$, it follows from Markov's inequality that $|Y| > |X|/2 \geq 1$, so every $v \in Y$ satisfies $|N_Y(v)| \leq 8\varepsilon' \cdot |Y| \leq \varepsilon_F \cdot |Y|$.
    By \cref{lem:F-CSSS}, since $|Y| \geq 2$, it follows that $G[Y]$ (hence $G$ too) contains two disjoint sets of size at least $\varepsilon_F \cdot |Y| \geq \varepsilon_F \cdot \delta \cdot n/2 \geq c_{\varepsilon} \cdot n$ which are anticomplete.
\end{proof}

\subsection{The DEH property implies polynomial aggregation}\label{sec:deh-implies-aggregation}

By a classic Ramsey-type bootstrapping argument, the SEH property implies the existence of either a linear-size anticomplete pair, or a linear-size $\varepsilon$-dense subgraph.
We now show that the same can be said of the DEH property. 
The argument is similar, with a bit more care needed to handle $\varepsilon$-dense pairs rather than complete pairs.

\begin{lemma}\label{lemma:DEH-implies-dense-subgraph}
    Let $\mathcal C$ be a hereditary graph class with the DEH property. Then for every $\varepsilon > 0$, there exists a constant $d > 0$ such that every $G\in \mathcal C$ contains either an anticomplete pair with both parts having size at least $d\cdot n$, or an $\varepsilon$-dense subgraph of size at least $d\cdot n$. 
\end{lemma}

\begin{proof}
    Let $\eta \coloneqq \varepsilon^2/4$ and $k \coloneqq \lceil 2/\varepsilon \rceil$. 
    Let $c_\eta$ be the constant given by the DEH property for density parameter $\eta$. 
    Set $d \coloneqq c_\eta^k\cdot(1 - \sqrt{\eta})^{k - 1}$ and $s \coloneqq k\cdot d$. 
    If $G$ contains an anticomplete pair $A, B$ with $|A|, |B| \geq d\cdot n$ then we are done, so assume otherwise. We will find a $\varepsilon$-dense subgraph of size $k\cdot \lfloor d\cdot n\rfloor$, which suffices since $k > 1$. In the rest of the proof, we will systematically omit the floor notation for simplicity.

    Applying the DEH property to $G$, we obtain an $\eta$-dense pair $A_1, B_1$ with $|A_1|, |B_1| \geq c_{\eta}\cdot n$. 
    Let $B_1' \subseteq B_1$ be formed by choosing the precisely $d\cdot n$ vertices of $B_1$ with the largest neighborhoods in $A_1$, breaking ties arbitrarily. 
    Notice that by our choice of vertices, at least a $(1 - \eta)$-fraction of the possible edges between $A_1$ and $B_1'$ exist.
    
    Next, let 
    \[A_1' \vcentcolon = \{v \in A_1 \colon |N(v) \cap B_1'| \geq (1 - \sqrt{\eta})\cdot|B_1'|\}.\] 
    Notice that the number of non-edges between $A_1$ and $B_1'$ is at least $|A_1 \setminus A_1'|\cdot \sqrt{\eta}\cdot|B_1'|$. 
    Since the pair $(A_1, B'_1)$ is $\eta$-dense, this number is at most $\eta \cdot |A_1| \cdot |B'_1|$.
    It follows that $|A_1'| \geq (1 - \sqrt{\eta})\cdot|A_1|\geq (1 - \sqrt{\eta})\cdot c_{\eta}\cdot n$.

    We recurse inside $A_1'$, finding an $\eta$-dense pair $A_2, B_2$ with $|A_2|, |B_2| \geq c_{\eta}^2\cdot(1 - \sqrt{\eta})\cdot n$. 
    We define $B_2'$ and $A_2'$ similarly, and then recurse again inside $A_2'$. 
    We continue for~$k$ steps. 
    Notice that we do not find any anticomplete pairs, since by hypothesis there are none with size at least $d\cdot n$. 
    Also, at each step $i$ we have $|B_i| \geq d\cdot n$, so our construction of $B_i'$ is valid.
    Finally, observe that for $i < j$, we have $A_j, B_j \subseteq A_i'$. 
    Then by our construction we have \[e(B_j', B_i') \geq (1 - \sqrt{\eta})\cdot|B_j'|\cdot|B_i'|.\]

    Now, consider $D \vcentcolon = B_1' \cup \ldots \cup B_k'$. 
    We will refer to the sets $B_i'$ as the \emph{parts} of $D$. 
    By construction, the parts are mutually disjoint, and each has size precisely $d \cdot n$, so $D$ has the desired size.
    If we choose two vertices of $D$ independently and at random with replacement, the probability that they land in the same part is $1/k$, since all $k$ parts have equal size.
    If we assume the two vertices are distinct, then we strictly decrease this probability, so fewer than a $1/k$-fraction of unordered pairs of $D$ lie in the same part.
    Since every pair of distinct parts has density at least $1 - \sqrt{\eta}$, the number of non edges in $G[D]$ is at most 
    \[\left(\sqrt{\eta } + \frac{1}{k}\right) \binom{|D|}{2} \leq \left ( \frac{\varepsilon}{2} + \frac{\varepsilon}{2}\right) \binom{|D|}{2} = \varepsilon \binom{|D|}{2}, \]
    so $G[D]$ is $\varepsilon$-dense, as desired.
\end{proof}

Now we come to the main result of this section. By combining~\Cref{lemma:2-fold-agg-implies-agg,lemma:DEH-implies-dense-subgraph}, we show that the DEH property implies polynomial aggregation.
\DEHaggregating*

\begin{proof}
    Let $\mathcal C$ be a hereditary graph class with the DEH property. 
    Let $\varepsilon > 0$, and let $G \in \mathcal C$. 
    Let $\varepsilon' \coloneqq \varepsilon^2/32$, let~$d$ be the constant given by~\Cref{lemma:DEH-implies-dense-subgraph} for $\varepsilon'$, 
    and let $t$ be large enough that both (i) $t > \ln(8/(\varepsilon\cdot d))/(d\cdot\varepsilon')$ and (ii) $(1 - d)^t \leq 1/2$.

    We will show the existence of a $2$-fold $\varepsilon$-aggregator of $G$ of size at most $2n^t$, where $n$ is the number of vertices of $G$, which suffices by~\Cref{lemma:2-fold-agg-implies-agg}. 
    We proceed by strong induction on $n$.
    Notice that the result is trivially true for graphs of order $n \leq t$, as we can just enumerate the maximal cliques.
    Since $\mathcal{C}$ has the DEH property, by \cref{lemma:DEH-implies-dense-subgraph}, $G$ contains either an anticomplete pair with both parts having size at least $d \cdot n$, or an $\varepsilon'$-dense subgraph of size at least $d \cdot n$. 
    We consider these two cases separately.
    
    In the first case, $G$ contains an anticomplete pair $A, B$ with $|A|, |B| \geq d \cdot n$. 
    Notice that every clique is contained in $G_1 \vcentcolon = G\setminus A$ or in $G_2 \vcentcolon = G \setminus B$. 
    By induction, we obtain $2$-fold $\varepsilon$-aggregators $\mathcal A_1, \mathcal A_2$ of $G_1$ and $G_2$, respectively, each of size at most $2((1-d)n)^t = 2(1 - d)^tn^t \leq n^t$, using the definition of $t$ for the last inequality. 
    Then $\mathcal A_1 \cup \mathcal A_2$ suffices.

    In the second case, $G$ contains an $\varepsilon'$-dense subgraph $G[D]$ with $D \subseteq V(G)$ of size at least $d\cdot n$. 
    We now explicitly construct a $2$-fold $\varepsilon$-aggregator $\mathcal A$. 
    We begin by adding $G[D]$ to $\mathcal A$.
    
    Now, let $V_0 \coloneqq V \setminus D$. 
    Let $V_0'$ be the subset of $V_0$ consisting of all those vertices $v$ with $|V_0 \cap N[v]| \geq (1-d \cdot \varepsilon') \cdot |V_0|$. 
    If $|V_0'| \leq \varepsilon\cdot|D|/8$, then we add $G[V_0' \cup D]$ to $\mathcal A$. 
    Otherwise, we add $G[V_0']$ to $\mathcal A$.

    We then iterate over all choices of $x_1 \in V_0 \setminus V_0'$.
    For each choice of $x_1$, we recurse on $V_1 \vcentcolon = V_0 \cap N[x_1]$. 
    We continue this recursive process until either there is no valid choice of $x_{i+1}$, i.e., the sets $V_i$ and $V_i'$ are equal, or $|V_i| < \varepsilon\cdot|D|/8$. 
    In the former case we add $G[V_i]$ to $\mathcal A$ and terminate, and in the latter case we add $G[V_i \cup D]$ to $\mathcal A$ and terminate. 
    This completes the construction of $\mathcal A$.\looseness=-1

    At every node of the recursion tree described above we consider at most $n$ choices of $x_{i+1}$, giving at most $n^i$ nodes at level $i$. 
    Thus, to argue that $\mathcal A$ has size at most $2n^t$, it suffices to argue that the recursion depth is at most $t$. 
    The key observation is that for every $i$, since $x_i \in V_{i-1} \setminus V'_{i-1}$, we have $|V_i| = |V_{i-1} \cap N[x_i]| \leq (1-d\cdot\varepsilon') \cdot |V_{i-1}|$.
    The calculations are then as follows, using the definition of $t$.
    \begin{align*}
        |V_t| &\leq (1 - d\cdot\varepsilon')^t\cdot|V_0| < (1 - d\cdot\varepsilon')^t\cdot n \\
        &\leq e^{-d\cdot\varepsilon'\cdot t}\cdot n \leq \frac{\varepsilon\cdot d\cdot n}{8} \leq \varepsilon\cdot|D|/8.
    \end{align*} 
    
    Now we argue that for every clique $K$ in $G$, there exists a pair of elements of $\mathcal A$ whose union covers $K$. 
    Since $G[D] \in \mathcal A$, it suffices to argue that there is some element of $\mathcal A$ covering $K \setminus D$. 
    Notice that if $x_1 \in K$, then $(K \setminus D) \subseteq V_1$. 
    Similarly, if $\{x_1, \ldots x_i\} \subseteq K \setminus D$, then $(K \setminus D) \subseteq V_{i}$. 
    Thus, if at a terminal step in the recursion tree we have $\{x_1, \ldots, x_i\} \subseteq K \setminus D$, then $K \setminus D$ is covered by either the element $G[V_i] \in \mathcal A$ or the element $G[V_i \cup D] \in \mathcal A$. 
    Otherwise, there is some non-terminal step at which $(K \setminus D) \subseteq V_i'$. 
    In this case, $K \setminus D$ is covered either by $G[V_i'] \in \mathcal A$ or by $G[V_i' \cup D]\in \mathcal A$. 
    Thus, for every clique $K$ in $G$ there exists a pair of elements of $\mathcal A$ whose union covers $K$.

    Now we establish the densities of the elements of $\mathcal A$. 
    $G[D]$ is $\varepsilon'$-dense and therefore $\varepsilon$-dense. 
    If $G[V_i]$ is chosen at a terminal step, then $V_i' = V_i$, so the closed-degree condition implies that $G[V_i]$ is $(2d\varepsilon')$-dense, hence $\varepsilon$-dense, since $2d\varepsilon'\le\varepsilon$.
    If $G[V_i \cup D]$ is chosen instead, then we have that $|V_i| < \varepsilon\cdot|D|/8$. 
    Recalling that $G[D]$ is $\varepsilon'$-dense, the number of non-edges in $G[V_i \cup D]$ is upper bounded by
    \begin{align*}
        &\varepsilon'\cdot|D|^2 + 1\cdot|V_i|^2 + 1\cdot|D|\cdot|V_i| \\
        &\leq \frac{\varepsilon^2}{32}\cdot|D|^2 + \frac{\varepsilon^2}{64}\cdot|D|^2 + \frac{\varepsilon}{8}\cdot|D|^2 \\
        &< \frac{\varepsilon}{4}\cdot|D|^2 \leq \frac{\varepsilon}{4}\cdot|V_i \cup D|^2 \leq \varepsilon\cdot\binom{|V_i \cup D|}{2},
    \end{align*}
    so $G[V_i \cup D]$ is $\varepsilon$-dense. By an identical argument, if the subgraph $G[V_i' \cup D]$ is added at a non-terminal step, then it must be $\varepsilon$-dense. 
    It remains only to consider subgraphs $G[V_i']$ added at non-terminal steps. 
    In this case, we have that $|V_i'| \geq \varepsilon\cdot|D|/8 \geq \varepsilon\cdot d\cdot n/8$. 
    Then since $|V_i| \leq (1 - d)\cdot n$, we have
    \[ |V_i'| \geq \frac{\varepsilon\cdot d}{8\cdot (1 - d)}\cdot |V_i|.\]
    Any non-edge in $G[V_i']$ is a non-edge incident on a vertex of $V_i'$ in $G[V_i]$, and by definition every vertex in $V_i'$ has codegree at most $d\cdot\varepsilon'\cdot|V_i|$ in $G[V_i]$.
    It follows that the number of non-edges in $G[V_i']$ is upper bounded by
    \[ d\cdot\varepsilon'\cdot |V_i|\cdot |V_i'| \leq \frac{d\cdot\varepsilon'\cdot 8 \cdot (1 - d)}{\varepsilon\cdot d}\cdot|V_i'|^2 < \frac{d\cdot\varepsilon^2\cdot 8}{\varepsilon\cdot d\cdot 32}\cdot |V_i'|^2 \leq \frac{\varepsilon}{4} \cdot |V'_i|^2 \leq \varepsilon\cdot\binom{|V'_i|}{2},\]
    so $G[V_i']$ is $\varepsilon$-dense.
    This completes the proof.
\end{proof}

\section{Polynomial aggregation for comparability graphs}\label{sec:comparability-graphs}

In this section, we prove that the class of comparability graphs is polynomially aggregating. 
Recall that they do not have the DEH property, so we cannot simply apply \cref{thm:DEH-implies-aggregating}.

\poset*

We will need the Poincaré-Miranda theorem, which was first announced by Poincaré without proof in 1883-1884 \cite{P83,P84}, and then proved by Miranda in 1940 \cite{M40}, who showed that it is equivalent to the Brouwer fixed point theorem \cite{B11}.

\begin{theorem}\label{thm:Poincare-Miranda}
Consider $n$ continuous, real-valued functions of $n$  variables $f_1,\dots ,f_n : [0,1]^n \rightarrow \mathbb{R}$. Assume that for each variable $x_i$, the function $f_i$ is nonpositive when $x_i=0$ and nonnegative when $x_i=1$. Then there is a point in $[0,1]^n$  in which all functions are simultaneously equal to 0.
\end{theorem}

We will use a corollary of this result where the functions $f_i$ are derived from a bivariate function~$f$ on $[0,1]^2$. 
This result can also be obtained from Sperner's Lemma \cite{S28}.
First, we need some definitions.
An \emph{interval function} is a function $f: [0,1]^2 \rightarrow \mathbb{R}$ that is continuous, antisymmetric (that is $f(x,y)=-f(y,x)$) and increasing with respect to interval inclusion, that is whenever $0\leq x\leq x'\leq y'\leq y\leq 1$ we have $f(x',y')\leq f(x,y)$. Note that from the definition, we have $f(x,x)=0$ for all $x$, and $f(x,y)\geq 0$ whenever $x\leq y$.

A \emph{$k$-division} of an interval function $f$ is a sequence $0 = y_0\leq y_1\leq \dots \leq y_{k-1}\leq y_{k} = 1$ such that $f(y_0,y_1)=f(y_1,y_2)=\dots =f(y_{k-1},y_k)$.

\begin{lemma}\label{lem:exists-k-division}
    For every $k\geq 1$, every interval function has a $k$-division.
\end{lemma}

\begin{proof}
Let $k \geq 1$ and let $f : [0, 1]^2 \to \mathbb{R}$ be an interval function.
The result is trivial for $k = 1$ so we may assume $k \geq 2$.
For every $i \in [k-1]$, consider the function $f_i : [0, 1]^{k-1} \to \mathbb{R}, (x_1, \ldots, x_{k-1}) \mapsto f(x_{i-1},x_i)-f(x_i,x_{i+1})$, with $x_0 \coloneqq 0$ and $x_k \coloneqq 1$.
Observe that each $f_i$ is continuous, and $f_i(x)\leq 0$ when $x_i=0$ and $f_i(x)\geq 0$ when $x_i=1$. 

By \cref{thm:Poincare-Miranda}, there exists $y \coloneqq (y_1, \ldots, y_{k-1}) \in [0, 1]^{k-1}$ such that $f_i(y) = 0$ for every $i \in [k-1]$.
Therefore, for every $i \in [k-1]$, we have $f(y_{i-1}, y_i) = f(y_i, y_{i+1})$, setting $y_0 \coloneqq 0$ and $y_k \coloneqq 1$.
Let $t \coloneqq f(0, y_1)$ and note that $t \geq 0$ since $y_1 \geq 0$, and $f(y_i, y_{i+1}) = t$ for every $i \in [k-1]$.
If $t > 0$, since $f$ is an interval function, we obtain $0 = y_0 < y_1 < y_2 < \ldots < y_{k-1} < y_k = 1$.
If $t = 0$, sort $y_0, \ldots, y_k$ increasingly as $0 = z_0 \leq z_1 \leq \ldots \leq z_{k-1} \leq z_k = 1$.
Every interval $[z_{j-1}, z_{j}]$ is contained in an interval $[\min\{y_{i-1},y_i\},\max\{y_{i-1},y_i\}]$ for some $i \in [k]$.
By antisymmetry, we have $f(\min\{y_{i-1},y_i\},\max\{y_{i-1},y_i\}) = t = 0$, so since $f$ is increasing with respect to interval inclusion and $z_{j-1} \leq z_j$, we have $f(z_{j-1}, z_j) = 0$.
\end{proof}

We are now ready to prove \cref{thm:comparability-aggregagate}, which we restate for convenience.

\poset*

\begin{proof}
Let $G = (V, E)$ be a comparability graph, so there exists a partial order $\prec$ on $V$ such that for all $u, v \in V$, we have $uv \in E(G)$ if and only if $u \prec v$ or $v \prec u$.

Given $\varepsilon > 0$, let $k \coloneqq \lceil\frac{16}{\varepsilon}\rceil$, let $r \coloneqq 2k+2$, and let $s \coloneqq (r+1) \cdot k$.
We now describe the construction of an $\varepsilon$-aggregator $\mathcal{A}$ for $G$.
First, we add to $\mathcal{A}$ all maximal cliques of size at most $s$.
Then, for all $u_1 \preceq u_2 \preceq u_3 \preceq u_4$, for every integer $t \in \{0, \ldots, n-1\}$, we fix a subset of $t$ elements of $]u_1, u_4[$ that contains $]u_2, u_3[$, if such a set exists.
Let $\mathcal{I}$ denote the collection of all those fixed sets, and note that $|\mathcal{I}| \leq n^5$.
Then, we also add to $\mathcal{A}$ all the $\varepsilon$-dense induced subgraphs of $G$ whose vertex set is the union (non-necessarily disjoint) of $k$ sets in $\mathcal{I}$ and $2k+2$ singletons.
This concludes the construction of $\mathcal{A}$.
Note that $|\mathcal{A}| \leq n^{7k+s+2}$ and $\mathcal{A}$ only consists of $\varepsilon$-dense subgraphs of $G$ by construction.
We now argue that every maximal clique of $G$ is contained in an element of $\mathcal{A}$.

Let $K \subseteq G$ be a maximal clique. 
By the definition of a comparability graph, $K$ corresponds to a maximal chain $v_0 \prec v_1 \prec \ldots \prec v_c$ in $\prec$.
We can assume that $c \geq s$, otherwise $K \in \mathcal{A}$.

For all $i \leq j \in \{0, 1, \ldots, c\}$, let $\mu(i, j) \coloneqq \left|]v_i, v_j[\right|$.
Note that $\mu(i, i) = 0$ for every $i \in \{0, 1, \ldots, c\}$ and $\mu(i, j) \geq j-i - 1$ for all $i \leq j \in \{0, \ldots, c\}$ (because of $v_{i+1}, \ldots, v_{j-1}$).
For all $j \leq i \in \{0, 1, \ldots, c\}$, let $\mu(i, j) \coloneqq -\mu(j, i)$.
Then, $\mu$ is antisymmetric.

Now, we define $f : [0, c]^2 \to \mathbb{R}$ to be a continuous extension of $\mu$.
For this, we want to define $f(x, y)$ as the barycenter of $\mu$ between the four corners of the square inside the grid $[0, c]^2$ that contains $(x, y)$.
Formally, for $(x, y) \in [0, c]^2$, let \begin{align*}
    f(x,y)\coloneqq{}&
(1-x+\lfloor x\rfloor)(1-y+\lfloor y\rfloor)\,
\mu(\lfloor x\rfloor,\lfloor y\rfloor)\\
&+(x-\lfloor x\rfloor)(1-y+\lfloor y\rfloor)\,
\mu(\lceil x\rceil,\lfloor y\rfloor)\\
&+(1-x+\lfloor x\rfloor)(y-\lfloor y\rfloor)\,
\mu(\lfloor x\rfloor,\lceil y\rceil)\\
&+(x-\lfloor x\rfloor)(y-\lfloor y\rfloor)\,
\mu(\lceil x\rceil,\lceil y\rceil).
\end{align*}.

Note first that $\mu$ and $f$ coincide on integral values.
Observe also that $f$ is continuous by noting that it is a polynomial on all half open boxes in $[0,c]^2$, and that each box agrees on boundaries.
Using that $\mu$ is antisymmetric, it is immediate to verify that $f$ is also antisymmetric.
Since $\mu$ is increasing with respect to interval inclusion and $f$ is a bilinear interpolation (and thus monotonic) between adjacent integers that is continuous on boundaries, $f$ is also increasing with respect to interval inclusion.
Finally, let $g : [0, 1]^2 \to \mathbb{R}, (x, y) \mapsto f(c \cdot x, c \cdot y)$, and observe that $g$ is an interval function because $f$ is.

By \cref{lem:exists-k-division}, there is a $k$-division $0 = y_0 \leq \ldots \leq y_k = 1$ of $g$.
Let $t \coloneqq g(y_0, y_1) = \ldots = g(y_{k-1}, y_k)$.
For every $i \in \{0, \ldots, k\}$, let $x_i \coloneqq c \cdot y_i \in [0, c]$, and note that $t = f(x_0, x_1) = \ldots = f(x_{k-1}, x_k)$.

First, we argue that $t \geq r$.
Indeed, the $k$ intervals $[0, x_1], \ldots, [x_{k-1}, x_k]$ cover the set $[0, c]$.
Since $c \geq s = (r + 1) \cdot k$, some interval $[x_{i-1}, x_{i}]$ must contain at least $r + 2$ integers.
Then, the interval $]\lceil x_{i-1}\rceil, \lfloor x_i\rfloor[$ contains at least $r$ integers, so $\lfloor x_i\rfloor - \lceil x_{i-1}\rceil - 1 \geq r$.
Then, using that $f$ is increasing with respect to interval inclusion, we have \[t = f(x_{i-1}, x_i) \geq f(\lceil x_{i-1} \rceil, \lfloor x_i \rfloor) = \mu(\lceil x_{i-1} \rceil, \lfloor x_i \rfloor) \geq \lfloor x_i\rfloor - \lceil x_{i-1}\rceil - 1 \geq r.\]

Since $v_0 \prec v_1 \prec \ldots \prec v_c$ is a maximal chain in $\prec$, for every $i \in [c]$, we have $]v_{i-1}, v_i[ = \emptyset$, so $\mu(i-1, i) = 0$, so $f(i-1, i) = 0$.
Since $f$ is increasing with respect to interval inclusion, whenever $]x, y[$ contains no integer, we have $f(x, y) = 0$.
Since $t \geq r \geq 1$, this implies that each interval $]x_{i-1}, x_i[$ contains an integer.
Thus, for every $i \in [k]$, we have $\lfloor x_{i-1} \rfloor \leq \lceil x_{i-1} \rceil \leq \lfloor x_i \rfloor \leq \lceil x_i \rceil$.
For every $i \in \{0, \ldots, k\}$, let $w^-_i \coloneqq v_{\lfloor x_i \rfloor}$ and $w^+_i \coloneqq v_{\lceil x_i \rceil}$.
Thus, for every $i \in [k]$ we have $w^-_{i-1} \preceq w^+_{i-1} \preceq w^-_i \preceq w^+_i$.

For every $i \in [k]$, by definition of $f$ and since $f$ is increasing with respect to interval inclusion, we have $\mu(\lceil x_{i-1}\rceil, \lfloor x_i \rfloor) \leq f(x_{i-1}, x_i) \leq \mu(\lfloor x_{i-1} \rfloor, \lceil x_i \rceil)$.
Thus, since $\mu$ takes integral values, there exists a set of $\lceil t \rceil$ elements of $]w^-_{i-1}, w^+_i[$ that contains $]w^+_{i-1}, w^-_{i}[$.
Thus, there exists such a set $S_i \in \mathcal{I}$ by definition.

Let $H$ be the subgraph of $G$ induced by $S_1 \cup \ldots \cup S_k \cup \{w^-_0, \ldots, w^-_k, w^+_0, \ldots, w^+_k\}$.
We show that $K \subseteq H$ and that $H \in \mathcal{A}$, which will conclude the proof.
Let $v \in V(K)$, so there exists $j \in \{0, \ldots, c\}$ such that $v = v_j$.
Since the intervals $[0, x_1], \ldots, [x_{k-1}, c]$ cover $[0, c]$, there exists $i \in [k]$ such that $j \in [x_{i-1}, x_i]$.
Then, $\lceil x_{i-1} \rceil \leq j \leq \lfloor x_i \rfloor$ so $w^+_{i-1} \preceq v_j \preceq w^-_i$.
If $v_j \in \{w^+_{i-1}, w^-_i\}$ then $v_j \in V(H)$ and we are done.
Otherwise, $w^+_{i-1} \prec v_j \prec w^-_i$ so $v_j \in ]w^+_{i-1}, w^-_i[ \subseteq S_i \subseteq V(H)$ and we are also done.

We now show that $H \in \mathcal{A}$.
By construction of $H$ and by definition of $\mathcal{A}$, it suffices to show that $H$ is $\varepsilon$-dense.
For this, we first argue that $S_i$ and $S_j$ are complete whenever $|i - j| > 1$.
Let $i \leq j \in [k]$ such that $j > i+1$.
Since $f(x_i, x_{i+1}) = t \geq r \geq 1$, it follows that the set $]x_i, x_{i+1}[$ contains an integer $m$.
Then, $\lceil x_i \rceil \leq m \leq \lfloor x_{i+1} \rfloor \leq \lfloor x_{j-1} \rfloor$.
Therefore, $w^+_i \preceq v_m \preceq w^-_{j-1}$.
Since $S_i \subseteq ]w^-_{i-1}, w^+_i[$ and $S_j \subseteq ]w^-_{j-1}, w^+_j[$, it follows from the transitivity of $\prec$ that for every $u \in S_i$ and for every $v \in S_j$ we have $u \prec v$, so $S_i$ and $S_j$ are complete.

The sets $S_1, \ldots, S_k$ all have size $\lceil t \rceil \geq t \geq r$, and the set $\{w^-_0, \ldots, w^-_k, w^+_0, \ldots, w^+_k\}$ has size at most $2k+2$.
Furthermore, by the above, $S_i$ and $S_j$ are disjoint whenever $|i - j| > 1$.
Thus, $|V(H)| \geq k/2 \cdot \lceil t \rceil$.
Since $\lceil t \rceil \geq r$, using the definition of $k$, we have \[|V(H) \setminus (S_1 \cup \ldots \cup S_k)| \leq 2k+2 = r \leq \frac{\varepsilon}{2} \cdot \frac{k}{2} \cdot r \leq \frac{\varepsilon}{2} \cdot \frac{k}{2} \cdot \lceil t\rceil \leq \frac{\varepsilon}{2} \cdot |V(H)|.\]
Furthermore, every vertex $v \in S_1 \cup \ldots \cup S_k$ is adjacent to all but at most $3 \cdot \lceil t \rceil + 2k+2 \leq 4 \cdot \lceil t \rceil$ vertices of $H$.
Since $|V(H)| \geq k/2 \cdot \lceil t \rceil$, using the definition of $k$, it follows that every vertex $v \in S_1 \cup \ldots \cup S_k$ is adjacent to all but at most $\frac{\varepsilon}{2} \cdot |V(H)|$ vertices of $H$.

Putting it all together, we obtain
\begin{align*}
    2e(H) &= \sum_{v \in V(H)}|N_H(v)| \\
        &\geq \sum_{v \in S_1 \cup \ldots \cup S_k} |N_H(v)| \\
        &\geq \sum_{v \in S_1 \cup \ldots \cup S_k} (1 - \varepsilon/2) \cdot |V(H)|\\
        &\geq (1 - \varepsilon/2)^2 \cdot |V(H)|^2  \\
        &\geq (1-\varepsilon) \cdot |V(H)|^2.
\end{align*}
Therefore, $H$ has density \[\frac{e(H)}{\binom{|V(H)|}{2}} \geq \frac{2e(H)}{|V(H)|^2} \geq 1-\varepsilon,\] so $H$ is $\varepsilon$-dense, so $H \in \mathcal{A}$ and we are done.
\end{proof}

\section{Efficient algorithms: the case of cographs}\label{sec:cographs}

While the classes of graphs with bounded VC-dimension or the DEH property are very general, it remains interesting to obtain better algorithms in more restricted classes. We take a step in this direction by studying cographs, which have both bounded VC-dimension and the SEH property.

A \emph{cograph} is a $P_4$-free graph. 
Another equivalent definition is that $G$ is a cograph if and only if every induced subgraph of $G$ with at least two vertices is disconnected or has a disconnected complement. 
This implies that every cograph has a \emph{decomposition tree}, namely a binary tree $T$ whose internal nodes are either labelled $+$ (join) or $-$ (disjoint union), and whose leaves are the vertices of $G$, such that two vertices $u,v$ of $G$ are joined by an edge if and only if their least common ancestor in $T$ is a $+$ node. 

We now provide an efficient algorithm based on the decomposition tree to compute aggregators in cographs, together with a quadratic-time algorithm for finding a member of the aggregator containing any given clique.

\begin{theorem}\label{thm:cographs}
For every $\varepsilon\in(0,1)$, there is an algorithm that, given an $n$-vertex cograph $G$, constructs an $\varepsilon$-aggregator $\mathcal A$ of size $n^{O(1/\varepsilon)}$ in $n^{O(1/\varepsilon)}$ time.
Moreover, given any clique $K$ of $G$, a member of $\mathcal A$ containing $K$ can be found in $O(n^2)$ time.
\end{theorem}

We begin with an overview, and some necessary definitions.
We include small cliques individually in the aggregator.
For each larger clique, we construct an induced subgraph $H$ containing it whose vertices are partitioned into mutually complete parts, each of size at most $\varepsilon |V(H)|$.
All missing edges lie within parts, so this guarantees that $H$ is $\varepsilon$-dense.
To obtain a family of polynomial size, we describe these containers using $O(1/\varepsilon)$ nodes of the decomposition tree and $O(1/\varepsilon)$ integers, each between $0$ and $n$.
We now introduce the definitions needed for these descriptions.

Let $G$ be a cograph with decomposition tree $T$.
Fix an order on the leaves of $T$ in which the leaves below each node appear consecutively.
For every node $x$ of $T$, let $DL(x)$ be the set of leaves of $T$ which are descendants of $x$ (recall that $DL(x)$ can also be seen as a set of vertices of $G$). 
We write $d\ell(x)$ for $|DL(x)|$.

A \emph{seed set} is a set $S$ of pairwise incomparable nodes of $T$ such that the least common ancestor of any two distinct nodes of $S$ is a $+$ node.
For a seed set $S$, we denote by $T_S$ the minimal subtree of $T$ that contains the root of $T$ and all nodes in $S$. 
We denote by $U_S$ the set of leaves of $T$ whose closest ancestor in $T_S$ either belongs to $S$ or is a $+$ node.
For every node $a$ of $T_S$, denote by $U_a$ the set of vertices in $U_S$ whose closest ancestor in $T_S$ is $a$.
The sets $U_a$ partition $U_S$, and distinct parts are complete to each other.
Indeed, the least common ancestor of two vertices in distinct parts is either a branching node of $T_S$ or a node $a\in T_S\setminus S$ with $U_a\ne\emptyset$.
In the first case, it is the least common ancestor of two distinct seeds and is therefore a $+$ node; in the second case, it is a $+$ node by the definition of $U_S$.

Given a clique $K$ of $G$, we would like to find a seed set $S$ of bounded size such that $K \subseteq U_S$ and each $U_a$ is small compared to $U_S$.
To bound the size of $S$, we will ensure that each part $U_s$, for $s \in S$, contains a fixed positive fraction of $U_S$.
We do not see how to obtain this in general, since these two size requirements may conflict at a $-$ node: the whole subtree might be too large, whereas the subtree of the child containing a vertex of $K$ might be too small.

To overcome this difficulty, we strengthen the notion of seed set.
A \emph{weighted seed set} is a seed set $S$ where each $-$ node $s \in S$ designates one child $x$ as its \emph{main child} and the other child $y$ as its \emph{buffer child}, and stores a weight $0\leq w(y)\leq d\ell(y)$.
Intuitively, the main child is the child whose subtree meets $K$, while $w(y)$ specifies how many leaves of the buffer subtree we want to keep.
This allows us to adjust the size of the sets $U_s$ without losing any vertex of $K$.
Then, for each $-$ node $s \in S$ with main child $x$ and buffer child $y$, let $V_s$ consist of all leaves in $DL(x)$ together with the first $w(y)$ leaves of $DL(y)$ in the fixed order. For every other node $a \in T_S$, let $V_a \coloneqq U_a$, and define $V_S \coloneqq \bigcup_{a \in V(T_S)}V_a$.

With this definition in hand, we can now prove \cref{thm:cographs}.

\begin{proof}[Proof of \cref{thm:cographs}.]
    Let $G$ be a cograph and write $n:=|V(G)|$ and $m:=|E(G)|$.
    Let $T$ be a decomposition tree of $G$, which can be computed in $O(n+m)$ time using the algorithm of Corneil, Perl, and Stewart~\cite{CPS1985}.
    Fix an order of its leaves in which the leaves below each node appear consecutively.

    Given $\varepsilon > 0$, set $k \coloneqq \lceil 2/\varepsilon\rceil$.
    We now describe the construction of an $\varepsilon$-aggregator $\mathcal{A}$ for $G$.
    First, we add to $\mathcal{A}$ all cliques of size less than $k$.
    Then, for every weighted seed set $S$ of size at most $k$, if $G[V_S]$ is $\varepsilon$-dense, we add it to $\mathcal{A}$.
    This concludes the construction of $\mathcal{A}$.
    Since $T$ has $2n-1$ nodes, it follows that $|\mathcal{A}| \leq n^{k-1} + (2n-1)^k \cdot 2^k \cdot n^{k}$, and all its members are $\varepsilon$-dense.
    Each candidate can be constructed and its density checked in polynomial time, so the whole family can be constructed in $n^{O(1/\varepsilon)}$ time.

    We now show that every clique $K$ of $G$ is contained in some member of $\mathcal{A}$, and give a quadratic algorithm to find one.
    First, if $|K| < k$, then $G[K] \in \mathcal{A}$ and we are done.
    Otherwise, extend $K$ to a maximal clique $K'$, which can be done in $O(n)$ time by traversing $T$.
    Precompute $d\ell(x)$ and whether $DL(x)$ meets $K'$ for every node $x$ of $T$ for use later; this also takes $O(n)$ time.
    
    Observe that whenever the subtree of a $+$ node meets $K'$, both child subtrees meet $K'$ by maximality, and whenever the subtree of a $-$ node meets $K'$, exactly one child subtree meets $K'$.

    We iteratively construct a weighted seed set $S$, maintaining the following invariants: 
    \begin{itemize}
        \item $K' \subseteq V_S$.
        \item Every $s \in S$ has a descendant in $K'$, and if $s$ is a $-$ node then the main child of $s$ is the unique child of $s$ whose subtree meets $K'$.
        \item $|V_s| \geq |V_S|/k$ for every $s \in S$.
    \end{itemize}
    Whenever we add a new $-$ node to $S$, we choose its main child according to the second invariant and initialize its buffer weight to the full size of the buffer subtree.
    
    Let $a$ be the least common ancestor in $T$ of all vertices in $K'$.
    We start with $S \coloneqq \{a\}$.
    Since $|K'| \geq 2$, the node $a$ is a $+$ node.
    Moreover, $T_S$ consists of the path from the root to $a$. 
    By maximality of $K'$, all nodes other than $a$ on this path are $-$ nodes, so $V_S = V_a = DL(a)$, and all three invariants hold.
    
    Iteratively apply any of the following rules whenever possible.
    \begin{enumerate}
        \item Suppose that there is a $+$ node $p \in T_S$ with a child $z \notin T_S$ such that $d\ell(z) > |V_S|/k$.
        Since $p$ has a descendant in $S$, its subtree meets $K'$ by the second invariant. 
        Therefore, the subtree of $z$ meets $K'$ by maximality.
        Add $z$ to $S$, removing $p$ from $S$ if necessary, and initialize the buffer of $z$ if it is a $-$ node.

        Observe that $z$ is incomparable with all other nodes in $S$.
        Moreover, its least common ancestor with any other node in $S$ is either $p$ or the least common ancestor of two previous nodes in $S$, hence a $+$ node.
        Thus $S$ remains a seed set.
        This operation does not change $V_S$ and adds $z$ to $T_S$.
        Therefore, all three invariants are preserved.

        \item Suppose that there is a $-$ node $s \in S$ whose main child $x$ satisfies $d\ell(x) > |V_S|/k$.
        The subtree of $x$ meets $K'$ by the second invariant.
        Replace $s$ by $x$ in $S$, and initialize the buffer of $x$ if it is a $-$ node.
        
        Every other node in $S$ has the same least common ancestor with $x$ as with $s$, so $S$ remains a seed set.
        Let $y$ denote the buffer child of $s$.
        The operation adds $x$ to $T_S$ and removes exactly $w(y)$ vertices of $DL(y)$ from $V_S$.
        None of these vertices belongs to $K'$, since $s$ is a $-$ node and the subtree of $x$ meets $K'$.
        Therefore, all three invariants are preserved.
        
        \item Suppose that there is a $-$ node $s \in S$ whose buffer child $y$ satisfies $w(y) > |V_S|/k$.
        Decrease $w(y)$ by one.
        This removes one vertex from $V_S$, and this vertex is not in $K'$ since $s$ is a $-$ node.
        Therefore, all three invariants are preserved.
    \end{enumerate}

    Throughout the process, $T_S$ only grows and $V_S$ only shrinks.
    Each operation either adds a node to $T_S$ or deletes a vertex from $V_S$, so there are $O(n)$ operations.
    Using the precomputed subtree sizes and information about $K'$, an applicable rule can be found in $O(n)$ time by scanning $T$.
    The sets $S,T_S$ and the value $|V_S|$ can then be updated directly.
    Thus the process takes $O(n^2)$ time.

    Let $S$ be the resulting weighted seed set.
    The invariants give $K' \subseteq V_S$ and $|S| \leq k$.
    We claim that every part $V_a$ for $a \in V(T_S)$ has size at most $2|V_S|/k$.
    \begin{itemize}
        \item If $a \notin S$ and $V_a \neq \emptyset$, then $a$ is a $+$ node and $V_a = DL(z)$ for its only child $z \notin V(T_S)$.
        Since the first rule does not apply, we have $|V_a| = d\ell(z) \leq |V_S|/k$.
        \item If $a \in S$ is a $-$ node, its main child $x$ satisfies $d\ell(x) \leq |V_S|/k$ since the second rule does not apply, and its buffer child satisfies $w(y) \leq |V_S|/k$ since the third rule does not apply. Hence $|V_a| = d\ell(x) + w(y) \leq 2|V_S|/k$.
        \item If $a \in S$ is a $+$ node, both its children lie outside $T_S$ and have at most $|V_S|/k$ descendant leaves since the first rule does not apply.
        Thus $|V_a| \leq 2|V_S|/k$.
        \item If $a \in S$ is a leaf, then $|V_a| = 1 \leq 2|V_S|/k$ since $|V_S| \geq |K'| \geq k$.
    \end{itemize}

    Recall that any two distinct parts are complete.
    Thus, each missing edge in $G[V_S]$ lies within a part $G[V_a]$.
    Since each of these parts has size at most $2|V_S|/k$, it follows that $G[V_S]$ is $2/k$-dense, hence $\varepsilon$-dense.
    Therefore, $G[V_S]$ belongs to $\mathcal{A}$.
    It contains $K'$, and therefore $K$.
    Finally, the vertex set $V_S$ can be recovered from the weighted seed set in $O(n)$ time by traversing $T$.
    Thus a member of $\mathcal A$ containing $K$ can be found in $O(n^2)$ time.
\end{proof}

\section{Bounds in General Graphs}\label{sec:general-graphs}

In this section we establish some bounds for aggregation in the class of all graphs. In~\Cref{sec:quasi-poly-all-graphs}, we show that the class of all graphs is quasi-polynomially uniformly strongly aggregating. The same bound holds for uniformly strong biclique aggregation in bipartite graphs. In~\Cref{sec:biclique-lower-bounds}, we establish lower bounds for biclique aggregation and biclique snaring. The results are obtained by analyzing random bipartite graphs, and are similar to the lower bound for clique aggregation given in~\cite{alon2025aggregating}.

Note that for both cliques and bicliques, the lower bounds for aggregation and for snaring imply lower bounds for (uniformly) strong aggregation. 

\subsection{Quasi-polynomial uniformly strong aggregation in general graphs}\label{sec:quasi-poly-all-graphs}

We give a simple recursive algorithm which produces uniformly strong aggregators of quasi-polynomial size. The algorithm can be seen as an adaptation of the aggregation algorithm given by~\cite{alon2025aggregating}, which is in turn an adaptation of the clique enumeration algorithm given by Bron and Kerbosch~\cite{bron1973algorithm}. It is also essentially the algorithm described on the first page.

\quasipolyuniformlystrongagg*

Notice that the minimum degree condition in the definition of uniformly strong aggregator (see~\Cref{intro:VC-dim-cliques}, above the statement of~\Cref{thm:quasi-poly-uniformly-strong-aggregation}) also implies density, after rescaling $\varepsilon$. Indeed, in a graph $G = (V, E)$ on $n \geq 2$ vertices, the condition that $|N[v]| \geq (1 - \varepsilon)n$ for every $v \in V$ implies that the total degree in $G$ is at least 
\[
    n((1 - \varepsilon)n - 1) = (1 - \varepsilon)n^2 - n = (1 - 2\varepsilon)n^2 + \varepsilon n^2 - n \geq (1 - 2\varepsilon)n^2 + 2\varepsilon n - n = (1 - 2\varepsilon)n(n-1),
\]
so $G$ is $2\varepsilon$-dense. If $n = 1$, then the bound is trivial. Consequently, we henceforth discuss only vertex degrees rather than density. 
\begin{proof}

    Let $G$ be a graph and let $\varepsilon > 0$ be given. 
    Let $n \coloneqq |V(G)|$ and set $\eta \coloneqq \varepsilon/2$. 
    
    We construct a uniformly strong $\varepsilon$-aggregator $\mathcal A$ for $G$ via the following recursive algorithm. 
    Each node of the recursion tree considers a vertex set $V_i \subseteq V(G)$, starting with $V_0 \vcentcolon = V(G)$. 
    
    If every $v \in V_i$ satisfies $|N[v] \cap V_i| \geq (1 - \varepsilon)\cdot|V_i|$, then we add $V_i$ to $\mathcal A$ and terminate this branch. 
    Otherwise, define \[V_i' \vcentcolon = \{v \in V_i \colon |N[v] \cap V_i| \leq (1 - \eta)\cdot|V_i|\}.\]
    Notice that $V_i'$ is nonempty. We branch as follows:
    \begin{enumerate}
        \item For every $v \in V_i'$, recurse on $N[v] \cap V_i$.
        \item Recurse on $V_i \setminus V_i'$ if it is nonempty.
    \end{enumerate}

    We first bound the depth of the recursion tree.
    Consider a child $V_{i+1}$ of $V_i$ such that $|V_{i+1}| > (1 - \eta)\cdot|V_i|$. 
    This child must arise from the second type of branch by definition of $V_i'$. 
    Then, $V_{i+1} = V_i \setminus V_i'$, and $|V'_i| < \eta|V_i|$ since $|V_{i+1}| > (1 - \eta)\cdot|V_i|$.
    Thus, for every $v \in V_{i+1}$, we have
    \begin{align*}
        |N[v] \cap V_{i + 1}| &\geq |N[v] \cap V_i| - |V_i'|\\
        &\geq (1 - 2\eta)\cdot|V_i| \\
        &\geq (1 - \varepsilon)\cdot|V_{i+1}|.
    \end{align*}
    Therefore, this child $V_{i+1}$ is a leaf.

    Consequently, every step leading to a non-leaf decreases the size of $V_i$ by a factor of at least $1-\eta$.
    This size is initially $n$ and is a positive integer at every non-leaf.
    Hence the recursion depth is $O(\varepsilon^{-1}\log n)$.
    Since every node has at most $n+1$ children and can be processed in polynomial time, both the size of $\mathcal A$ and the running time are bounded by $n^{O(\varepsilon^{-1} \log n)}$.

    It remains to show that $\mathcal A$ is a uniformly strong $\varepsilon$-aggregator for $G$. 
    Every element of $\mathcal A$ satisfies the required degree conditions by construction.
    Now, let $K$ be a clique of $G$, and suppose that $K \subseteq V_i$ at a non-leaf.
    If some $v \in K \cap V'_i$ exists, then $K \subseteq N[v] \cap V_i$, so the corresponding branch of the first type contains $K$.
    Otherwise, $K \subseteq V_i \setminus V'_i$, so the second branch contains $K$.
    Following such branches reaches a leaf containing $K$, as required.
\end{proof}

Building on~\Cref{def:biclique-agg}, we say that a \emph{uniformly strong $\varepsilon$-biclique-aggregator} $\mathcal A$ for a bipartite graph $G$ on parts $L$ and $R$ is a biclique-aggregator for $G$ with the property that for each $G[L'~\cup~R']~\in~\mathcal A$, every $v \in L'$ has $|N(v) \cap R'| \geq (1 - \varepsilon)\cdot|R'|$ and every $v \in R'$ has $|N(v) \cap L'| \geq (1 - \varepsilon)\cdot|L'|$. We now show the analogue of~\Cref{thm:quasi-poly-uniformly-strong-aggregation} for uniformly strong biclique aggregation. The proof is a straightforward adaptation.

\begin{theorem}\label{thm:quasi-poly-uniformly-strong-biclique-aggregation}
    The class of all bipartite graphs is quasi-polynomially uniformly strongly biclique-aggregating.
\end{theorem}

\begin{proof}
    Let $G$ be a bipartite graph with parts $L$ and $R$ and let $\varepsilon > 0$ be given.
    Let $n \coloneqq |L|+|R|$ and set $\eta \coloneqq \varepsilon/2$.

    We construct a uniformly strong $\varepsilon$-biclique-aggregator $\mathcal A$ for $G$ via the following recursive algorithm.
    Each node of the recursion tree considers a pair $(L_i,R_i)$, where $L_i\subseteq L$ and
    $R_i\subseteq R$, starting with $(L_0,R_0) \coloneqq (L,R)$.
    
    If every $v \in L_i$ satisfies $|N(v)\cap R_i|\geq (1-\varepsilon)|R_i|$ and every $v \in R_i$ satisfies $|N(v)\cap L_i|\geq (1-\varepsilon)|L_i|$, then we add $(L_i,R_i)$ to $\mathcal A$ and terminate this branch.
    Otherwise, define
    \begin{align*}
        L_i' &\coloneqq \{v\in L_i:|N(v)\cap R_i|\leq(1-\eta)|R_i|\},\\
        R_i' &\coloneqq \{v\in R_i:|N(v)\cap L_i|\leq(1-\eta)|L_i|\}.
    \end{align*}
    At least one of these sets is nonempty. We branch as follows:
    \begin{enumerate}
        \item For every $v\in L_i'$, recurse on $(L_i,N(v)\cap R_i)$.
        \item For every $v\in R_i'$, recurse on $(N(v)\cap L_i,R_i)$.
        \item Recurse on $(L_i\setminus L_i',R_i\setminus R_i')$ if it is nonempty.
    \end{enumerate}

    We first bound the depth of the recursion tree. Consider a child $(L_{i+1},R_{i+1})$ of $(L_i,R_i)$ such that $|L_{i+1}||R_{i+1}| >(1-\eta)|L_i||R_i|$.
    This child must arise from the third type of branch, since either of the first two types decreases one side by a factor of at least $1-\eta$. Moreover, $|L_i'|<\eta|L_i|$ and $|R_i'|<\eta|R_i|$.
    Thus, for every $v\in L_{i+1}$, we have
    \begin{align*}
        |N(v)\cap R_{i+1}| &\geq |N(v)\cap R_i|-|R_i'|\\
        &\geq (1-2\eta)|R_i|\\
        &\geq (1-\varepsilon)|R_{i+1}|.
    \end{align*}
    Symmetrically, every $v\in R_{i+1}$ satisfies
    \[
        |N(v)\cap L_{i+1}|
        \geq(1-\varepsilon)|L_{i+1}|.
    \]
    Therefore, this child $(L_{i+1}, R_{i+1})$ is a leaf.

    Consequently, every step leading to a non-leaf decreases the product of the sizes of the two sides by a factor of at least $1-\eta$.
    This product is initially at most $n^2$ and is a positive integer at every non-leaf. Hence the recursion depth is $O(\varepsilon^{-1}\log n)$.
    Since every node has at most $n+1$ children and can be processed in polynomial time, both
    the size of $\mathcal A$ and the running time are bounded by $n^{O(\varepsilon^{-1}\log n)}$.

    It remains to show that $\mathcal A$ is a uniformly strong $\varepsilon$-biclique-aggregator for $G$. Every pair in $\mathcal A$ satisfies the required degree conditions by construction. 
    Now let $(K_L,K_R)$ be a biclique of $G$, and suppose that $K_L\subseteq L_i$ and  $K_R\subseteq R_i$ at a non-leaf.
    If some $v\in K_L\cap L_i'$ exists, then $K_R\subseteq N(v)\cap R_i$, so the corresponding branch of the first type contains $(K_L,K_R)$. 
    Similarly, if $K_R\cap R_i'\neq\emptyset$, a branch of the second type contains $(K_L,K_R)$. 
    Otherwise, $K_L\subseteq L_i\setminus L_i'$ and $K_R\subseteq R_i\setminus R_i'$, so the third branch contains $(K_L,K_R)$.
    Following such branches reaches a leaf containing $(K_L,K_R)$, as required.
\end{proof}

\subsection{Lower bounds for biclique aggregation}\label{sec:biclique-lower-bounds}
Here, we give lower bounds for biclique aggregation and for biclique snaring. The proofs are by analyses of random bipartite graphs, and proceed similarly to the lower bound for clique aggregation given in~\cite{alon2025aggregating}.

\begin{theorem}\label{thm:biclique-agg-lower-bound}
    There exists a constant $c > 0$ and graphs $G = (L \uplus R, E)$ with $|L| = |R| = n$ such that every $\varepsilon$-dense biclique aggregator for $\varepsilon \leq 1 - \frac{c}{\log n}$ has size $\Omega^*(n^{\frac{3\log n}{16\log\log n}})$.
\end{theorem}

In the statement of~\Cref{thm:biclique-agg-lower-bound}, the notation $\Omega^*$ hides a polynomial factor. Note that~\Cref{thm:biclique-agg-lower-bound} also implies a super-polynomial lower bound with respect to the order of the graph, $|V| = |L| + |R| = 2n$.

\begin{proof}[Proof of~\Cref{thm:biclique-agg-lower-bound}]
    Consider the family $\mathcal G$ of random bipartite graphs with $|L| = |R| = n$ and each edge in $L \times R$ existing independently with probability $p = \frac{1}{\log n}$. Let $k = \frac{1}{4}\frac{\log n}{\log\log n}$. We assume $k$ is an integer. 
    For a graph $G \in \mathcal G$, we will say that $X$ is a \emph{$k$-set of $L$} if $|X| = k$ and $X \subseteq L$. Let $X$ be a $k$-set of $L$ and $Y$ a $k$-set of $R$ (defined similarly). We say that $Y$ is a \emph{partner} of $X$ if $G[X \cup Y]$ is a biclique.
    We say that $X$ is \emph{well-spread} if it has at least $\frac12\binom nk p^{k^2}$ partners.

    \begin{claim}\label{claim:X-well-spread}
        Let $G \in \mathcal G$ and let $X$ be an arbitrary $k$-set of $L$. Then $X$ is well-spread with high probability. 
    \end{claim}
    \begin{proof}[Proof of~\Cref{claim:X-well-spread}]
        There are $s = \binom{n}{k}$ $k$-sets of $R$. Order them arbitrarily, $Y_1, \ldots, Y_s$, and let $A_i$ be an indicator random variable for the event that $Y_i$ is a partner of $X$.
        Then from the definition of $\mathcal G$, we have \[ \mathbb{P}[A_i] = \biggl(\frac{1}{\log n}\biggr)^{k^2} \]
        for all $i \in [s]$. Let $Q$ denote the number of partners of $X$. Then applying linearity of expectation, we have
        \begin{align*}
            \expect{Q} = s \cdot \mathbb{P}[A_i] &= \binom{n}{k}\cdot\biggl(\frac{1}{\log n}\biggr)^{k^2}\\
            &\geq \biggl(\frac{n}{k}\biggr)^k\cdot\biggl(\frac{1}{\log n}\biggr)^{k^2} \\
            &= \biggl(\frac{n}{k}\biggr)^k\cdot 2^{-k^2\log\log n}.
        \end{align*}
        Substituting $k = \frac{\log n}{4\log\log n}$, we get
        \begin{align*}
            \expect{Q} \geq \biggl(\frac{n}{k}\biggr)^k\cdot 2^{-\frac{k}{4}\log n} \approx n^{\frac{3k}{4}}
        \end{align*}
        where the approximation is tight up to a polynomial factor smaller than $n$. We will now complete the proof of~\Cref{claim:X-well-spread} by showing that the random variable $Q$ is concentrated around its mean.
        Our technique is an application of the second moment method~\cite{alon2016probabilistic}, so our main goal will be to upper-bound the variance of $Q$.
        By definition,
        \[
            \var(Q) \leq \expect{Q} + \sum_{i \neq j} \cov(A_i, A_j),
        \]
        where $\cov(A_i, A_j) = \expect{A_iA_j} - \expect{A_i}\expect{A_j}$. For $i \neq j$, let $i \sim j$ indicate that the $k$-sets $Y_i$ and $Y_j$ share at least one vertex. Otherwise, $A_i$ and $A_j$ are independent, so $\cov(A_i, A_j) = 0$. Then we may write
        \begin{align*}            
            \var(Q) &\leq \expect{Q} + \sum_{i \sim j} \expect{A_iA_j}\\
            &= \expect{Q} + \sum_{i \sim j} \mathbb{P}[A_i \land A_j]\\
            &= \expect{Q} + \sum_{i} \mathbb{P}[A_i]\sum_{j \sim i}\mathbb{P}[A_j \mid A_i]\\
            &= \expect{Q} + \expect{Q}\cdot\Delta^*,
        \end{align*}
        where $\Delta^* = \sum_{j \sim i}\mathbb{P}[A_j \mid A_i]$. Note that $\Delta^*$ is independent of $i$, by symmetry. Fix $Y_i$.
        Now, for each $1 \leq \beta < k$, we will bound the contribution to $\Delta^*$ (call this quantity $\Delta^*_\beta$) of $k$-sets sharing exactly $\beta$ vertices with $Y_i$.
        There are
        \[
          \binom{n - k}{k - \beta}\cdot\binom{k}{\beta}
        \]
        $k$-sets $Y_j$ with $|Y_i \cap Y_j| = \beta$, and for each we have
        \[
            \mathbb{P}[A_j \mid A_i] = \biggl(\frac{1}{\log n}\biggr)^{k(k - \beta)}.    
        \]
        It follows that for each $1 \leq \beta < k$, we have
        \begin{align*}
            \frac{\Delta^*_\beta}{\expect{Q}} &= \frac{\binom{k}{\beta}\binom{n - k}{k - \beta}\bigl( \frac{1}{\log n} \bigr)^{k(k - \beta)}}{\binom{n}{k}\bigl(\frac{1}{\log n}\bigr)^{k^2}} \\
            &\leq \frac{k^\beta n^{k - \beta}\bigl( \frac{1}{\log n} \bigr)^{k(k - \beta)}}{\bigl(\frac{n}{k}\bigr)^k\bigl(\frac{1}{\log n}\bigr)^{k^2}} \\
            &= \frac{k^{k + \beta}\log^{k\beta} n}{n^\beta} \\
            &= k^{k+\beta}2^{k\beta\log\log n - \beta\log n}.
        \end{align*}
        Now, substituting $\beta < k = \frac{\log n}{4\log\log n}$ and making use of the fact that $k^{2k} \leq \sqrt{n}$ for large $n$, we have
        \begin{align*}
            \frac{\Delta^*_\beta}{\expect{Q}} \leq k^{2k}2^{\frac{\beta}{4}\log n - \beta\log n} \leq n^{\frac{1}{2} - \frac{3\beta}{4}}.
        \end{align*}
        Thus, for every $1 \leq \beta < k$, we have $\Delta^*_\beta \leq \expect{Q} / n^{\frac{1}{4}}$, and since there are only $k - 1 = n^{o(1)}$ choices for $\beta$, we conclude that $\Delta^* \leq \expect{Q} / n^{\frac{1}{4} - o(1)}$, and consequently that $\var(Q) \leq 2(\expect{Q})^2 / n^c$ for some positive constant $c$.
        Now recall Chebyshev's Inequality, which states that for any $\varepsilon > 0$,
        \[
          \mathbb{P}[|Q - \expect{Q}| \geq \varepsilon\expect{Q}] \leq \frac{\var(Q)}{\varepsilon^2(\expect{Q})^2}.  
        \]
        Combining this with our bound on $\var(Q)$, we conclude that $Q$ is within a constant factor of its mean with probability at least $1 - \frac{1}{n^c}$, as desired.
        
    \end{proof}

    Now, for $G \in \mathcal G$, let $Z$ be a random variable equal to the number of well-spread $k$-sets of $L$. 
    By~\Cref{claim:X-well-spread} and linearity of expectation, $\expect{Z}$ is an arbitrarily large constant-fraction of $\binom{n}{k}$.
    We next show something somewhat stronger.
    \begin{claim}\label{claim:Z-large-whp}
        Let $G \in \mathcal G$ and let $Z$ be a random variable equal to the number of well-spread $k$-sets of $L$. Then $Z \in \Omega^*(n^\frac{\log n}{4\log\log n})$ with high probability.
    \end{claim}
    \begin{proof}[Proof of~\Cref{claim:Z-large-whp}]
        There are $s = \binom{n}{k}$ $k$-sets of $L$. Order them arbitrarily, $X_1,\ldots X_s$, and let $W_i$ be an indicator random variable for the event that $X_i$ is well-spread. By definition,
        \[
          \var(Z) \leq \expect{Z} + \sum_{i \neq j} \cov(W_i, W_j).  
        \]
        Each $W_i$ is a Bernoulli random variable with (by~\Cref{claim:X-well-spread}) probability $q \geq 1 - \frac{1}{n^c}$ for some constant $c > 0$. Then $\var(W_i) = q(1 - q) \leq \frac{1}{n^c}$, and by Cauchy-Schwarz $\cov(W_i, W_j) \leq \frac{1}{n^c}$.
        Then $\var(Z) \leq 2(\expect{Z})^2/n^c$. The result now follows by applying Chebyshev's Inequality as in the proof of~\Cref{claim:X-well-spread}. 
    \end{proof}

    To make use of~\Cref{claim:Z-large-whp}, we will need an additional result. Call $C \subseteq V$ \emph{large in $L$} if $|C \cap L| \geq \log^2 n$. If $C$ is not large in $L$, then we say it is \emph{small} in $L$. We define large and small in $R$ similarly.
    The next claim says that dense clusters must be small in either $L$ or $R$.
    \begin{claim}\label{claim:large-clusters-low-density}
        Let $G \in \mathcal G$. With high probability, every $C$ which is large in both $L$ and $R$ has bipartite edge density $O(\frac{1}{\log n})$. 
    \end{claim}
    \begin{proof}[Proof of~\Cref{claim:large-clusters-low-density}]
        Consider a cluster $C$ with $|C \cap L| = \ell_1$ and $|C \cap R| = \ell_2$.
        The number of edges $X$ in $G[C]$ is a binomial random variable defined on $\ell_1\cdot\ell_2$ trials with independent probability $p = \frac{1}{\log n}$.
        Then $\mu = \expect{X} = \frac{\ell_1\cdot\ell_2}{\log n}$. Fix a large constant $c$.
        Using a standard bound, we have that for any $\delta > 0$,
        \[
          \mathbb{P}[X \geq (1 + \delta)\mu] \leq \exp\biggl(-\frac{\mu\delta^2}{2 + \delta}\biggr).  
        \] 
        Substituting $\delta = c - 1$, we obtain
        \[
          \mathbb{P}[X \geq c\mu] \leq \exp \biggl(-\frac{\mu(c-1)^2}{c+1}\biggr) = \exp \biggl(-\frac{\ell_1\ell_2(c-1)^2}{(c+1)\log n}\biggr).  
        \]

        There are $\binom{n}{\ell_1}\cdot\binom{n}{\ell_2}$ clusters with $\ell_1$ vertices in $L$ and $\ell_2$ vertices in $R$. Then by the union bound, the probability that one of them has density at least $\frac{c}{\log n}$ is at most
        \begin{align*}
            \binom{n}{\ell_1}\cdot\binom{n}{\ell_2}\cdot\exp \biggl(-\frac{\ell_1\ell_2(c-1)^2}{(c+1)\log n}\biggr) \leq \exp \biggl( (\ell_1 + \ell_2)\ln n - \frac{\ell_1\ell_2(c-1)^2}{(c+1)\log n}\biggr)
        \end{align*}

        If $\ell_1, \ell_2 \geq \log^2 n$ and $c$ is large, then this is at most $1/\Omega(n^3)$, and since there are less than $n$ choices of $\ell_1$ and of $\ell_2$,
        the probability of a cluster large in both $L$ and $R$ having density at least $\frac{c}{\log n}$ is at most $\frac{1}{\Omega(n)}$.
    \end{proof}

    We can now complete the proof of~\Cref{thm:biclique-agg-lower-bound}.
    Let $G \in \mathcal{G}$ satisfying Claims~\ref{claim:Z-large-whp} and~\ref{claim:large-clusters-low-density}, and let $A$ be a $\varepsilon$-biclique aggregator for $G$, where $\varepsilon \leq 1 - \frac{c}{\log n}$ and $c$ is the constant from~\Cref{claim:large-clusters-low-density}.
    Let $C \in A$, and suppose $C$ is small in $R$. Then $C$ contains at most $\binom{\log^2n}{k} \leq \log^{2k} n \in O(\sqrt{n})$ $k$-sets of $R$. 
    Then any well-spread $k$-set of $L$ which is contained in no cluster large in $R$ must be contained in $\Omega^*\left(n^{\frac{3\log n}{16\log\log n}}\right)$ clusters.
    But then we are done, so we may assume that every well-spread $k$-set of $L$ is contained in at least one cluster which is large in $R$.
    Then, by~\Cref{claim:large-clusters-low-density}, every well-spread $k$-set of $L$ is contained in at least one cluster which is small in $L$.
    But then by~\Cref{claim:Z-large-whp} and the same counting argument, $A$ must have size $\Omega^*\left(n^{\frac{\log n}{4\log\log n}}\right)$.
\end{proof}

An $\varepsilon$-\emph{biclique-snare} for a bipartite graph $G$ on parts $L,R$ is a collection $\mathcal A$ of induced subgraphs such that, for every biclique $(K_L,K_R)$, there exists $G[H_L\uplus H_R]\in\mathcal A$ with $K_L\subseteq H_L$, $K_R\subseteq H_R$, and every $v\in K_L$ satisfies $|N_G(v)\cap H_R|\ge (1-\varepsilon)|H_R|$, and every $v\in K_R$ satisfies $|N_G(v)\cap H_L|\ge (1-\varepsilon)|H_L|$.
We say that such a member \emph{witnesses} $(K_L,K_R)$.

Not much more work is needed to establish a similar lower bound for biclique snaring. In what follows, we again consider random graphs as described in the proof of~\Cref{thm:biclique-agg-lower-bound}. For a subset $B \subseteq R$ and a vertex $v \in L$, we say that $v$ is \emph{dense to $B$} if $|N(v) \cap B| \geq \frac{c}{\log n}\cdot |B|$, where $c$ is some fixed constant. We say that $B$ is \emph{good} if the number of vertices which are dense to $B$ is at most $\log^2 n$. The additional work is captured by the following claim.

\begin{claim}\label{claim:big-sets-have-few-dense-nbrs}
    With high probability, every subset of at least $\log^2 n$ vertices of $R$ is good.
\end{claim}

Let $\mathcal A$ be an $\varepsilon$-biclique-snare, where $\varepsilon\le 1-c/\log n$.
Suppose first that some well-spread $k$-set $X\subseteq L$ has no partner biclique witnessed by a member large in $R$.
Then all its partners must be witnessed by members small in $R$.
Each such member contains at most $\binom{\log^2 n}{k}=O(\sqrt n)$ partners, so $|\mathcal A|=\Omega^*(n^{3k/4})$.

Otherwise, every well-spread $k$-set $X\subseteq L$ has a partner biclique witnessed by a member $G[H_L\uplus H_R]$ large in $R$.
In particular, every vertex of $X$ is dense to $H_R$.
By \Cref{claim:big-sets-have-few-dense-nbrs}, each such member can account for at most $\binom{\log^2 n}{k}=O(\sqrt n)$ choices of $X$.
Thus, \Cref{claim:Z-large-whp} gives $|\mathcal A|=\Omega^*(n^k)$.
In either case,
\[
|\mathcal A|
=\Omega^*\!\left(n^{\frac{3\log n}{16\log\log n}}\right),
\]
proving the following corollary.

\begin{corollary}
    There exists a constant $c > 0$ and bipartite graphs $G = (L \uplus R, E)$ with $|L| = |R| = n$ such that every $\varepsilon$-biclique-snare for $\varepsilon \leq 1 - \frac{c}{\log n}$ has size $\Omega^*(n^{\frac{3\log n}{16\log\log n}})$.
\end{corollary}

We conclude by working out the details of~\Cref{claim:big-sets-have-few-dense-nbrs}. The argument is similar to that of~\Cref{claim:large-clusters-low-density}.
\begin{proof}[Proof of~\Cref{claim:big-sets-have-few-dense-nbrs}]

Consider first a fixed $B \subseteq R$. For each $v \in L$, the random variable $X_v \coloneqq |N(v) \cap B|$ follows a binomial distribution with parameters $|B|$ and $p = \frac{1}{\log n}$, and thus the mean is $\mu = |B|/\log n$. Repeating the concentration inequality analysis of~\Cref{claim:large-clusters-low-density} yields
\[
    \mathbb{P}[X_v \geq c\mu] \leq \exp \biggl( -\frac{|B|(c - 1)^2}{(c+1)\log n}\biggr).
\]
Since the $X_v$ variables are independent, for a subset $S \subseteq L$, the probability that every vertex of $S$ is dense to $B$ is at most
\[
    \exp \biggl( -\frac{|S||B|(c - 1)^2}{(c+1)\log n}\biggr).
\]

Now fix choices $b = |B|$ and $s = |S|$. Applying the union bound, the probability that there exists some subsets $B \subseteq R$ and $S \subseteq L$ of sizes $b$ and $s$ such that every $v \in S$ is dense to $B$ is at most 
\[
    \binom{n}{s}\cdot\binom{n}{b}\cdot \exp \biggl( -\frac{sb(c - 1)^2}{(c+1)\log n}\biggr) \leq \exp \biggl( (s + b)\ln n -\frac{sb(c - 1)^2}{(c+1)\log n}\biggr).
\]

If $b, s \geq \log^2 n$ and $c$ is large, then this is at most $1/\Omega(n^3)$. To complete the proof we need to again take the union bound over all choices of $s$ and $b$. Since there are less than $n$ choices of each, the result follows.
\end{proof}

\section{Further results}\label{sec:AI-section}

This section presents further results whose proofs were found by ChatGPT, Claude, and Gemini.
We first show that, for every fixed $\varepsilon>0$, $n$-vertex graphs in any fixed strict hereditary class admit $\varepsilon$-aggregators of size $n^{O(\log\log n)}$.
We then establish the equivalence between polynomial snaring and polynomial uniformly strong aggregation for hereditary graph classes.
Finally, we establish the DEH property for graph classes excluding a fixed induced minor, which include string graphs and co-comparability graphs.

\subsection{An improved bound for strict hereditary classes}\label{sec:AI:loglog-section}

We next improve the general bound on the size of clique aggregators in strict hereditary classes.

\loglogaggregation*

The proof follows a win/win strategy.
If a graph contains many cliques of a fixed order, we find a large dense subset and can conclude as in the dense-subgraph case of the proof of~\cref{thm:DEH-implies-aggregating}.
Otherwise, we cover all its cliques by polynomially many smaller vertex sets and recurse inside each of them.
The quantitative bounds in these two cases ensure that $O(\log\log n)$ rounds suffice to complete the construction.

We first establish the density statement.
An \emph{ordered $r$-clique} is an ordered tuple of $r$ distinct, pairwise adjacent vertices.

\begin{lemma}\label{lem:many-cliques-dense-set}
    For every graph $H$ and $\rho\in(0,1)$, there exist an integer $r\ge2$ and constants $c>0$ and $d\ge1$ with the following property.
    Every $n$-vertex $H$-free graph containing at least $\lambda n^r$ ordered $r$-cliques, for $\lambda\in(0,1]$, contains a $\rho$-dense set of size at least $c\lambda^d n$.
    Such a set can be found in $n^{O(r)}$ time.
\end{lemma}

Starting with $P=K_r$, we successively delete edges from $P$ while retaining many induced copies in $G$.
At each step, either we find a large dense set or a counting argument allows us to delete another edge with a controlled loss in the number of copies.
We use an induced Ramsey graph to guide these deletions, ensuring that continuing without finding a dense set would eventually force an induced copy of $H$ in $G$, a contradiction.

\begin{proof}
    Set $L:=\lceil4/\rho\rceil$.
    By the induced Ramsey theorem (proved independently by Deuber~\cite{Deuber75}, Erd\H{o}s, Hajnal, and P\'osa~\cite{EHP75}, and R\"odl~\cite{Rodl73}, there is an integer $r$ and a graph $R$ on vertex set $[r]$ such that every red-blue colouring of $E(R)$ contains either a red induced copy of $\overline H$ or a blue copy of $K_L$.
    Importantly, the red copy is required to be induced in $R$.

    Throughout the proof, we maintain a graph $P$ on $[r]$, initially equal to $K_r$, which we update by deleting only edges of $R$.
    An \emph{induced embedding} of $P$ in $G$ is an ordered tuple $\mathbf w=(w_1,\ldots,w_r)$ of distinct vertices of $G$ such that
    \[
        w_iw_j\in E(G)
        \quad\Longleftrightarrow\quad
        ij\in E(P)
        \qquad\text{for all distinct }i,j\in[r].
    \]
    
    Write $q(P)n^r$ for the number of induced embeddings of $P$ in $G$.
    We show that, whenever $q:=q(P)>0$, one of the following holds:
    \begin{itemize}
        \item $G$ contains a $\rho$-dense set of size at least $q n/(4L^2)$;
        \item some edge $ij\in E(P)\cap E(R)$ satisfies $q(P-ij)\ge\gamma q^3$, where $\gamma>0$ depends only on $r$ and $\rho$.
    \end{itemize}

    To establish this, fix a pattern $P$ with $q(P)>0$.
    Consider the coloring of $E(R)$ in which an edge is blue if it belongs to $P$ and red otherwise.
    A red induced copy of $\overline H$ in $R$ would give an induced copy of $H$ in $P$: its red edges have been deleted, whereas its non-edges were never eligible for deletion.
    Since $P$ occurs as an induced subgraph of the $H$-free graph $G$, 
    this is impossible.
    Hence there is a set $J\subseteq[r]$ of size $L$ whose pairs are edges of both $P$ and $R$.

    For an induced embedding $\mathbf w=(w_1,\ldots,w_r)$ of $P$ in $G$, let $A_i(\mathbf w)$ be the set of vertices that can replace $w_i$ while the resulting tuple remains an induced embedding and all other coordinates remain fixed.
    For fixed $i$, fixing the other coordinates determines $A_i(\mathbf w)$ and gives exactly $|A_i(\mathbf w)|$ embeddings.
    Since there are at most $n^{r-1}$ choices for these coordinates, at most \[n^{r-1}\cdot qn/(2L)=qn^r/(2L)\] embeddings satisfy $|A_i(\mathbf w)|<qn/(2L)$.
    Thus at least $q n^r/2$ embeddings satisfy $|A_i(\mathbf w)|\ge q n/(2L)$ for every $i\in J$.
    Call these embeddings \emph{good}.

    If $q n<4L^2$, a singleton already gives the first outcome.
    Otherwise, set
    \[
        t:=\left\lfloor\frac{q n}{2L^2}\right\rfloor
        \ge\frac{q n}{4L^2}.
    \]
    For every good embedding, choose pairwise disjoint sets $B_i\subseteq A_i(\mathbf w)$ of size $t$, for $i\in J$.
    This is possible greedily, since each $A_i(\mathbf w)$ has size at least $Lt$.
    Their union has size $Lt\ge q n/(4L)$.
    If any such union is $\rho$-dense, we obtain the first outcome.

    Otherwise, for each good embedding there are at least
    \[
        \rho\binom{Lt}{2}-L\binom t2
        \ge\frac{\rho L^2t^2}{4}
    \]
    non-edges joining distinct sets $B_i,B_j$.
    Replacing $w_i,w_j$ by the endpoints of such a non-edge gives an induced embedding of $P-ij$.
    All other adjacencies are preserved by the definition of the replacement sets, and their disjointness ensures injectivity.

    We double-count pairs $(\mathbf w,xy)$, where $\mathbf w$ is a good embedding of $P$ and $xy$ is a non-edge joining two of the corresponding sets $B_i,B_j$.
    Each such pair gives an induced embedding of $P-ij$.
    For fixed $ij$ and a fixed resulting embedding, all coordinates of $\mathbf w$ except $w_i,w_j$ are determined, so there are at most $n^2$ such pairs.
    Therefore,
    \[
        n^{r+2}\sum_{ij\in\binom J2}q(P-ij)
        \ge\frac{q n^r}{2}\cdot\frac{\rho L^2t^2}{4}
        \ge\frac{\rho}{128L^2}\,q^3n^{r+2}.
    \]
    Hence some $ij\in\binom J2$ satisfies the second outcome.

    Starting with $P=K_r$, for which $q(P)\ge\lambda$, repeatedly apply this alternative.
    There are at most $|E(R)|$ edge deletions.
    Moreover, deleting all edges of $R$ from $K_r$ produces a graph containing an induced $H$, by applying the Ramsey property to the all-red colouring of $R$.
    Thus the process must stop with a dense set.
    Iterating $q(P-ij)\ge\gamma q(P)^3$ a bounded number of times gives
    \[
        q(P)\ge c'\lambda^d
    \]
    throughout, for constants $c'>0$ and $d\ge1$ depending only on $H$ and $\rho$.
    The resulting dense set therefore has size at least $c\lambda^d n$, for a suitable $c>0$.

    For the algorithmic claim, enumerate the embeddings of each pattern considered.
    Each replacement set can be computed in polynomial time, and the sets $B_i$ can be chosen greedily.
    If no dense union is found, count the embeddings of $P-ij$ for each eligible edge and continue with one satisfying the second outcome.
    Since $r$ is fixed, this takes $n^{O(r)}$ time.
\end{proof}

The polynomial dependence on $\lambda$ in \cref{lem:many-cliques-dense-set} is the key quantitative point.
We now turn to sets containing few cliques, using the following elementary covering lemma, which holds in arbitrary graphs.

\begin{lemma}\label{lem:few-cliques-cover}
    Let $G$ be an $n$-vertex graph, let $r\ge1$ be an integer, and let $t>0$.
    If $G$ has fewer than $t^r$ ordered $r$-cliques, then its cliques can be covered by at most $1+n+\cdots+n^{r-1}$ vertex sets, each of size less than $t+r-1$.
    Such a cover can be constructed in $n^{O(r)}$ time.
\end{lemma}

The idea is to collect the vertices whose neighborhoods contain many cliques into one small set.
Every other clique meets a vertex whose neighborhood can be handled inductively.

\begin{proof}
    We proceed by induction on $r$.
    For $r=1$, the hypothesis gives $n<t$, so the whole vertex set suffices.
    Suppose $r\ge2$ and let $X$ consist of the vertices $v$ for which $G[N(v)]$ has at least $t^{r-1}$ ordered $(r-1)$-cliques.
    Counting ordered $r$-cliques by their first vertex gives
    \[
        |X|t^{r-1}<t^r,
    \]
    hence $|X|<t$.

    Include $X$ in the cover.
    For each $v\notin X$, apply induction to $G[N(v)]$ and add $v$ to every set in the resulting cover.
    Each new set has size less than $t+r-1$.
    Every clique is covered: it either lies in $X$, or contains some $v\notin X$ and its remaining vertices form a clique in $G[N(v)]$.
    The number of sets is at most
    \[
        1+n(1+n+\cdots+n^{r-2})
        =1+n+\cdots+n^{r-1}.
    \]

    The recursion has depth at most $r-1$ and makes at most $n$ recursive calls per node.
    Since all required clique counts involve at most $r$ vertices, the construction takes $n^{O(r)}$ time.
\end{proof}

We can now combine the two lemmas to prove \cref{thm:loglog-aggregation}.
We repeatedly apply \cref{lem:few-cliques-cover}, replacing each vertex set by polynomially many sets covering all its cliques.
As in the proof of~\cref{thm:DEH-implies-aggregating}, we can conclude once all sets in the cover are sufficiently small compared with a dense set $D$, since adjoining each of them to $D$ preserves the required density.
This gives a win-win: if there are few $r$-cliques, the new sets are substantially smaller; if there are many, \cref{lem:many-cliques-dense-set} supplies a large dense set $D$, allowing us to stop the recursion sooner.
The quantitative bounds ensure that $O(\log\log n)$ rounds suffice.

\begin{proof}[Proof of \cref{thm:loglog-aggregation}]
    Since $\mathcal C$ is strict and hereditary, there is a graph $H$ such that every graph in $\mathcal C$ is $H$-free.
    Apply \cref{lem:many-cliques-dense-set} with $\rho=\varepsilon/2$, obtaining constants $r,c,d$.
    Set $b:=1/(rd)\in(0,1)$ and $B:=(c^{-b}+r)^{1/b} \geq 1$.

    Let $G\in\mathcal C$ have $n\ge3$ vertices; smaller graphs are immediate.
    Choose an integer ${\ell=O_{H,\varepsilon}(\log\log n)}$ such that $(1-b)^\ell\log n\le1$.

    Starting with $V(G)$, build a tree of vertex sets to depth $\ell$.
    At each nonempty internal node $U$, write $m:=|U|$ and let $M$ be the number of ordered $r$-cliques in $G[U]$.
    Set $t:=\lfloor M^{1/r}\rfloor+1$ so that $G[U]$ has fewer than $t^r$ ordered $r$-cliques.
    Define the children of $U$ as the nonempty sets given by \cref{lem:few-cliques-cover}.
    These cover all cliques of $G[U]$, and each child $U'$ satisfies $|U'|\le M^{1/r}+r$.

    Whenever $M>0$, use \cref{lem:many-cliques-dense-set} to record an $(\varepsilon/2)$-dense set $D_U\subseteq U$ of size at least $c(M/m^r)^d m$.
    Once the tree has been constructed, also record an arbitrary singleton, and choose a largest recorded set $D$ and write $a:=|D|\ge1$.

    \begin{claim}\label{cl:shrink}
        Every child $U'$ of an internal node $U$ satisfies \[\frac{|U'|}{Ba} \leq \left(\frac{|U|}{Ba}\right)^{1-b}.\]
    \end{claim}

    \begin{proof}
        Let $U$ be an internal node and write $m:=|U|$.
        When $M>0$, we have $a\ge |D_U| \geq c(M/m^r)^dm$, so
        \[
            M^{1/r}
            \le c^{-b}a^{b}m^{1-b}.
        \]
        Combining this with the bound on child sizes, it follows that each child $U'$ of $U$ satisfies
        \[
            |U'|
            \le M^{1/r}+r
            \le (c^{-b}+r)a^{b}|U|^{1-b}
            =(Ba)^{b}|U|^{1-b}.
        \]
        This also holds when $M=0$, since then $|U'|\le r$.
        Dividing both sides by $Ba$ concludes the proof.
    \end{proof}
    
    For a leaf $U$ at depth $\ell$, applying \cref{cl:shrink} successively along its root-to-leaf path gives
    \[
        |U|
        \le Ba\left(\frac{n}{Ba}\right)^{(1-b)^\ell}
        \le Ba\,n^{(1-b)^\ell}
        \le 2Ba.
    \]
    
    We now construct the aggregator $\mathcal A$.
    Initially, set $\mathcal A:=\emptyset$.
    Since every clique of $G$ is contained in some leaf of the tree, it suffices to cover the cliques of each leaf by dense sets.
    For each leaf of the tree, run the following recursive procedure.
    On input $U$, apply the first applicable rule:
    \begin{enumerate}
        \item If $G[U]$ is $\varepsilon$-dense, add $G[U]$ to $\mathcal A$.
    
        \item If $|U|\le\varepsilon a/4$, add $G[D\cup U]$ to $\mathcal A$.
    
        \item If $|U|<8/\varepsilon$, enumerate all cliques of $G[U]$
        and add them to $\mathcal A$.

        \item Otherwise, set $t:=\lfloor\sqrt{2e(G[U])}\rfloor+1$, so that $G[U]$ has $2e(G[U])<t^2$ ordered $2$-cliques.
        Apply \cref{lem:few-cliques-cover} with $r=2$ to obtain a family $\mathcal F_U$ of at most $|U|+1$ vertex sets covering all cliques of $G[U]$.
        Recursively process every nonempty member of $\mathcal F_U$ using these same rules.
    \end{enumerate}
    
    The first and third rules add only $\varepsilon$-dense graphs.
    The second rule does so as well.
    Indeed, writing $s:=|U\setminus D|\le\varepsilon a/4$, the missing edges within $D$ account for at most an $\varepsilon/2$-fraction of all pairs in $D\cup U$.
    Pairs meeting the added vertices account for at most a $2s/(a+s)\le\varepsilon/2$ fraction, so $G[D\cup U]$ is $\varepsilon$-dense.
    
    In the last rule, $G[U]$ is not $\varepsilon$-dense and $|U|\ge8/\varepsilon$.
    Consequently, every recursive input $U'\in\mathcal F_U$ satisfies
    \[
        |U'|
        \le \sqrt{2e(G[U])}+2
        \le (1-\varepsilon/4)|U|.
    \]
    Since each starting set has size at most $2Ba$, only a constant number of these steps is needed before a branch terminates or reaches size at most $\varepsilon a/4$.
    
    Each call either adds graphs covering all cliques of its input, or recursively processes a family covering those cliques.
    Thus $\mathcal A$ is an $\varepsilon$-aggregator.
    The complete construction has $\ell+O_{H,\varepsilon}(1)=O_{H,\varepsilon}(\log\log n)$ levels, polynomially many children per node, and polynomial processing time per node.
    Its size and running time are therefore both $n^{O_{H,\varepsilon}(\log\log n)}$.
\end{proof}

\subsection{Snaring and strong aggregation}\label{sec:AI:snaringtoaggregation}

We begin with a simple pruning argument that makes a strong aggregator uniform, after rescaling~$\varepsilon$.
This step applies to arbitrary graph classes.

\fromstrongtouniformlystrong*

\begin{proof}
    A uniformly strong $(\varepsilon/2)$-aggregator is a strong $\varepsilon$-aggregator.
    Indeed, each member $H$ with~$|H|\ge2$ satisfies
    \[
        \sum_{v\in V(H)}\bigl(|H|-|N_H[v]|\bigr)
        \le \frac{\varepsilon}{2}|H|^2
        \le \varepsilon|H|(|H|-1),
    \]
    so $H$ is $\varepsilon$-dense; smaller members are immediate.
    Thus the reverse implication follows by rescaling~$\varepsilon$.
    
    For the forward implication, let $\mathcal C$ be strongly polynomially aggregating, fix $G\in\mathcal C$ and $\varepsilon\in(0,1)$, and set $\delta:=\varepsilon/4$.
    Take a polynomial-size strong $\delta$-aggregator $\mathcal A$ for $G$. As before, it suffices to verify the minimum closed-degree condition, since density follows after rescaling~$\varepsilon$.
    
    For each $H\in\mathcal A$, delete every vertex $v$ with
    $|N_H[v]|<(1-\varepsilon/2)|H|$, and call the resulting graph~$H'$.
    Writing $D:=V(H)\setminus V(H')$, the $\delta$-density of $H$ gives
    \[
        |D|\frac{\varepsilon|H|}{2}
        \le \sum_{v\in V(H)}\bigl(|H|-|N_H[v]|\bigr)
        \le \delta|H|^2.
    \]
    Hence $|D|\le|H|/2$ and $|H'|\ge|H|/2$.
    Every retained vertex $v$ therefore satisfies
    \[
        |N_{H'}[v]| \geq |H'| - \frac{\varepsilon|H|}{2} \geq (1-\varepsilon)|H'|.
    \]
    
    For any clique $K$, choose a strong witness $H\in\mathcal A$.
    Every $v\in K$ satisfies
    $|N_H[v]|\ge(1-\delta)|H|\ge(1-\varepsilon/2)|H|$,
    so none of its vertices is deleted.
    Thus $\{H':H\in\mathcal A\}$ is a uniformly strong
    $\varepsilon$-aggregator of polynomial size, after rescaling $\varepsilon$.
\end{proof}

We next relate strong aggregation to snaring.
Here heredity is needed, since the argument applies the snaring property inside successive induced subgraphs.

\polysnaringiffuspa*

We proved the nontrivial implication in~\cref{thm:amalgamation-implies-agg-in-VC-dim} under the assumption of bounded VC-dimension.
That assumption was used only to apply~\cref{lem:large-eps-approx} to find fixed-size approximations.
In fact, we only need to preserve degree estimates for vertices that appear in the final container.
The following lemma achieves this by selecting the subsets simultaneously, without any VC-dimension assumption.

\begin{lemma}\label{lem:sampled-layers}
For every $\rho\in(0,1/2)$ and integer $k\ge1$, there exists $s_0$ with the following property.
Let $W_1,\ldots,W_k$ be pairwise disjoint vertex sets in a graph, with $|W_k|=s\ge s_0$ and $|W_i|\ge s$ for every $i$.
Suppose that, whenever $i<j$, every vertex of $W_j$ has at most $\rho|W_i|$ non-neighbors in $W_i$.
Then there are sets $X_i\subseteq W_i$ of size $s$, with $X_k=W_k$, such that every vertex of $X_j$ has at most $2\rho s$ non-neighbors in $X_i$ whenever $i<j$.
\end{lemma}

\begin{proof}
Choose the sets $X_i$ independently and uniformly among the $s$-subsets of $W_i$, keeping $X_k=W_k$.
For any fixed $i<j$ and $v\in W_j$, Hoeffding's inequality for sampling without replacement gives
\[
    \mathbb{P}\bigl(|X_i\setminus N(v)|>2\rho s\bigr)
    \le q:=e^{-2\rho^2s}.
\]
This event is independent of whether $v\in X_j$.
By linearity of expectation, the expected number of vertices in $X_j$ violating the desired condition towards $X_i$ is at most $qs$.
The expected total number of violations is therefore at most $\binom{k}{2}s e^{-2\rho^2s}$, which is less than one for all sufficiently large $s$.
Hence some choice has no violations.
\end{proof}

We now sketch how to adapt the proof of~\cref{thm:amalgamation-implies-agg-in-VC-dim} to establish~\cref{lem:poly-snaring-iff-uspa}, using~\cref{lem:sampled-layers} instead of~\cref{lem:large-eps-approx}.

\begin{proof}[Proof of \cref{lem:poly-snaring-iff-uspa}]
The reverse implication is immediate.
For the forward implication, repeat the earlier proof for classes of bounded VC-dimension, choosing the subsets of the discarded layers simultaneously using \cref{lem:sampled-layers}.

More precisely, apply the lemma with $\rho=\varepsilon/4$ and $k=\ell_1+1$, taking $W_1,\ldots,W_{\ell_1}$ to be the first $\ell_1$ discarded layers and $W_k$ to be the final set $V(H)$.
The size and degree estimates established in that proof give the hypotheses of the lemma, provided the small-clique cutoff is replaced by $s_0$.
Its conclusion gives exactly the required $\varepsilon/2$-density between the selected layers, while retaining every vertex of $H$.
The remaining construction and the density, coverage, and polynomial-size arguments are unchanged, yielding a polynomial-size strong aggregator.
Applying~\cref{lem:spa-iff-uspa} then gives the desired uniformly strong aggregation.
\end{proof}

Combining \cref{lem:spa-iff-uspa,lem:poly-snaring-iff-uspa} gives the following characterization.

\begin{theorem}
    Let $\mathcal{C}$ be a hereditary class of graphs. The following are equivalent. \begin{itemize}
        \item $\mathcal{C}$ is polynomially strongly aggregating.
        \item $\mathcal{C}$ is polynomially uniformly strongly aggregating.
        \item $\mathcal{C}$ is polynomially snaring.
    \end{itemize}
\end{theorem}

\subsection{DEH property from balanced separators}\label{subsec:more-DEH}

We use balanced separators to show that several further hereditary graph classes have the DEH property and are therefore polynomially aggregating by \cref{thm:DEH-implies-aggregating}.

In an $n$-vertex graph $G$, a set $S \subseteq V(G)$ is a \emph{balanced separator} if $V(G)\setminus S$ can be partitioned into two anticomplete sets of size at most $2n/3$ each.

\dehfrombalancedseparators*

\begin{proof}[Proof sketch]
Fix $\varepsilon>0$. 
Since $\mathcal C$ excludes a fixed induced subgraph, \cref{lem:Rodl} implies that every sufficiently large $G\in\mathcal C$ contains a set $X \subseteq V(G)$ of linear size such that $G[X]$ has density at most $\rho$ or at least $1-\varepsilon$. 
In the dense case, some equipartition of $X$ is $\varepsilon$-dense, since the expected density across a random equipartition equals the density of $G[X]$. 
In the sparse case, $G[X]$ has at most $\rho |X|^2$ edges. 
A balanced separator of size at most $|X|/6$ therefore leaves two anticomplete sets, each of size at least $|X|-|X|/6-2|X|/3=|X|/6$.
\end{proof}

Suppose now that every $m$-edge graph in $\mathcal C$ has a balanced separator of size at most $C\sqrt m$, for some constant $C>0$. 
To apply the lemma, take $\rho=1/(36C^2)$. 
Whenever $m\le \rho n^2$, the separator has size at most $C\sqrt m\le C\sqrt{\rho}\,n=n/6$.

For every fixed graph $H$, Davies, Rz{\k{a}}{\.z}ewski, Spalding-Jamieson, and Walczak~\cite{DaviesEtAl2026Separators} proved such a separator bound for $H$-induced-minor-free graphs. 
This class therefore has the DEH property and is polynomially aggregating by \cref{thm:DEH-implies-aggregating}.
In particular, this applies to string graphs, which exclude the once-subdivided $K_5$ as an induced minor, and hence to co-comparability graphs, which are string graphs~\cite{GolumbicRotemUrrutia1983}.

\paragraph{Acknowledgements.} Romain Bourneuf and Stéphan Thomassé acknowledge partial support from the French National Research Agency (ANR) through the project GODASse (ANR-24-CE48-4377). Blair D. Sullivan gratefully acknowledges partial financial support for this research by the Fulbright Program, which is sponsored by the U.S. Department of State and the Franco-American Commission -- Fulbright France. The contents of this work are solely the responsibility of the authors and do not necessarily represent the official views of the Fulbright Program, the Government of the United States, or the Franco-American Commission.

\paragraph{AI statement.} The main mathematical ideas presented up through~\Cref{sec:general-graphs} are due to us, the human authors. We also drafted the text in these sections. In these sections, we used ChatGPT, Claude, and Gemini for assistance with calculations, simplifying and clarifying proof structures, finding references, and proofreading the text. 

After this portion of the paper was drafted, in December 2026, we used these tools to discover all the results in~\Cref{sec:AI-section} and generate their proofs. These tools also pointed us to the theorem of Chudnovsky, Scott, Seymour, and Spirkl~\cite{CSSS20}, which allowed us to extend our existing proof of the DEH property for $P_t$-free graphs to graphs excluding any fixed forest (\Cref{lemma:forest-free-DEH}), with essentially no changes to the argument.

We take full responsibility for the content of this paper, including the correctness of all statements and proofs.

\bibliographystyle{alphaurl}
\bibliography{biblio}

\end{document}